\documentclass[11pt]{article}
\usepackage[a4paper,margin=28mm]{geometry}
\usepackage[T1]{fontenc}
\usepackage{lmodern,amsmath,amssymb,amsthm,mathtools,bm,booktabs,enumitem}
\usepackage[numbers,sort&compress]{natbib}
\usepackage[hidelinks]{hyperref}
\usepackage{microtype}
\numberwithin{equation}{section}
\newtheorem{theorem}{Theorem}[section]
\newtheorem{proposition}[theorem]{Proposition}
\newtheorem{lemma}[theorem]{Lemma}
\newtheorem{corollary}[theorem]{Corollary}
\theoremstyle{definition}\newtheorem{definition}[theorem]{Definition}
\theoremstyle{remark}\newtheorem{remark}[theorem]{Remark}
\newcommand{\R}{\mathbb R}
\newcommand{\Div}{\operatorname{div}}

\newcommand{\Rg}{R_g}
\newcommand{\cR}{\mathcal R}
\newcommand{\Ds}{\mathcal D_s}
\newcommand{\LL}{\mathcal L}
\newcommand{\eps}{\varepsilon}
\newcommand{\la}{\lambda_0}
\newcommand{\br}{\langle y\rangle}
\newcommand{\dd}{\,\mathrm d}
\newcommand{\norm}[1]{\left\|#1\right\|}
\newcommand{\ac}{\mathrm{ac}}
\newcommand{\supp}{\operatorname{supp}}

\title{Implosion for the three-dimensional
full compressible Navier--Stokes equations}
\author{Yongteng G{\small U}$^{a}$, Xiangdi H{\small UANG}$^{a}$\thanks{Email addresses: guyongteng@amss.ac.cn (Y. T. Gu); xdhuang@amss.ac.cn (X. D. Huang)}  \\  
	{\normalsize a. Institute of Mathematics, Academy of Mathematics and Systems Science,}\\
	{\normalsize Chinese Academy of Sciences, Beijing 100190, China;}\\}
\date{}
\begin{document}
\maketitle
\begin{abstract}
Whether smooth solutions to the three-dimensional compressible Navier-Stokes-Fourier equations with constant coefficients exist globally has long remained a well-known open problem. It was not until 2022 that Merle-Rapha\"el-Rodnianski-Szeftel[Ann. of Math. (2),196(2022), no. 2, 567-778] first proved that smooth solutions to the isentropic compressible Navier-Stokes equations blow up in finite time. Concerning the full compressible Navier-Stokes equations, we give a definitive answer to this long-standing problem. More specifically, we construct radial implosion for the three-dimensional full compressible
Navier--Stokes equations with constant viscosity and positive heat conductivity, starting from an admissible smooth Euler profile. The density and temperature are initially strictly positive. The data agree with a constant state outside a compact set and may have arbitrarily large relative energy.
The dissipative terms carry the common factor $e^{-\delta s}$,
where $\delta=\ell+1-(\ell+2)/r$ and $\ell=2/(\gamma-1)$.
On the Euler branch, $\delta>0$ permits
$1<\gamma<1+2/\sqrt3$, subject to the stated profile hypotheses.
As $t\uparrow T_*$, the density and temperature diverge at the center with the asymptotic rates
\[
 \rho(t,0)\asymp (T_*-t)^{-\ell(1-1/r)},\qquad
 \theta(t,0)\asymp (T_*-t)^{-2(1-1/r)},
\]
 while
$|\nabla u(t,0)|\asymp(T_*-t)^{-1}$.
\end{abstract}

\tableofcontents
\clearpage
\section{Introduction}
We consider the three-dimensional full compressible Navier--Stokes system
\begin{equation}\label{eq:NS}
\left\{\begin{aligned}
 &\rho_t+\Div(\rho u)=0,\\
 &\rho(\partial_t+u\cdot\nabla)u+\Rg\nabla(\rho\theta)=\LL u,\\
 &c_v\rho(\partial_t+u\cdot\nabla)\theta+
       \Rg\rho\theta\Div u=\kappa\Delta\theta+Q(u),
\end{aligned}\right.
 \qquad (t,x)\in[0,T)\times\R^3,
\end{equation}
where
\begin{gather}\label{eq:coeff}
 \LL u=\mu\Delta u+(\mu+\lambda)\nabla\Div u,
 \qquad Q(u)=2\mu|Du|^2+\lambda(\Div u)^2,\\
 Du=\tfrac12(\nabla u+\nabla u^{\mathsf T}),\qquad
 \mu>0,\quad 2\mu+3\lambda\ge0,\quad\kappa>0,\quad
 \Rg>0,\quad c_v=\frac{\Rg}{\gamma-1},\quad\gamma>1.\notag
\end{gather}
We impose the initial and far-field conditions
\begin{equation}\label{eq:far}
 (\rho,u,\theta)|_{t=0}=(\rho_0,u_0,\theta_0),\qquad
 (\rho,u,\theta)(t,x)\longrightarrow(1,0,1)\quad (|x|\to\infty).
\end{equation}
Our purpose is to construct finite-time implosion from smooth radial data
satisfying
\begin{equation}\label{eq:data-class}
 (\rho_0-1,u_0,\theta_0-1)\in C_c^\infty(\R^3),
 \qquad \inf\rho_0>0,\quad\inf\theta_0>0.
\end{equation}
At each time, the density and temperature depend only on $|x|$, and
the velocity has the form $u(t,x)=u^r(t,|x|)\,x/|x|$ for $x\ne0$.
The pressure satisfies the ideal gas law $p=\Rg\rho\theta$.

\subsection{Previous results}

Matsumura and Nishida~\cite{MN1980} studied the Cauchy problem in
$\mathbb R^3$ near a constant equilibrium $(\bar\rho,0,\bar\theta)$,
where $\bar\rho,\bar\theta>0$. They showed that if the initial
perturbation is sufficiently small in $H^3(\mathbb R^3)$, the solution
exists globally and converges to equilibrium as $t\to\infty$.
Cho and Kim~\cite{CK2006} considered initial densities that may vanish
on an open set. Under suitable regularity and compatibility conditions
on the initial data, they proved local existence and uniqueness of
strong solutions. In three dimensions, small initial energy is compatible with both vacuum
and large oscillations of the density. Huang, Li and Xin~\cite{HLX2012}
used this smallness condition to prove global existence and uniqueness
of classical solutions for the barotropic equations. They treated both
positive and zero far-field densities. For the
full system with heat conduction, Huang and Li~\cite{HL2018} prescribed
positive constant density and temperature at infinity and allowed the
initial density to vanish in the interior. With sufficiently small energy
relative to the far-field state, they obtained a unique global classical
solution for smooth compatible data and global weak solutions under
weaker regularity assumptions. For weak solutions of the barotropic equations, the initial energy can
be arbitrarily large. With the pressure law $p(\rho)=a\rho^\gamma$,
Lions~\cite{Lions1998} proved global existence in three dimensions for
$\gamma\ge9/5$, allowing vacuum in the initial data. Feireisl,
Novotn\'y and Petzeltov\'a \cite{FNP2001} subsequently obtained the same conclusion
for $\gamma>3/2$, a range that includes the monatomic exponent $5/3$.
An account of this result is given in Feireisl~\cite{Feireisl2004},
together with a global existence theory for heat-conducting fluids.
For the full Navier--Stokes--Fourier system, the latter theory gives
variational solutions for large data under growth assumptions on the
pressure and heat conductivity.

For the three-dimensional compressible Euler equations, Sideris~\cite{Sideris1985}
gave integral conditions on a smooth perturbation of a constant state
that force the classical solution to break down in finite time.
Christodoulou~\cite{Christodoulou2007} described the onset of a shock
in a relativistic perfect fluid by following the acoustic characteristics
up to the first singularity. For flows with variable entropy, the
formation of a shock can also be accompanied by the creation of
vorticity. Buckmaster, Shkoller and Vicol~\cite{BSV2023} exhibited this
phenomenon for smooth, initially irrotational data. Luk and
Speck~\cite{LS2024} considered perturbations of a plane-symmetric
simple wave that forms a shock. They proved that the shock still forms
when the perturbation breaks the plane symmetry and introduces both
vorticity and entropy variations.

For a viscous gas without heat conduction, Xin~\cite{Xin1998} proved
that a smooth solution cannot exist for all time if the initial density
has compact support. Xin and Yan~\cite{XY2013} later showed that it
is enough for vacuum to enclose a bounded region of positive mass.
The gas outside that region may extend to infinity. Rozanova~\cite{Rozanova2008} used the moment of inertia to study
rapidly decaying flows with nonzero total momentum. Her result is
conditional on the behavior of the solution over time. In addition
to the spatial decay, she assumes that the entropy is nondecreasing
along particle paths and that its material derivative satisfies a
growth bound. Under these assumptions she rules out global smooth
solutions. Here we construct an imploding solution with positive heat
conductivity. Its initial density and temperature are positive
everywhere and equal the constants in \eqref{eq:far} outside a ball.
Both tend to infinity at the origin as $t\uparrow T_*$.

In radial symmetry, one can also follow the flow through collapse
using similarity variables. Jenssen and Tsikkou~\cite{JT2018} studied
two such Euler flows. In one, a spherical shock converges to the
origin. In the other, the gas closes in on a central vacuum cavity.
In both flows a shock travels outward after collapse. For the full
compressible Navier--Stokes equations, Germain and
Iwabuchi~\cite{GI2021} constructed forward self-similar solutions
with two possible behaviors at the center. One family is smooth with
positive central density, while in the other the density tends to
zero at the origin. For backward self-similar solutions, Germain,
Iwabuchi and L\'eger~\cite{GIL2021} ruled out nontrivial radial
profiles under smallness or suitable integrability assumptions.

Merle, Rapha\"el, Rodnianski and Szeftel~\cite{MRRS2022I,MRRS2022II}
used smooth radial Euler profiles to construct solutions of the
three-dimensional isentropic Navier--Stokes equations whose density
becomes infinite at the origin in finite time. They obtained these
profiles for a discrete sequence of similarity exponents approaching
a critical value. Their viscous construction applies for
$1<\gamma<1+2/\sqrt{3}$, apart from a possible
countable set of exceptional exponents.

Buckmaster, Cao-Labora and G\'omez-Serrano~\cite{BCGS2025} constructed
smooth Euler implosion profiles for every $\gamma>1$. For the diatomic
gas exponent $\gamma=7/5$, they obtained a sequence of profiles and
used those of sufficiently high index to prove implosion for the
isentropic Navier--Stokes equations. Shao, Wang, Wei and
Zhang~\cite{SWWZ2025} proved viscous implosion for the monatomic gas
exponent $\gamma=5/3$, where the earlier profile construction
degenerates. In the full system considered here, the rescaled solution
approaches an Euler profile in a shrinking neighborhood of the origin.
The viscous and heat-conduction terms retain their dependence on
rescaled time.

Cao-Labora, G\'omez-Serrano, Shi and Staffilani~\cite{CGSS2026}
constructed imploding solutions of the three-dimensional compressible
Euler and Navier--Stokes equations from smooth nonradial data. Their
construction applies both on the torus and in the whole space. In
$\mathbb R^3$ the initial density can be bounded away from zero.
For the two-dimensional compressible Euler equations, Chen, Cialdea,
Shkoller and Vicol~\cite{CCSV2026Vorticity} constructed flows with
swirl whose vorticity becomes unbounded at the center of implosion.
Jiajie Chen~\cite{Chen2025Vorticity} extended this construction to
dimensions $d\ge3$. In these examples the first singularity forms
on a $(d-2)$-sphere, hence on a circle in three dimensions.

Chen, Liu and Zhu~\cite{CLZ2026} constructed imploding solutions of
the three-dimensional compressible Navier--Stokes equations for
viscosity coefficients proportional to $\rho^\alpha$. Their construction
applies when $\alpha$ lies below a threshold determined by the
adiabatic exponent. The initial data are smooth and the density is
everywhere positive, yet it becomes unbounded at the origin in finite
time. Implosion persists in the presence of capillarity for a range
of small positive $\alpha$. In the Navier--Stokes--Korteweg solutions
of Huang and Gu~\cite{HG2026}, the initial density is bounded away
from zero, and the rescaled flow converges to an Euler implosion
profile as the singular time approaches.

For radial nonisentropic Euler flow, Chen, Shkoller and
Vicol~\cite{CSV2026} found a family of smooth implosion profiles and
computed their similarity exponents explicitly. For the ground state,
they proved stability under small radial perturbations subject to one
scalar compatibility condition. The evolution after collapse was
studied in three dimensions by Chen, Cialdea, Shkoller and
Vicol~\cite{CCSV2026Explosions}. Their weak continuation is forward
self-similar, with a spherical shock issuing from the origin at the
time of collapse. A different phenomenon occurs for the regular
isentropic implosion profiles studied by Cicortas, Rodnianski and
Sandine~\cite{CRS2026}. They showed that small perturbations can grow
along the backward sonic cone and produce a shock before the
implosion time.

In this paper we construct solutions of the full compressible
Navier--Stokes equations that blow up in finite time. Before turning
to the construction, we recall several continuation criteria that
guide our choice of a blowup mechanism. Under
the viscosity condition $\lambda<7\mu$, Sun, Wang and
Zhang~\cite{SWZ2011ARMA} proved that a strong solution can be continued
as long as $\rho$, $\rho^{-1}$ and $\theta$ remain bounded.
Huang and Li~\cite{HL2013} obtained a criterion in terms of the density
and velocity. For the Cauchy problem with zero far-field temperature,
it suffices that $\rho$ remain bounded above and that
$u\in L^s(0,T;L^r)$ for some $3<r\le\infty$ with $2/s+3/r\le1$.
For the Cauchy problem with far-field temperature $\theta_\infty$,
Feireisl, Wen and Zhu~\cite{FWZ2024} proved continuation under the
physical viscosity conditions provided that $\rho$ is bounded above
and $\theta-\theta_\infty\in L^s(0,T;L^r)$ for some
$3/2<r\le\infty$ and $1\le s\le\infty$ with $2/s+3/r\le2$.
Taking $r=s=\infty$, one sees that at least one of the density and
the temperature must become unbounded at a finite maximal time.
This raises the question of whether both can blow up at the same point.
For an ideal gas, the isentropic law $\theta=C\rho^{\gamma-1}$ suggests
how this might happen: compression that drives up the density also
raises the temperature. We therefore look for a radial implosion of
the full system in which both quantities tend to infinity at the
origin as $t\uparrow T_*$.

For the full system, the thermal equation changes the perturbation problem.
The logarithmic entropy satisfies
\begin{equation}\label{eq:entropy-intro}
 H=\log\theta-(\gamma-1)\log\rho,
 \qquad
 D_tH=\frac{\kappa\Delta\theta+Q(u)}{c_v\rho\theta}.
\end{equation}
The isentropic Euler relation $H=0$ gives $p=\Rg\rho^\gamma$.
In \eqref{eq:NS}, however, heat conduction and viscous heating generate
entropy even when $H_0=0$. Extending an Euler implosion to the full system
therefore requires both a high-order thermal estimate and control of this
additional entropy variable.

\subsection{Main results}
Set
\begin{equation}\label{eq:parameters}
 \alpha=\frac{\gamma-1}{2},\qquad \ell=\alpha^{-1},\qquad
 m=\ell+2=\frac{2\gamma}{\gamma-1},\qquad
 r_\nu=\frac{\ell+2}{\ell+1}=\frac{2\gamma}{\gamma+1}.
\end{equation}
The endpoint of the Euler branch used here is
\begin{equation}\label{eq:rstar}
 r_*(\gamma)=
 \begin{cases}
 1+\dfrac{2}{(1+\sqrt\ell)^2},&\ell\ge3,\\[2mm]
 \dfrac{\ell+3}{\ell+\sqrt3},&0<\ell\le3.
 \end{cases}
\end{equation}
The two expressions agree at $\ell=3$; see
\cite{MRRS2022I,BCGS2025,SWWZ2025}.

\begin{proposition}[Dissipative compatibility]\label{thm:window}
Let $\gamma>1$ and $1<r<r_*(\gamma)$. In the similarity variables of
Section~\ref{sec:similarity}, viscosity, heat conduction and viscous heating
have the common factor $e^{-\delta s}$, where
\begin{equation}\label{eq:delta}
 \delta=\frac{(\ell+1)r-(\ell+2)}r.
\end{equation}
Moreover,
\begin{equation}\label{eq:sharp-window}
 \exists r\in(1,r_*)\colon\delta>0
 \quad\Longleftrightarrow\quad
 1<\gamma<\gamma_c:=1+\frac2{\sqrt3}.
\end{equation}
Every $r\in(1,r_*)$ also satisfies $m(r-1)<2$.
At $\gamma=\gamma_c$, one has $r_\nu=r_*$ and $\delta<0$ for $r<r_*$.
\end{proposition}

Proposition~\ref{thm:window} determines the algebraic range compatible with
a decaying viscous perturbation on this Euler branch. The smooth profiles
and their repulsivity properties are specified in
Definition~\ref{def:profile}. With this input, the main construction is
as follows.

\begin{theorem}[Implosion for the full system]\label{thm:transfer}
Assume Definition~\ref{def:profile} and fix physical coefficients satisfying
\eqref{eq:coeff}. There exist radial initial data satisfying
\eqref{eq:data-class} such that the classical solution of \eqref{eq:NS}
has a finite maximal time $T_*>0$ and
\begin{equation}\label{eq:blowup}
 \begin{aligned}
 \rho(t,0)&\sim C_\rho(T_*-t)^{-\ell(1-1/r)},&\qquad C_\rho&>0,\\
 \theta(t,0)&\sim C_T(T_*-t)^{-2(1-1/r)},& C_T&>0,
 \end{aligned}
\end{equation}
\begin{equation}\label{eq:velocity-blowup}
 \nabla u(t,0)=-\frac{1-1/r}{3\alpha(T_*-t)}I
                  +o((T_*-t)^{-1})
 \qquad(t\uparrow T_*).
\end{equation}
Here $C_\rho$ and $C_T$ are positive constants independent of $t$,
determined by the chosen Euler profile, the physical coefficients,
and the fixed scaling parameters used in the construction.
For every prescribed $\varepsilon_H>0$ and $E_*>0$, the data can be
chosen so that
\begin{equation}\label{in:entropy-energy-data}
 H_0\in C_c^\infty(\R^3),\qquad
 \|H_0\|_{L^\infty}<\varepsilon_H,\qquad \mathcal E_0>E_*,
\end{equation}
where $\mathcal E_0$ is the relative energy in \eqref{eq:relative-energy}.
\end{theorem}

The profile constructions give the set $\mathcal G_{\rm prof}$ in
\eqref{eq:Gprof}, including $7/5$, $5/3$ and the generic exponents
of~\cite{MRRS2022II}. Section~\ref{sec:range} records the exceptional
set and the scope of the endpoint $\gamma_c$.

\subsection{Outline of the proof}
The basic idea is to regard the full Navier--Stokes system, in
similarity variables, as a perturbation of the nonisentropic
compressible Euler system with entropy transport. The viscous and
thermal terms enter with the decaying prefactor $e^{-\delta s}$.
The inviscid system preserves the constraint $H=0$, under which
$\theta=\rho^{\gamma-1}$ and the equations reduce to the isentropic
Euler system. We take a smooth imploding profile of this reduced
system as the reference state and construct nearby initial data
for the full system in the rescaled variables. In particular,
the initial density and temperature satisfy
\[
 \theta_0=e^{H_0}\rho_0^{\gamma-1},
 \qquad \|H_0\|_{L^\infty}\ll1,
\]
so their relation is a small multiplicative perturbation of the
isentropic law. The entropy correction is chosen together with
the acoustic perturbations through finite-dimensional selection.
The subsequent analysis controls the full evolution near the
isentropic Euler profile, including the entropy generated by
heat conduction and viscous heating. 

In similarity coordinates, set
\begin{equation*}
 P=C_PZ^m,\qquad
 \cR=C_Re^{-h/\gamma}Z^{m-2},\qquad
 \Theta=C_\theta e^{h/\gamma}Z^2,\qquad
 B=\frac{\sqrt{\gamma-1}}{2\gamma}Zh.
\end{equation*}
For $X=(Z,B)$, the thermodynamic identities are
\begin{equation*}
 \cR^{-1}\nabla P=\alpha e^{h/\gamma}Z\nabla Z,
 \qquad
 \Pi f^{\mathsf T}S_2a_X=\Theta_X[f],\qquad \Pi=\cR\Theta.
\end{equation*}
Thus the principal heat term yields
\begin{equation*}
 \kappa\int\phi^N D_N\Theta\,\Delta D_N\Theta
 =-\kappa\int\phi^N|\nabla D_N\Theta|^2
  -\kappa\int D_N\Theta\,\nabla\phi^N\cdot\nabla D_N\Theta.
\end{equation*}
The remaining terms use at most $N$ derivatives of $X$ and the velocity
dissipation. We apply integer-order product estimates as
in~\cite{KP1988}, after normalizing the coefficients on dyadic annuli.

The positive far field requires a uniform comparison with
\begin{equation*}
 A_s(y)=\langle y\rangle^{-q}+d_0e^{-\lambda_0(s-s_0)},
 \qquad q=r-1,\quad\lambda_0=1-r^{-1}.
\end{equation*}
Entropy comparison and mass transport give
\begin{equation*}
 |h|\le C,\qquad Z\asymp A_s,\qquad
 \Ds(e^{-\alpha h/\gamma}Z)
   +(\lambda_0+\alpha\Div V)e^{-\alpha h/\gamma}Z=0.
\end{equation*}
The inequality $mq<2$ allows $mq<2p<2$ in the weighted estimates,
uniformly across the transition to the positive plateau.

The acoustic splitting follows from~\cite{Pazy1983,BCGS2025} and the
repulsivity estimate. The entropy block contributes the central coordinate
$h(s,0)$; its zero-trace radial subspace decays. The selected trajectory
satisfies
\begin{equation*}
 \partial_sh(s,0)=e^{-\delta s}\mathcal Q(s,0),\qquad
 h(s_0,0)=-\int_{s_0}^\infty e^{-\delta s}\mathcal Q(s,0)\dd s.
\end{equation*}
We drive the localized equation by the physical solution's full remainder.
An outgoing energy estimate gives agreement in the core. Stable semigroup
and exterior transport estimates improve the amplitude bounds, while
the weighted energy estimate gives continuation at finite similarity times.
The finite modes are selected by a no-retraction argument.

Section~\ref{sec:similarity} gives the thermodynamic reduction and the
parameter calculation. The Euler profiles are described in
Section~\ref{sec:profile}. Local theory, weighted estimates and pointwise
bounds are proved in Sections~\ref{sec:local-flow}--\ref{sec:pointwise}.
The spectral analysis is carried out in Section~\ref{sec:selection}, and
Section~\ref{sec:construction} completes the proof of
Theorem~\ref{thm:transfer}. The admissible adiabatic exponents are collected
in Section~\ref{sec:range}.

\subsection{Notation}
Unless physical variables are specified, spatial derivatives are taken in
$y\in\R^3$. We write $R=|y|$, $n=y/R$ and
$\langle y\rangle=(1+|y|^2)^{1/2}$. A radial vector field has the form
$V=v(R)n$. Scalar radial functions are identified with their smooth even
extensions through $R=0$. For even $N$, $D_N=\Delta^{N/2}$; the material
derivatives are denoted by $D_t$ and $\Ds$.
The relation $A\lesssim B$ means $A\le CB$, and $A\asymp B$ means that
both inequalities hold. Constants may depend on the fixed profile,
physical coefficients and indicated differentiation orders. Unless stated
otherwise, they are independent of elapsed similarity time, the positive
plateau and the cap used in the weighted estimates. Their order of choice
is given in Section~\ref{sec:construction}.

\section{Equations in similarity variables}\label{sec:similarity}
\subsection{Energy and entropy identities}
Write
\begin{equation}\label{td:stress}
 \mathbb T=2\mu Du+\lambda(\Div u)I,
 \qquad \Div\mathbb T=\LL u,
 \qquad \mathbb T:\nabla u=Q(u).
\end{equation}
The trace-free decomposition in dimension three gives
\begin{equation}\label{td:positive-heating}
 Q(u)=2\mu\left|Du-\frac{\Div u}{3}I\right|^2
       +\left(\lambda+\frac{2\mu}{3}\right)(\Div u)^2\ge0.
\end{equation}
In particular, the borderline bulk-viscosity value
$2\mu+3\lambda=0$ is allowed. The Lam\'e operator is nevertheless
strongly elliptic, since
\begin{equation}
 \mu+\lambda\ge\mu/3,\qquad 2\mu+\lambda\ge4\mu/3,
 \qquad
 -\int u\cdot\LL u
 =\int\{\mu|\nabla u|^2+(\mu+\lambda)(\Div u)^2\}.
\end{equation}
The following identities hold for smooth positive solutions. Integrated
identities are understood in the finite-relative-energy class.

Let $D_t=\partial_t+u\cdot\nabla$ and $p=\Rg\rho\theta$.
The first and third equations of \eqref{eq:NS} imply
\begin{align}\label{td:material-log}
 D_t\log\rho&=-\Div u,\notag\\
 D_t\log\theta&=-(\gamma-1)\Div u+
          \frac{\kappa\Delta\theta+Q(u)}{c_v\rho\theta}.
\end{align}
Consequently, for the dimensionless entropy
\begin{equation}\label{td:H-definition}
 H=\log\theta-(\gamma-1)\log\rho,
 \qquad \theta=e^H\rho^{\gamma-1},
\end{equation}
we obtain
\begin{align}\label{eq:entropy-calculation}
 D_tH
 &=\frac{D_t\theta}{\theta}-(\gamma-1)\frac{D_t\rho}{\rho}\notag\\
 &=-\frac{\Rg}{c_v}\Div u+
 \frac{\kappa\Delta\theta+Q(u)}{c_v\rho\theta}
       +(\gamma-1)\Div u\notag\\
 &=\frac{\kappa\Delta\theta+Q(u)}{c_v\rho\theta}.
\end{align}
For the Euler equations, $\mu=\lambda=\kappa=0$ and $D_tH=0$.
For \eqref{eq:NS}, $H(0)=0$ does not imply $H(t)=0$.

Multiplying \eqref{eq:entropy-calculation} by $c_v\rho$ and using
mass conservation yields the local entropy balance
\begin{equation}\label{td:entropy-conservative}
 \partial_t(c_v\rho H)+\Div(c_v\rho Hu)
 =\kappa\Div\left(\frac{\nabla\theta}{\theta}\right)
  +\frac{\kappa|\nabla\theta|^2}{\theta^2}+\frac{Q(u)}{\theta}.
\end{equation}
Indeed,
\begin{equation}
 \frac{\Delta\theta}{\theta}
 =\Div(\theta^{-1}\nabla\theta)+\theta^{-2}|\nabla\theta|^2.
\end{equation}
The production terms are nonnegative; $D_tH$ need not be, owing to
the heat flux.

The kinetic and internal energy balances read
\begin{align}
 \partial_t\!\left(\frac12\rho|u|^2\right)
 +\Div\!\left(\frac12\rho|u|^2u\right)
 +u\cdot\nabla p&=\Div(\mathbb T u)-Q(u),\notag\\
 \partial_t(c_v\rho\theta)+\Div(c_v\rho\theta u)
 +p\Div u&=\kappa\Delta\theta+Q(u).
\end{align}
Adding them gives, with $\mathcal E=\frac12\rho|u|^2+c_v\rho\theta$,
\begin{equation}\label{td:total-energy}
 \partial_t\mathcal E+\Div((\mathcal E+p)u)
       =\Div(\mathbb T u+\kappa\nabla\theta).
\end{equation}
At the positive far field $(1,0,1)$ the corresponding finite functional is
\begin{equation}\label{td:free-energy}
 \mathcal F(t)=\int_{\R^3}
 \left\{\frac12\rho|u|^2+
 \Rg(\rho\log\rho-\rho+1)
 +c_v\rho(\theta-\log\theta-1)\right\}\dd x.
\end{equation}
The combination of \eqref{td:total-energy}, mass conservation and
\eqref{td:entropy-conservative} gives the formal identity
\begin{equation}\label{td:free-dissipation}
 \frac{\dd}{\dd t}\mathcal F(t)
 +\int_{\R^3}\left(\frac{Q(u)}{\theta}
              +\frac{\kappa|\nabla\theta|^2}{\theta^2}\right)\dd x=0.
\end{equation}
Each summand in \eqref{td:free-energy} is nonnegative.
The construction imposes no smallness condition on this functional.

\subsection{Similarity variables}
Fix $1<r<r_*(\gamma)$ and put
\begin{equation}\label{eq:scaling}
 \tau=T-t,\quad s=-\log\tau,\quad y=x/\tau^\beta,
 \quad\beta=r^{-1},\quad\la=1-\beta,\quad a=\ell\la.
\end{equation}
Thus $\beta+\la=1$, $2\alpha a=2\la$, and $q:=r-1=\la/\beta$.
Write
\begin{equation}\label{eq:ansatz}
 \rho=\tau^{-a}\cR(s,y),\quad
 u=\tau^{-\la}V(s,y),\quad
 \theta=\tau^{-2\la}\Theta(s,y),\qquad P=\Rg\cR\Theta.
\end{equation}
The rescaled material derivative is
\begin{equation}
 W=\beta y+V,\qquad \Ds=\partial_s+W\cdot\nabla_y.
\end{equation}
Since $\partial_ts=\tau^{-1}$ and
$\partial_ty=\beta\tau^{-1}y$, for $f(t,x)=\tau^{-b}F(s,y)$,
\begin{equation}\label{eq:chain}
 D_tf=\tau^{-b-1}(\Ds F+bF),\quad
 \nabla_x f=\tau^{-b-\beta}\nabla_yF,\quad
 \Delta_xf=\tau^{-b-2\beta}\Delta_yF.
\end{equation}
In particular,
\begin{equation}\label{eq:heat-scale}
 \nabla_xu=\tau^{-1}\nabla_yV,\qquad
 Q(u)=\tau^{-2}Q(V),\qquad
 \Delta_x\theta=\tau^{-2}\Delta_y\Theta.
\end{equation}
The powers of $\tau$ in the two equations are
\begin{equation}\label{td:scaling-powers}
 \begin{array}{c|c|c}
 &\text{inertia and pressure}&\text{dissipative terms}\\\hline
 \text{momentum}&-a-\la-1&-\la-2\beta\\
 \text{temperature}&-a-2\la-1&-2
 \end{array}
 \qquad a+2\la-1=a+1-2\beta.
\end{equation}
Dividing by the inertial factors gives
\begin{equation}\label{eq:scaled}
\left\{\begin{aligned}
 &\Ds\cR+a\cR+\cR\Div V=0,\\
 &\Ds V+\la V+\cR^{-1}\nabla P
        =\eps\cR^{-1}\LL V,\\
 &c_v\cR(\Ds\Theta+2\la\Theta)
        =-P\Div V+\eps\{\kappa\Delta\Theta+Q(V)\},\\
 &\eps=e^{-\delta s},\qquad
 \delta=a+1-2\beta=\frac{(\ell+1)r-(\ell+2)}r.
\end{aligned}\right.
\end{equation}
Here $\mu,\lambda,\kappa$ are constant.

\subsection{Admissible similarity exponents}
The condition $\delta>0$ is equivalent to
\begin{equation}\label{td:rnu}
 r>r_\nu=\frac{\ell+2}{\ell+1}.
\end{equation}
We compute the intersection with the smooth Euler branch.
For $\ell\ge3$, writing $z=\sqrt\ell$ gives
\begin{equation}\label{eq:gap-lower}
 r_*-r_\nu
 =\frac{2}{(z+1)^2}-\frac1{z^2+1}
 =\frac{(z-1)^2}{(z+1)^2(z^2+1)}>0.
\end{equation}
For $0<\ell\le3$ the same subtraction gives
\begin{align}\label{eq:gap-upper}
 r_*-r_\nu
 &=\frac{(\ell+3)(\ell+1)-(\ell+2)(\ell+\sqrt3)}
         {(\ell+\sqrt3)(\ell+1)}\notag\\
 &=\frac{(2-\sqrt3)(\ell-\sqrt3)}{(\ell+\sqrt3)(\ell+1)}.
\end{align}
Therefore
\begin{equation}\label{eq:gamma-max}
 r_\nu<r_*\iff\ell>\sqrt3\iff
 1<\gamma<1+\frac2{\sqrt3},\qquad
 \gamma_c=2.154700538\ldots.
\end{equation}
For $\ell\le\sqrt3$ and $r<r_*$, one has $\delta<0$.

The spatial estimates require another strict inequality, $mq<2$.
It introduces no further restriction on this branch. Indeed,
\begin{equation}\label{eq:tail-gap1}
 2-(\ell+2)(r_*-1)
 =\frac{2(2\sqrt\ell-1)}{(1+\sqrt\ell)^2}>0\quad(\ell\ge3),
\end{equation}
and
\begin{equation}\label{eq:tail-gap2}
 2-(\ell+2)(r_*-1)
 =\frac{(\sqrt3-1)\ell+4\sqrt3-6}{\ell+\sqrt3}>0
 \quad(0<\ell\le3).
\end{equation}
Here $4\sqrt3-6>0$. Since $r<r_*$, this proves
Proposition~\ref{thm:window}.

Some useful special values are
\begin{equation}\label{eq:physical-exponents}
 \begin{array}{c|c|c|c}
 \gamma&\ell&r_\nu&r_*\\\hline
 7/5&5&7/6&(7-\sqrt5)/4\\
 5/3&3&5/4&3-\sqrt3\\
 2&2&4/3&5/(2+\sqrt3)
 \end{array}
\end{equation}
A profile used in the construction must have its exponent in the
corresponding interval. The available profile families are described
in Section~\ref{sec:profile}.

\subsection{Pressure--entropy coordinates and their inverse}
Define
\begin{equation}\label{eq:Zh}
 h=\log\frac{P}{\Rg\cR^\gamma},\qquad
 Z=\frac{\sqrt{\gamma\Rg}}\alpha
       \left(\frac P{\Rg}\right)^{\alpha/\gamma}.
\end{equation}
The identity $(\gamma-1)a=2\la$ shows directly that
\begin{equation}
 H(t,x)=h(s,y).
\end{equation}
Put
\begin{equation}\label{eq:constants}
 C_R=\left(\frac{\alpha^2}{\gamma\Rg}\right)^{1/(2\alpha)},\quad
 C_\theta=\frac{\alpha^2}{\gamma\Rg},\quad C_P=\Rg C_RC_\theta.
\end{equation}
Since $m=\gamma/\alpha=\ell+2$, the inverse map is
\begin{equation}\label{eq:reconstruction}
 \cR=C_Re^{-h/\gamma}Z^{m-2},\qquad
 \Theta=C_\theta e^{h/\gamma}Z^2,\qquad P=C_PZ^m.
\end{equation}
In particular, this map is a smooth diffeomorphism on
$\{Z>0,\ h\in\R\}$ onto the positive thermodynamic quadrant.
Its logarithmic differential is
\begin{equation}\label{td:log-jacobian}
 \binom{\dd\log\cR}{\dd\log\Theta}
 =\begin{pmatrix}m-2&-1/\gamma\\2&1/\gamma\end{pmatrix}
   \binom{\dd\log Z}{\dd h},
 \qquad \det=\frac m\gamma=\frac1\alpha>0.
\end{equation}
On compact subsets of $\{Z>0\}$, this transformation and its inverse
have bounded derivatives.

Set $K=\kappa\Delta\Theta+Q(V)$. Since $P=\Rg\cR\Theta$,
\begin{align*}
 \Ds P
 &=\Rg\Theta\Ds\cR+\Rg\cR\Ds\Theta\\
 &=-(a+2\la)P-\gamma P\Div V+\eps(\gamma-1)K.
\end{align*}
Using $a+2\la=m\la$, we obtain
\begin{equation}\label{td:pressure-equation}
 \Ds P+m\la P+\gamma P\Div V=\eps(\gamma-1)K.
\end{equation}
Moreover,
\begin{equation}
 \cR^{-1}\nabla P
 =\frac{mC_P}{C_R}e^{h/\gamma}Z\nabla Z
 =\alpha e^{h/\gamma}Z\nabla Z.
\end{equation}
With
\begin{equation}\label{eq:source}
 \mathcal Q=\frac{(\gamma-1)(\kappa\Delta\Theta+Q(V))}{P},
\end{equation}
the transformed equations are
\begin{equation}\label{eq:Zh-system}
\left\{\begin{aligned}
 \Ds V+\la V+\alpha e^{h/\gamma}Z\nabla Z
   &=\eps\cR^{-1}\LL V,\\
 \Ds Z+\la Z+\alpha Z\Div V
   &=\eps\frac\alpha\gamma Z\mathcal Q,\\
 \Ds h&=\eps\mathcal Q.
\end{aligned}\right.
\end{equation}
In these coordinates the pressure force contains no derivative of $h$.

\subsection{The thermal symmetrizer}
Introduce the weighted entropy variable
\begin{equation}\label{eq:B}
\begin{split}
    d=\sqrt{\gamma-1},\quad c=\frac d{2\gamma},\quad
 B=cZh,\quad b=B/Z=ch,
 \\
 e=\exp\{2b/d\}=\exp\{h/\gamma\},\quad X=(Z,B).
\end{split}
\end{equation}
The product rule and $d^2=2\alpha$ yield
\begin{equation}\label{eq:B-system}
 \Ds B+(\la+\alpha\Div V)B
 =\eps cZ(1+db)\mathcal Q.
\end{equation}
Combining the $Z$-equation in \eqref{eq:Zh-system} with
\eqref{eq:B-system}, we obtain
\[
 \Ds X+(\la+\alpha\Div V)X
 =\eps\frac{(\gamma-1)Z}{P}
 \begin{pmatrix}
  \alpha/\gamma\\
  c(1+db)
 \end{pmatrix}
 \bigl(\kappa\Delta\Theta+Q(V)\bigr).
\]
Since $cd=\alpha/\gamma$, we write this system as
\begin{equation}\label{eq:aX}
 \begin{gathered}
  \Ds X+(\la+\alpha\Div V)X=\eps\mathcal N_X,
  \qquad \mathcal N_X=a_XK,\\
  a_X=\frac{c(\gamma-1)Z}{P}
       \begin{pmatrix}d\\1+db\end{pmatrix},
  \qquad K=\kappa\Delta\Theta+Q(V).
 \end{gathered}
\end{equation}
Define
\begin{equation}\label{eq:S}
 S_2=e\begin{pmatrix}1+b^2&-b\\-b&1\end{pmatrix},\quad
 S=\operatorname{diag}(I_3,S_2),\quad \Pi=P/\Rg=\cR\Theta.
\end{equation}
For $f=(f_Z,f_B)$,
\begin{equation}\label{td:positive-S}
 f^{\mathsf T}S_2f=e\{f_Z^2+(f_B-bf_Z)^2\}.
\end{equation}
Thus $S_2$ is positive definite, with uniform upper and lower bounds
whenever $|b|$ is bounded. 
Let $R=|y|>0$, $n=y/R$, and write
\[
 V=v(R)n,\qquad w=\beta R+v,\qquad
 U_R=(v,Z,B)^{\mathsf T}.
\]
Since $\Div V=v_R+2v/R$, the radial equations take the form
\[
 \partial_sU_R+A_R\partial_RU_R+
 \begin{pmatrix}
  \la v\\
  (\la+2\alpha v/R)Z\\
  (\la+2\alpha v/R)B
 \end{pmatrix}
 =
 \eps
 \begin{pmatrix}
  \cR^{-1}(\LL V)\cdot n\\
  a_XK
 \end{pmatrix},
 \qquad K=\kappa\Delta\Theta+Q(V),
\]
where
\begin{equation}\label{td:principal-direction}
 A_R=
 \begin{pmatrix}
  w&\alpha eZ&0\\
  \alpha Z&w&0\\
  \alpha B&0&w
 \end{pmatrix}.
\end{equation}
The radial formulas extend through $R=0$ by smoothness:
$v$ is odd, $Z,B$ are even, and $v/R$ has the limit $v_R(0)$.

Set $S_R=\operatorname{diag}(1,S_2)$. Using $B=bZ$, we find
\[
 S_2\binom ZB
 =e
 \begin{pmatrix}
  1+b^2&-b\\
  -b&1
 \end{pmatrix}
 \binom Z{bZ}
 =e\binom Z0.
\]
Consequently,
\[
 S_RA_R
 =wS_R+\alpha eZ
 \begin{pmatrix}
  0&1&0\\
  1&0&0\\
  0&0&0
 \end{pmatrix}
\]
is symmetric. Together with the positive definiteness of $S_R$,
this gives a symmetrizer for the radial first-order system.
The three characteristic speeds are
\[
 w,\qquad w-\alpha\sqrt e\,Z,\qquad
 w+\alpha\sqrt e\,Z.
\]

We next check how this symmetrizer acts on heat conduction.
For an increment $f=(f_Z,f_B)^{\mathsf T}$, denote the
differential of the temperature by
\[
 \Theta_X[f]
 :=\Theta_Z f_Z+\Theta_B f_B
 =(\nabla_X\Theta)^{\mathsf T}f.
\]
Since
\[
 \Theta(Z,B)=C_\theta
       \exp\!\left(\frac{2B}{dZ}\right)Z^2,
\]
differentiation with respect to the independent variables
$Z$ and $B$ gives
\begin{equation}\label{td:temperature-differential}
 \Theta_Z=\frac{2\Theta}{Z}\left(1-\frac bd\right),
 \qquad
 \Theta_B=\frac{2\Theta}{dZ}.
\end{equation}
In particular,
\[
 \nabla_X\Theta=\frac{2\Theta}{dZ}\binom{d-b}{1}.
\]

On the other hand,
\[
 \begin{pmatrix}
  1+b^2&-b\\
  -b&1
 \end{pmatrix}
 \binom d{1+db}
 =\binom{d-b}{1}.
\]
Recalling $\Pi=P/\Rg$ and
$c(\gamma-1)/\Rg=2C_\theta/d$, we obtain
\[
 \Pi S_2a_X
 =\frac{c(\gamma-1)eZ}{\Rg}\binom{d-b}{1}
 =\frac{2\Theta}{dZ}\binom{d-b}{1}
 =\nabla_X\Theta.
\]
Thus
\begin{equation}\label{eq:pair}
 \Pi f^{\mathsf T}S_2a_X=\Theta_X[f].
\end{equation}

To identify the principal diffusion matrix, expand
\[
 \Delta\Theta
 =(\nabla_X\Theta)^{\mathsf T}\Delta X
 +\sum_{i,j=1}^2
   \Theta_{X_iX_j}\nabla X_i\cdot\nabla X_j.
\]
Hence the principal second-order part of
$\kappa a_X\Delta\Theta$ has coefficient matrix
\[
 D_{\rm th}
 =\kappa a_X(\nabla_X\Theta)^{\mathsf T}.
\]
The preceding identity gives
\[
 \Pi S_2D_{\rm th}
 =\kappa\nabla_X\Theta(\nabla_X\Theta)^{\mathsf T}.
\]
Equivalently,
\begin{equation}\label{td:thermal-square}
 \Pi f^{\mathsf T}S_2a_X\,\Theta_X[f]
 =|\Theta_X[f]|^2.
\end{equation}
The symmetrized thermal matrix is therefore positive
semi-definite and has rank one. Heat conduction dissipates
the temperature combination $\Theta_X[f]$; it does not
control all thermodynamic directions.

For a first spatial derivative,
$\Theta_X[\partial_jX]=\partial_j\Theta$.
At higher orders, the chain-rule remainder in
\[
 D_N\Theta=\Theta_X[D_NX]+C_{D_N}
\]
must also be estimated. This remainder is treated in
Section~\ref{le:section}.
\subsection{A transported density power}
Let
\begin{equation}\label{td:DY}
 Y=e^{-h/\gamma},\qquad D=Y^\alpha Z.
\end{equation}
Then
\begin{align}
 \frac{\Ds D}{D}
 &=\frac{\Ds Z}{Z}-\frac\alpha\gamma\Ds h\notag\\
 &=-\la-\alpha\Div V+
      \eps\frac\alpha\gamma\mathcal Q
      -\eps\frac\alpha\gamma\mathcal Q,
\end{align}
and hence
\begin{equation}\label{eq:masspower}
 \Ds D+(\la+\alpha\Div V)D=0,\qquad
 D=C_R^{-\alpha}\cR^\alpha.
\end{equation}
The entropy bound and \eqref{eq:masspower} will give the lower bound
for $Z$ in Section~\ref{sec:pointwise}.

\section{Euler profiles}\label{sec:profile}
\subsection{Stationary Euler profiles}
Setting $\eps=0$ in \eqref{eq:Zh-system} and taking $h=0$ gives
\begin{equation}\label{pr:euler-dynamic}
 \Ds V+\la V+\alpha Z\nabla Z=0,\qquad
 \Ds Z+\la Z+\alpha Z\Div V=0.
\end{equation}
A stationary profile is a solution of
\begin{equation}\label{eq:Euler-profile}
 \bar W\cdot\nabla\bar V+\la\bar V+\alpha\bar Z\nabla\bar Z=0,
 \qquad
 \bar W\cdot\nabla\bar Z+\la\bar Z+\alpha\bar Z\Div\bar V=0,
 \quad\bar W=\beta y+\bar V.
\end{equation}
The associated physical background is
\begin{equation}\label{pr:physical-background}
 \begin{aligned}
 \rho_E(t,x)&=C_R\tau^{-a}\bar Z(x/\tau^\beta)^{m-2},\\
 u_E(t,x)&=\tau^{-\la}\bar V(x/\tau^\beta),\\
 \theta_E(t,x)&=C_\theta\tau^{-2\la}\bar Z(x/\tau^\beta)^2.
 \end{aligned}
\end{equation}
Then $\theta_E=\rho_E^{\gamma-1}$ and $(\rho_E,u_E,\theta_E)$ solves
the full Euler equations. Its viscous and thermal residuals are computed
below. Section~\ref{sec:construction} imposes positive far fields on the
initial data.

For $R=|y|$ and $n=y/R$, write
\begin{equation}
 \bar V=\bar v(R)n,\qquad \bar Z=\bar Z(R),\qquad
 \bar w=\beta R+\bar v.
\end{equation}
The radial identities are
\begin{equation}\label{pr:radial-identities}
 \Div\bar V=\bar v'+2\bar v/R,\qquad
 \nabla\bar Z=\bar Z'n,\qquad
 (\bar W\cdot\nabla)\bar V=\bar w\bar v'n.
\end{equation}
Consequently the profile equations are
\begin{equation}\label{pr:radial-ode}
 \begin{pmatrix}\bar w&\alpha\bar Z\\\alpha\bar Z&\bar w\end{pmatrix}
 \binom{\bar v'}{\bar Z'}
 =-\binom{\la\bar v}{\la\bar Z+2\alpha\bar Z\bar v/R}.
\end{equation}
The coefficient determinant is
$\bar w^2-\alpha^2\bar Z^2$. Smooth crossing of the sonic locus is supplied by the Euler-profile
constructions cited below.

\subsection{Profile assumptions}
\begin{definition}[Admissible profile data]\label{def:profile}
A profile datum consists of $(\gamma,r,\bar V,\bar Z)$ with
$\gamma>1$, $r_\nu<r<r_*(\gamma)$, and a smooth radial solution of
\eqref{eq:Euler-profile}. We require $\bar Z>0$ and, with $q=r-1$,
\begin{gather}\label{eq:profile-bounds}
 C^{-1}\langle R\rangle^{-q}\le\bar Z(R)\le C\langle R\rangle^{-q},
 \qquad
 |\nabla^j(\bar V,\bar Z)|\le C_j\langle R\rangle^{-q-j}
 \quad(j\ge0),\\
 \bar w'-\alpha|\bar Z'|\ge\sigma_0>0 \quad(R\ge 0), \qquad
 \bar w,\ \bar w\pm\alpha\bar Z\ge c_0R\quad(R\ge R_o).
 \notag
\end{gather}
The acoustic operator is realized on radial $H_0^k(B_{R_5})$, with
$k$ an even integer chosen sufficiently large and a fixed $R_5>R_o$.
Its cutoff form is
\begin{equation}\label{eq:acoustic-generator}
 A=\chi_2L_\ac-J(1-\chi_1)I,
 \qquad H_\ac=E_-\oplus E_+,
\end{equation}
where the cutoffs are identically one on a smaller strictly outgoing ball
and vanish suitably near the outer boundary. The required spectral
properties are
\begin{equation}\label{eq:acoustic-spectrum}
 \norm{e^{tA_-}}\le C e^{-\nu_a t},\qquad
 \dim E_+<\infty,\qquad \Re\sigma(A_+)\ge0.
\end{equation}
Here $J>0$, $\nu_a>0$, and the projections are fixed after the profile.
The precise realization and its estimates are discussed in
Section~\ref{sec:selection}.
\end{definition}

The lower bound on $\bar w'$ implies
\begin{equation}\label{pr:w-positive}
 \bar w(R)=\int_0^R\bar w'(z)\dd z\ge\sigma_0R.
\end{equation}
At the center,
\begin{equation*}
 \bar w(0)-\alpha\bar Z(0)=-\alpha\bar Z(0)<0.
\end{equation*}
Thus an outgoing acoustic boundary must lie outside the sonic region.
The tail bounds give
\begin{equation}\label{pr:far-speeds}
 \bar w\pm\alpha\bar Z
       =\beta R+O(R^{-q}),\qquad
 \bar w'=\beta+O(R^{-q-1}).
\end{equation}
For sufficiently large $R_o$, the outgoing bounds follow.

The norms here are ordinary three-dimensional Sobolev norms of smooth
radial scalar fields and smooth radial vector fields. For example,
$\bar v(R)n$ is smooth at the origin when $\bar v$ is odd with the usual
compatibility of its Taylor expansion. All radial norms retain the
three-dimensional volume measure.

\subsection{Available profile families}
The high-index profiles of~\cite{MRRS2022I,MRRS2022II} form discrete
sequences of exponents approaching the branch endpoint. Their profile
construction, repulsivity and stability statements have distinct roles.
For the generic range, the relevant repulsivity is recorded in
\cite[Theorem 2.3, item 5, and Lemma 2.4]{MRRS2022II}; it is also
summarized in~\cite[Section 1.3, (1.10)--(1.13)]{CGSS2026}.
The exceptional set in the parameter $\ell$ must be retained.

For $\gamma=7/5$, Theorem 1.2, Lemmas A.33, A.36, A.39 and Section 7
of~\cite{BCGS2025} provide the high-index family and the corresponding
radial estimates. For $\gamma=5/3$, Theorem 1.1
of~\cite{SWWZ2025} treats the degenerate monatomic case and supplies
high-index profiles with the repulsivity properties needed here.
In the convention with similarity time $s_E=-r^{-1}\log(T-t)$, the
profiles $(U_E,S_E)$ satisfy
\begin{equation*}
 \begin{aligned}
 (y+U_E)\cdot\nabla U_E+(r-1)U_E+\alpha S_E\nabla S_E&=0,\\
 (y+U_E)\cdot\nabla S_E+(r-1)S_E+\alpha S_E\Div U_E&=0.
 \end{aligned}
\end{equation*}
Writing $U_E=U_E^r(R)n$, the conversion to \eqref{eq:Euler-profile} is
\begin{equation}\label{pr:normalization}
 \begin{gathered}
 s_E=\beta s,\qquad \bar V=\beta U_E,\quad\bar Z=\beta S_E,\\
 \bar w'-\alpha|\bar Z'|
 =\beta\bigl(1+(U_E^r)'-\alpha|S_E'|\bigr).
 \end{gathered}
\end{equation}

For a family with the stated estimates and
\begin{equation}\label{pr:sequence}
 r_n<r_*,\qquad r_n\longrightarrow r_*,
\end{equation}
choose $n_0$ so that
\begin{equation}\label{pr:viscous-index}
 n\ge n_0\quad\Longrightarrow\quad
 0<r_*-r_n<\frac{r_*-r_\nu}{2},\qquad
 r_n>\frac{r_*+r_\nu}{2}>r_\nu.
\end{equation}

The all-$\gamma$ existence theorem of~\cite{BCGS2025} provides an
Euler profile for each $\gamma>1$. To apply the present argument, its
exponent must satisfy $r>r_\nu$, together with the repulsivity and
spectral assumptions of Definition~\ref{def:profile}. The profile
families used here are specified in Section~\ref{sec:range}.

\subsection{Origin expansions and the sign of the thermal residual}
Smooth radial symmetry gives expansions
\begin{equation}\label{pr:origin-expansion}
 \bar v(R)=v_1R+O(R^3),\qquad
 \bar Z(R)=z_*+\frac12z_2R^2+O(R^4),\qquad z_*>0.
\end{equation}
The constant term of the second equation in \eqref{eq:Euler-profile}
is
\begin{equation}
 \la z_*+3\alpha v_1z_*=0.
\end{equation}
The coefficient of $R$ in its first equation is
\begin{equation}
 (\beta+v_1)v_1+\la v_1+\alpha z_*z_2=0.
\end{equation}
Since $\beta+\la=1$, we obtain
\begin{equation}\label{eq:origin-jets}
 \bar v'(0)=-a_*,\quad a_*:=\frac\la{3\alpha},\qquad
 \bar w'(0)=c_*:=\beta-a_*>0,\qquad
 \bar Z''(0)=\frac{a_*(1-a_*)}{\alpha z_*}.
\end{equation}
The strict positivity of $c_*$ follows from repulsivity.
As $0<a_*<\beta<1$, the last coefficient is positive.
For a smooth radial scalar $f$, $\Delta f(0)=3f''(0)$. Therefore,
with $\bar\Theta=C_\theta\bar Z^2$,
\begin{align}\label{eq:positive-source}
 \Delta\bar\Theta(0)
 &=3C_\theta(\bar Z^2)''(0)
   =6C_\theta z_*\bar Z''(0)
   =\frac{6C_\theta}{\alpha}a_*(1-a_*)>0,\notag\\
 Q(\bar V)(0)&=2\mu|{-a_*I}|^2+\lambda(-3a_*)^2
                =3(2\mu+3\lambda)a_*^2\ge0.
\end{align}
Hence the central rescaled entropy source is
\begin{equation}\label{pr:Gamma}
 \Gamma_*:=\bar{\mathcal Q}(0)
 =\frac{\gamma-1}{C_Pz_*^m}
 \left\{\frac{6\kappa C_\theta}{\alpha}a_*(1-a_*)
             +3(2\mu+3\lambda)a_*^2\right\}>0.
\end{equation}
The conduction term makes this inequality strict even at the limiting
bulk viscosity $2\mu+3\lambda=0$.

For a solution sufficiently close to the profile in $C^2$ on a fixed
core, continuity gives
\begin{equation}\label{pr:source-positive-near}
 \mathcal Q(s,0)\ge\Gamma_*/2.
\end{equation}
Because $V(s,0)=0$, the entropy at the center satisfies
\begin{equation}\label{pr:center-h-ODE}
 \partial_sh(s,0)=e^{-\delta s}\mathcal Q(s,0).
\end{equation}
If the selected solution has $h(s,0)\to0$, integration from $s_0$ gives
\begin{equation}\label{pr:center-adjustment}
 h(s_0,0)=-\int_{s_0}^{\infty}e^{-\delta s}\mathcal Q(s,0)\dd s<0.
\end{equation}
The integral is finite under the source bounds proved later.
Equation~\eqref{pr:center-adjustment} determines the additional
entropy coordinate in the finite-dimensional selection.

\subsection{Far-field powers and the background residual}
From \eqref{eq:profile-bounds} and \eqref{eq:reconstruction},
\begin{equation}\label{pr:thermo-tails}
 \bar\cR\asymp\langle R\rangle^{-\ell q},\qquad
 \bar\Theta\asymp\langle R\rangle^{-2q},\qquad
 \bar P\asymp\langle R\rangle^{-mq}.
\end{equation}
Differentiation yields
\begin{equation}
 |\LL\bar V|\le C\langle R\rangle^{-q-2},\qquad
 |\Delta\bar\Theta|+Q(\bar V)
       \le C\langle R\rangle^{-2q-2}.
\end{equation}
The corresponding normalized source powers are
\begin{equation}\label{pr:residual-powers}
 \begin{aligned}
 |\bar\cR^{-1}\LL\bar V|
     &\le C\langle R\rangle^{(\ell-1)q-2},\\
 |\bar{\mathcal Q}|
     &\le C\langle R\rangle^{\ell q-2},\\
 |\bar Z\bar{\mathcal Q}|
     &\le C\langle R\rangle^{(\ell-1)q-2}.
 \end{aligned}
\end{equation}
All three exponents are negative, since $(\ell+2)q<2$.

The background forcing is therefore
\begin{equation*}
 \eps\bar\cR^{-1}\LL\bar V,\qquad
 \eps\frac\alpha\gamma\bar Z\bar{\mathcal Q},\qquad
 \eps\bar{\mathcal Q}
\end{equation*}
in the $(V,Z,h)$ equations. The far-field modification enters only through
the initial data.
\section{Local theory and weighted estimates}
\label{ll:section}\label{sec:local-flow}

Let $(\rho_c,0,\theta_c)$ be the state at infinity, with
$\rho_c,\theta_c>0$. In physical variables, write
\begin{equation}\label{ll:perturbation}
 f=(\varrho,u,\vartheta)=(\rho-\rho_c,u,\theta-\theta_c),
 \qquad D_t=\partial_t+u\cdot\nabla .
\end{equation}
Unless otherwise indicated, all spatial integrals are over $\R^3$.

\subsection{Local solvability}

In the variables \eqref{ll:perturbation}, system \eqref{eq:NS} reads
\begin{equation}\label{ll:nonconservative}
 \begin{aligned}
 D_t\varrho+\rho\Div u&=0,\\
 D_tu+\Rg\frac{\theta}{\rho}\nabla\varrho+\Rg\nabla\vartheta
     &=\frac1\rho\LL u,\\
 D_t\vartheta+(\gamma-1)\theta\Div u
     &=\frac{\kappa\Delta\vartheta+Q(u)}{c_v\rho}.
 \end{aligned}
\end{equation}

\begin{proposition}[Local existence]\label{ll:local-solvability}
Let $j\ge3$ be an integer. Suppose
\[
 f_0\in H^j(\R^3),\qquad
 \inf_{\R^3}\rho_0>0,\qquad \inf_{\R^3}\theta_0>0.
\]
Then \eqref{ll:nonconservative} has a unique solution on $[0,T_j]$ with
\[
 f\in C([0,T_j];H^j),\qquad
 (u,\vartheta)\in L^2(0,T_j;H^{j+1}),
\]
and
\begin{equation}\label{ll:state-range}
 0<c_0\le\rho(t,x),\theta(t,x)\le C_0 .
\end{equation}
For fixed $j$, far field and physical coefficients, $T_j$ has a
uniform positive lower bound when
\[
 \|f_0\|_{H^j}+(\inf\rho_0)^{-1}+(\inf\theta_0)^{-1}
\]
is bounded. Radial symmetry is preserved.
\end{proposition}

\begin{proof}
Apply Kawashima~\cite[Theorem~2.9]{Kawashima1983} with $\rho$ as the
hyperbolic variable and $(u,\theta)$ as the parabolic variables.
The source in the density equation is $-\rho\Div u$, and the diffusion
symbol for $(u,\theta)$ is
\[
 \frac1\rho
 \begin{pmatrix}
  \mu|\xi|^2I_3+(\mu+\lambda)\xi\otimes\xi&0\\
  0&(\kappa/c_v)|\xi|^2
 \end{pmatrix}.
\]
It is positive definite for $\xi\ne0$. The lower-order terms are smooth
for $\rho,\theta>0$ and vanish at constant states. The assumed bounds
place the initial states in a fixed compact subset of this region.
Radial symmetry follows from rotation invariance and uniqueness.
For $j=3$ and $\rho_c=\theta_c=1$, see also
Huang and Li~\cite[Lemma~2.1]{HL2018}.
\end{proof}

\subsection{The weighted energy estimate}

For $M\ge0$ and $K\ge1$, set
\begin{equation}\label{ll:weights}
 \omega_M=\langle x\rangle^{2M},\qquad
 \Omega=\Omega_{M,K}=\frac{\omega_M}{1+\omega_M/K},
 \qquad \Omega_{M,\infty}=\omega_M .
\end{equation}
Write
\begin{equation}\label{ll:weighted-norm}
 \|g\|_{j,M,K}^2
 =\sum_{|\beta|\le j}\int\Omega|\partial^\beta g|^2\dd x,
 \qquad
 \|g\|_{j,M}=\|g\|_{j,M,\infty}.
\end{equation}
We denote the space with the latter norm by $H^j_M$ and abbreviate
$|g|_j=\|g\|_{j,M,K}$ when $M,K$ are fixed. We shall use
\begin{equation}\label{ll:weight-properties}
 \tfrac12\le\Omega_{M,K}\uparrow\omega_M,\qquad
 |\nabla\log\Omega_{M,K}|
 =\frac{2M|x|}{(1+|x|^2)(1+\omega_M/K)}
 \le C_M .
\end{equation}

\begin{lemma}[Weighted product estimates]\label{ll:tame-lemma}
For $1\le|\beta|\le j$,
\begin{align}
 |ag|_j
 &\le C\bigl(\|a\|_\infty|g|_j+\|g\|_\infty|a|_j\bigr),
 \label{ll:product}\\
 |[\partial^\beta,a]\nabla g|_0
 &\le C\bigl(\|\nabla a\|_\infty|g|_j
             +\|\nabla g\|_\infty|a-a_c|_j\bigr),
 \label{ll:commutator}
\end{align}
where $a_c$ is constant. If $z$ takes values in a fixed compact set,
$z_c$ is a constant in that set and $F$ is smooth in a neighborhood
of the set, then
\begin{equation}\label{ll:composition}
 |F(z)-F(z_c)|_j\le C_F|z-z_c|_j .
\end{equation}
The constants are independent of $K$.
\end{lemma}

\begin{proof}
On each unit cube centered at $m\in\mathbb Z^3$,
$\Omega(x)\asymp\Omega(m)$ by \eqref{ll:weight-properties}.
Apply the usual product and composition estimates on the cube,
square, multiply by $\Omega(m)$ and sum over $m$.
For \eqref{ll:commutator}, expand
\[
 [\partial^\beta,a]\nabla g
 =\sum_{0<\nu\le\beta}\binom{\beta}{\nu}
       \partial^\nu a\,\nabla\partial^{\beta-\nu}g .
\]
Each product distributes at most $j-1$ derivatives between
$\nabla a$ and $\nabla g$, so the same argument applies.
\end{proof}

Set $f_\beta=(r_\beta,v_\beta,z_\beta)=\partial^\beta f$ and
\[
 S_{\rm ph}=\operatorname{diag}(a_\rho,I_3,a_\theta),
 \qquad a_\rho=\frac{\Rg\theta}{\rho^2},
 \qquad a_\theta=\frac{c_v}{\theta}.
\]
Define
\begin{align}
 \mathcal H_{j,M,K}
 &=\sum_{|\beta|\le j}
   \int\Omega f_\beta^{\mathsf T}S_{\rm ph}f_\beta\dd x,
 \label{ll:physical-energy}\\
 \mathcal D_{j,M,K}
 &=\|\nabla u\|_{j,M,K}^2+\|\nabla\vartheta\|_{j,M,K}^2 .
 \label{ll:physical-dissipation}
\end{align}
By \eqref{ll:state-range},
\begin{equation}\label{ll:energy-equivalence}
 c_S\|f\|_{j,M,K}^2
 \le\mathcal H_{j,M,K}
 \le C_S\|f\|_{j,M,K}^2 .
\end{equation}

\begin{proposition}[Weighted energy inequality]\label{ll:high-order}
Let $j\ge3$, $M\ge0$ and put
\begin{equation}\label{ll:K}
 \mathcal K
 =1+\|(u,\nabla\rho,\nabla u,\nabla\theta)\|_\infty^2
   +\|(\nabla^2u,\nabla^2\theta)\|_\infty^2 .
\end{equation}
For the solution of Proposition~\ref{ll:local-solvability}
and every finite $K\ge1$,
\begin{equation}\label{ll:high-order-bound}
 \frac{\dd}{\dd t}\mathcal H_{j,M,K}
       +c\mathcal D_{j,M,K}
 \le C_{j,M}\mathcal K\,\mathcal H_{j,M,K}
 \qquad\text{for a.e. }t.
\end{equation}
The constants may depend on the state bounds and physical coefficients,
but are uniform in $K$.
\end{proposition}

\begin{proof}
First take $f$ smooth. Write $H=\mathcal H_{j,M,K}$ and
$D=\mathcal D_{j,M,K}$. Apply $\partial^\beta$ to
\eqref{ll:nonconservative} and test the three equations by
$\Omega(a_\rho r_\beta,v_\beta,a_\theta z_\beta)$.

Since $a_\rho\rho=\Rg\theta/\rho$ and
$a_\theta(\gamma-1)\theta=\Rg$, integration by parts gives
\begin{align}
 \int\Omega\frac{\Rg\theta}{\rho}
   (r_\beta\Div v_\beta+v_\beta\cdot\nabla r_\beta)
 &=-\int r_\beta v_\beta\cdot
                \nabla\left(\Omega\frac{\Rg\theta}{\rho}\right),
 \label{ll:rho-u-cancel}\\
 \Rg\int\Omega
   (z_\beta\Div v_\beta+v_\beta\cdot\nabla z_\beta)
 &=-\Rg\int z_\beta v_\beta\cdot\nabla\Omega .
 \label{ll:theta-u-cancel}
\end{align}
In particular, the derivatives of order $j+1$ of $\rho$ cancel.

For the material derivative,
\begin{equation}\label{ll:transport-energy}
 \begin{aligned}
 \sum_{|\beta|\le j}\int\Omega f_\beta^{\mathsf T}S_{\rm ph}D_tf_\beta
 &=\tfrac12 H'
   -\tfrac12\sum_{|\beta|\le j}
       \int\Omega f_\beta^{\mathsf T}\mathcal T f_\beta,\\
 \mathcal T
 &=D_tS_{\rm ph}+(\Div u+u\cdot\nabla\log\Omega)S_{\rm ph}.
 \end{aligned}
\end{equation}
With $F_\theta=(\kappa\Delta\theta+Q(u))/(c_v\rho)$, we have
\begin{equation}\label{ll:material-symmetrizer}
 \frac{D_ta_\rho}{a_\rho}
 =(3-\gamma)\Div u+\frac{F_\theta}{\theta},
 \qquad
 \frac{D_ta_\theta}{a_\theta}
 =(\gamma-1)\Div u-\frac{F_\theta}{\theta}.
\end{equation}
Thus $\|\mathcal T\|_\infty\le C_M\mathcal K$.
By \eqref{ll:commutator}--\eqref{ll:composition}, the first-order
commutators and the terms on the right of
\eqref{ll:rho-u-cancel}--\eqref{ll:theta-u-cancel} contribute
at most $C\mathcal K H$.

For diffusion, put $b=\Omega/\rho$ and $d=\kappa\Omega/(\rho\theta)$.
Then
\begin{align}
 -\int b\,v\cdot\LL v
 &=\int b\bigl(\mu|\nabla v|^2+(\mu+\lambda)|\Div v|^2\bigr)
 \notag\\
 &\quad+\frac\mu2\int\nabla b\cdot\nabla|v|^2
       +(\mu+\lambda)\int(v\cdot\nabla b)\Div v,
 \label{ll:Lame-ibp}\\
 -\int d\,z\Delta z
 &=\int d|\nabla z|^2+\int z\nabla d\cdot\nabla z .
 \label{ll:heat-ibp}
\end{align}
Here
\[
 \mu+\lambda\ge\mu/3,\qquad b,d\asymp\Omega,\qquad
 |\nabla b|+|\nabla d|\le C_M\Omega\mathcal K^{1/2}.
\]
Taking $(v,z)=(v_\beta,z_\beta)$ and summing yields
\[
 -\sum_{|\beta|\le j}
     \int\bigl(b\,v_\beta\cdot\LL v_\beta+d\,z_\beta\Delta z_\beta\bigr)
 \ge cD-C(\mathcal K H)^{1/2}D^{1/2}.
\]

For $g=u,\vartheta$, applying \eqref{ll:commutator} to $\nabla g$ gives
\begin{equation}\label{ll:diffusion-commutator}
 |[\partial^\beta,\rho^{-1}]\nabla^2g|_0
 \le C\bigl(\|\nabla\rho\|_\infty|\nabla g|_j
            +\|\nabla^2g\|_\infty|\varrho|_j\bigr).
\end{equation}
Since $Q$ is quadratic in $\nabla u$,
\begin{align}
 |Q(u)|_j
 &\le C\|\nabla u\|_\infty|\nabla u|_j,
 \label{ll:heating-product}\\
 |\rho^{-1}Q(u)|_j
 &\le C\bigl(\|\nabla u\|_\infty|\nabla u|_j
             +\|\nabla u\|_\infty^2|\varrho|_j\bigr).
 \label{ll:heating-composition}
\end{align}
In the last line we used
$|\rho^{-1}-\rho_c^{-1}|_j\le C|\varrho|_j$.
Pairing these terms with the differentiated solution gives
\[
 \tfrac12 H'+cD
 \le C\mathcal K H+C(\mathcal K H)^{1/2}D^{1/2}
 \le C'\mathcal K H+\tfrac c2 D .
\]

For $H^j$ solutions, mollify the differentiated equations in space
before testing. The first-order Friedrichs commutators tend to zero
in $L^2_{t,x}$ since the coefficients are Lipschitz in $x$.
The diffusion terms pass to the limit in the $H^{-1},H^1$ pairing
since $\nabla(u,\vartheta)\in L^2_tH^j_x$ and $\Omega$ is bounded
for fixed $K$.
\end{proof}

\subsection{Regularity and continuation}

\begin{proposition}[Persistence of smoothness]\label{ll:persistence}
Suppose $f_0\in\bigcap_{j\ge3}H^j$ and $\inf\rho_0,\inf\theta_0>0$.
Then the solution remains smooth throughout the interval of existence
of the positive $H^3$ solution.
\end{proposition}

\begin{proof}
Fix a compact interval $[0,T]$ of the positive $H^3$ solution.
The embeddings $H^3\hookrightarrow W^{1,\infty}$ and
$H^4\hookrightarrow W^{2,\infty}$ give
\begin{equation}\label{ll:K-integral}
 \int_0^T\mathcal K\,\dd t
 \le CT\left(1+\sup_{t\le T}\|f(t)\|_{H^3}^2\right)
       +C\int_0^T\|(u,\vartheta)\|_{H^4}^2\dd t
 <\infty .
\end{equation}
Fix $j>3$. By uniqueness, the $H^j$ and $H^3$ solutions agree on
their common interval. There \eqref{ll:high-order-bound} with $M=0$
gives
\begin{equation}\label{ll:common-high}
 \|f(t)\|_{H^j}^2
 \le C_j\|f_0\|_{H^j}^2
       \exp\!\left(C_j\int_0^T\mathcal K\,\dd s\right).
\end{equation}
By Proposition~\ref{ll:local-solvability}, the local existence time
at order $j$ is therefore bounded below at every restart. Hence the
$H^j$ solution reaches $T$. Time regularity follows from
\eqref{ll:nonconservative}.
\end{proof}

\begin{proposition}[Propagation of polynomial weights]\label{ll:moments}
Under the hypotheses of Proposition~\ref{ll:persistence}, suppose
$f_0\in H^j_M$ for some $j\ge3$ and $M\ge0$.
On each compact interval $[0,T_1]$ of smooth existence satisfying
\eqref{ll:state-range},
\begin{equation}\label{ll:strong-continuity}
 f\in C([0,T_1];H^j_M)
\end{equation}
and
\begin{equation}\label{ll:moment-estimate}
 \sup_{0\le t\le T_1}\|f(t)\|_{j,M}^2
 +\int_0^{T_1}\|\nabla(u,\vartheta)\|_{j,M}^2\dd t
 \le C\|f_0\|_{j,M}^2
       \exp\!\left(C\int_0^{T_1}\mathcal K\,\dd t\right).
\end{equation}
\end{proposition}

\begin{proof}
Apply Gronwall to \eqref{ll:high-order-bound} and let $K\to\infty$.
Since $\Omega_{M,K}\uparrow\omega_M$, this gives
\eqref{ll:moment-estimate}.

Write $H_K=\mathcal H_{j,M,K}$ and $D_K=\mathcal D_{j,M,K}$.
Estimating the diffusion terms in absolute value gives
\begin{equation}\label{ll:energy-AC-bound}
 |H_K(t)-H_K(s)|
 \le C\int_s^t(\mathcal K H_\infty+D_\infty)(\tau)\dd\tau,
 \qquad s\le t .
\end{equation}
Letting $K\to\infty$ shows that $H_\infty$ is absolutely continuous.
The weighted bound and local continuity give
$f(t)\rightharpoonup f(s)$ in $H^j_M$ as $t\to s$.
Moreover, $S_{\rm ph}(t)\to S_{\rm ph}(s)$ in $L^\infty$, so
\[
 \sum_{|\beta|\le j}\int\omega_M
       f_\beta(t)^{\mathsf T}S_{\rm ph}(s)f_\beta(t)\dd x
 =H_\infty(t)+o(1)\longrightarrow H_\infty(s).
\]
Thus the norms also converge in the inner product with symmetrizer
$S_{\rm ph}(s)$. This proves \eqref{ll:strong-continuity}.
\end{proof}

\begin{proposition}[Continuation criterion]\label{ll:continuation}
Let $f$ be the smooth solution of Proposition~\ref{ll:persistence}
on $[0,T_1)$, with $T_1<\infty$. If
\begin{equation}\label{ll:continuation-assumption}
 0<c_0\le\rho,\theta\le C_0,\qquad
 \int_0^{T_1}\mathcal K(t)\dd t<\infty ,
\end{equation}
then $f$ extends smoothly beyond $T_1$. For every $j\ge3$ and
$M\ge0$ such that $f_0\in H^j_M$,
\begin{equation}\label{ll:terminal-trace}
 f(t)\longrightarrow f(T_1)
 \quad\text{in }H^j_M\quad(t\uparrow T_1).
\end{equation}
\end{proposition}

\begin{proof}
By \eqref{ll:moment-estimate} with $j=3$ and $M=0$,
$\sup_{t<T_1}\|f(t)\|_{H^3}<\infty$.
Propositions~\ref{ll:local-solvability} and~\ref{ll:persistence}
give a common lifespan $\tau>0$ for the smooth solutions starting
at any $s<T_1$. Choose $s$ with $s+\tau>T_1$ and use uniqueness
on the overlap. Applying Proposition~\ref{ll:moments} on the
extended interval gives \eqref{ll:terminal-trace}.
\end{proof}

\subsection{Continuous dependence}

\begin{proposition}[Dependence on the initial data]
\label{ll:difference-proposition}
Fix $j\ge4$ and $M\ge0$. Let $f_2$ be a smooth solution on $[0,T_1]$
satisfying \eqref{ll:state-range} and
\[
 L=\sup_{t\le T_1}\|f_2(t)\|_{j+2,M}<\infty .
\]
Let $f_1(0)$ satisfy the hypotheses of Proposition~\ref{ll:persistence}
with the same far field. If $\|f_1(0)-f_2(0)\|_{j,M}$ is sufficiently
small, then $f_1$ exists on $[0,T_1]$ and
\begin{equation}\label{ll:gronwall-difference}
 \sup_{t\le T_1}\|f_1(t)-f_2(t)\|_{j,M}
 \le C_L e^{C_LT_1}\|f_1(0)-f_2(0)\|_{j,M}.
\end{equation}
\end{proposition}

\begin{proof}
Let $g=(r,v,z)=f_1-f_2$, $a_i=1/\rho_i$ and
$D_1=\partial_t+u_1\cdot\nabla$. Then
\begin{equation}\label{ll:difference-coefficients}
 \delta a=a_1-a_2=-a_1a_2r,\qquad
 \delta b=\theta_1a_1-\theta_2a_2=a_1z+\theta_2\delta a .
\end{equation}
Subtracting the equations gives
\begin{equation}\label{ll:difference-system}
 \begin{aligned}
 D_1r+\rho_1\Div v&=F_\rho,\\
 D_1v+\Rg\theta_1a_1\nabla r+\Rg\nabla z-a_1\LL v&=F_u,\\
 D_1z+(\gamma-1)\theta_1\Div v-(\kappa/c_v)a_1\Delta z&=F_\theta,
 \end{aligned}
\end{equation}
where
\begin{equation}\label{ll:difference-forcing}
 \begin{aligned}
 F_\rho&=-v\cdot\nabla\rho_2-r\Div u_2,\\
 F_u&=-v\cdot\nabla u_2-\Rg\delta b\,\nabla\rho_2+\delta a\,\LL u_2,\\
 F_\theta&=-v\cdot\nabla\theta_2-(\gamma-1)z\Div u_2
       +\frac{\kappa}{c_v}\delta a\,\Delta\theta_2
       +\frac{a_1Q(u_1)-a_2Q(u_2)}{c_v}.
 \end{aligned}
\end{equation}

Work first on an interval where $\|g\|_{j,M}\le\epsilon_*$.
For small $\epsilon_*$,
\[
 c_0/2\le\rho_i,\theta_i\le2C_0,\qquad
 \|g\|_{W^{2,\infty}}\le C|g|_j ,
\]
since $j\ge4$ and $\Omega\ge1/2$. Lemma~\ref{ll:tame-lemma} gives
\[
 |\delta a|_j+|\delta b|_j\le C_L|g|_j,\qquad
 |\delta a\,\LL u_2|_j+|\delta a\,\Delta\theta_2|_j
 \le C_L|g|_j .
\]
The two extra derivatives fall on the fixed solution $f_2$.
For the heating term, use
\begin{equation}\label{ll:difference-heating}
 \begin{aligned}
 a_1Q(u_1)-a_2Q(u_2)
 &=\delta a\,Q(u_2)+a_1\bigl(2\mathcal B(u_2,v)+Q(v)\bigr),\\
 \mathcal B(u,v)&=2\mu Du:Dv+\lambda\Div u\Div v .
 \end{aligned}
\end{equation}
It follows that
\[
 |(F_\rho,F_u,F_\theta)|_j
 \le C_L\bigl(|g|_j+|\nabla v|_j\bigr).
\]

With $S_1=S_{\rm ph}(\rho_1,\theta_1)$, set
\begin{equation}\label{ll:difference-energy}
 H_K^g=\sum_{|\beta|\le j}\int\Omega
       (\partial^\beta g)^{\mathsf T}S_1\partial^\beta g,\qquad
 D_K^g=|\nabla(v,z)|_j^2 .
\end{equation}
The cancellations \eqref{ll:rho-u-cancel}--\eqref{ll:theta-u-cancel}
still hold. In the diffusion commutators we use
\[
 |a_1-\rho_c^{-1}|_j\,\|\nabla^2(v,z)\|_\infty\le C_L|g|_j .
\]
Testing as in Proposition~\ref{ll:high-order} yields
\begin{equation}\label{ll:difference-inequality}
 (H_K^g)'+cD_K^g\le C_L H_K^g .
\end{equation}
Since $H_K^g\asymp|g|_j^2$, Gronwall and $K\to\infty$ give
\[
 \|g(t)\|_{j,M}\le C_L e^{C_Lt}\|g(0)\|_{j,M}.
\]
Choose $C_Le^{C_LT_1}\|g(0)\|_{j,M}<\epsilon_*/2$.
By continuity, $\|g(t)\|_{j,M}$ cannot reach $\epsilon_*$.
The state and $W^{2,\infty}$ bounds then give
\eqref{ll:continuation-assumption} at any earlier endpoint.
Thus $f_1$ reaches $T_1$ and \eqref{ll:gronwall-difference} follows.
\end{proof}

\subsection{Continuity of the exit map}

Fix the cutoff and $s_0$ in Section~\ref{sec:construction}.
The smooth initial family has a common far field and depends
continuously on $p_0$ in $H^j_M$, where
\begin{equation}\label{ll:exit-orders}
 j\ge\max\{N,k+2,4\},\qquad M>N(1-\eta)+2 .
\end{equation}
On any finite interval $[s_0,S]$ of smooth positive existence,
the change $t=T-e^{-s}$, $x=e^{-\beta s}y$ preserves weighted
continuity after subtraction of the far-field values at time $s$.

By Proposition~\ref{ll:difference-proposition} and Sobolev embedding,
the amplitudes in \eqref{eq:bootstrap} are continuous in $(s,p_0)$.
So are $\inf_y Z/A_s$ and $\sup_y Z/A_s$, since
\[
 \inf_{s_0\le s\le S,\,y\in\R^3}A_s(y)
 \ge d_0e^{-\lambda_0(S-s_0)}>0 .
\]
For the high-order energy, write
\[
 E_{N,i}=\int\phi^N F_i^{\mathsf T}C_iF_i\dd y,\qquad
 F_i=D_NU_i,\qquad C_i=\Pi_iS_i,\qquad
 \|F\|_w=\|\phi^{N/2}F\|_2 .
\]
Then
\begin{equation}\label{ll:energy-difference}
 \begin{aligned}
 |E_{N,1}-E_{N,2}|
 &\le C(\|F_1\|_w+\|F_2\|_w)\|F_1-F_2\|_w\\
 &\quad+\|C_1-C_2\|_\infty\|F_2\|_w^2 .
 \end{aligned}
\end{equation}
Since $\phi^N\lesssim\langle y\rangle^{2M}$, both terms tend to zero
as $(s_1,p_{0,1})\to(s_2,p_{0,2})$.

Write $t_s=s-s_0$ and $I=[s_0,S]$. Consider an auxiliary evolution
and its finite-dimensional coordinates satisfying
\[
 \partial_s\mathfrak q_{\rm aux}
     =\mathbb L\mathfrak q_{\rm aux}+\mathcal B(s),
 \qquad
 p'(t_s)=\mathbb M p(t_s)+\mathcal P\mathcal B(s),
 \qquad p(0)=p_0,
\]
where $\mathbb L$ generates a strongly continuous semigroup on $H$,
$\mathbb M$ is a fixed matrix and $\mathcal P:H\to F$ is bounded
and linear. Assume that the auxiliary initial data depend continuously
on $p_0$ in $H$.

Here $\mathcal B$ denotes the full localized forcing, including
both the nonlinear and dissipative terms. For the estimate below,
it suffices that $\mathcal B$ be supported in a fixed ball and
depend smoothly on the rescaled physical state and its spatial
derivatives through order two.

Fix $p_{0,2}$ and write $\Delta g=g_1-g_2$ for the difference
between the solutions corresponding to $p_{0,1}$ and $p_{0,2}$.
On $I$, the density and temperature have common positive lower
bounds for nearby parameters. Since $j\ge k+2$, the product and
composition estimates together with \eqref{ll:gronwall-difference}
give
\[
 \|\Delta\mathcal B\|_{C(I;H)}
 \le C_S\|\Delta f(0)\|_{j,M}
 \longrightarrow0
 \qquad(p_{0,1}\to p_{0,2}).
\]
Duhamel's formula then gives
\begin{equation}\label{ll:auxiliary-dependence}
 \|\Delta\mathfrak q_{\rm aux}\|_{C(I;H)}
 \le C_S\Bigl(
     \|\Delta\mathfrak q_{\rm aux}(s_0)\|_H
     +(S-s_0)\|\Delta\mathcal B\|_{C(I;H)}
 \Bigr)\longrightarrow0 .
\end{equation}

For $p$, we have
\[
 (\Delta p)'(t_s)=\mathbb M\Delta p(t_s)
                       +\mathcal P\Delta\mathcal B(s),
 \qquad \Delta p(0)=p_{0,1}-p_{0,2}.
\]
Gronwall's inequality bounds $\Delta p$, and the equation then
bounds $(\Delta p)'$. Thus
\[
 \|\Delta p\|_{C^1([0,S-s_0];F)}
 \le C_S\Bigl(
     |p_{0,1}-p_{0,2}|_f+\|\Delta\mathcal B\|_{C(I;H)}
 \Bigr)\longrightarrow0 .
\]

\begin{lemma}[Continuity at a transverse exit]\label{ll:exit-continuity}
Let $|p_0|_f\le a_u$, $p(0;p_0)=p_0$ and set
\begin{equation}\label{ll:exit-function}
 F(p_0,s)=e^{2\zeta t_s}|p(t_s;p_0)|_f^2-a_u^2 .
\end{equation}
Suppose the solution for $\bar p_0$ extends smoothly through its
finite first exit $\bar s_e$, the first four bounds in
\eqref{eq:bootstrap} remain strict up to $\bar s_e$, and
\[
 F(\bar p_0,s)<0\quad(s_0\le s<\bar s_e),\qquad
 F(\bar p_0,\bar s_e)=0,\qquad
 \partial_sF(\bar p_0,\bar s_e)>0 .
\]
Then the first exit time $s_e(p_0)$ and the exit point
$e^{\zeta t_e}p(t_e;p_0)$, where $t_e=s_e(p_0)-s_0$,
are continuous at $\bar p_0$.
\end{lemma}

\begin{proof}
If $\bar s_e>s_0$, choose $s_0\le s_-<\bar s_e<s_+$ with
$s_\pm$ close to $\bar s_e$. By continuous dependence, nearby
solutions exist through $s_+$, the first four bounds stay strict,
and
\[
 \max_{s_0\le s\le s_-}F(p_0,s)<0<F(p_0,s_+),\qquad
 \min_{s_-\le s\le s_+}\partial_sF(p_0,s)\ge c_e>0 .
\]
If $\bar s_e=s_0$, take $s_-=s_0$ and use
$F(p_0,s_0)=|p_0|_f^2-a_u^2\le0$ at the left endpoint.

In either case the first zero lies in $[s_-,s_+]$.
By the mean value theorem,
\[
 c_e|s_e(p_0)-\bar s_e|
 \le |F(p_0,\bar s_e)-F(\bar p_0,\bar s_e)|
 \longrightarrow0\qquad(p_0\to\bar p_0).
\]
Continuity of the exit point follows from that of $p$.
\end{proof}
\section{Weighted high-order energy estimates}\label{le:section}
Let $U$ be a smooth radial solution on a finite similarity interval.
All estimates below are uniform in the positive far-field plateau and
the weight cap.

\subsection{Bootstrap assumptions}
Write
\begin{equation}\label{le:state}
 \begin{gathered}
 U=(V,X),\quad X=(Z,B),\quad V=v(R)n,\quad R=|y|,\quad n=y/R,
 \\
 b=B/Z,\quad e=e^{2b/d},\quad W=\beta y+V.
 \end{gathered}
\end{equation}
The symbols $d,c,\Pi,S_2$ have the thermodynamic meanings introduced in
\eqref{eq:pair}. In particular,
\begin{gather}\label{le:thermo}
 \Theta=C_\theta eZ^2,\qquad
 \cR=C_Re^{-1}Z^{m-2},\qquad
 \Pi=\cR\Theta=C_RC_\theta Z^m,\\
 S_2=e\begin{pmatrix}1+b^2&-b\\-b&1\end{pmatrix},\qquad
 S=\operatorname{diag}(I_3,S_2),\qquad
 \Pi S_2a_X=\nabla_X\Theta.\notag
\end{gather}
Set $q=r-1$ and $t_s=s-s_0$. For $0<d_0\le1$, define
\begin{equation}\label{le:plateau}
 d_s=d_0e^{-\la t_s},\qquad A_s(y)=\br^{-q}+d_s.
\end{equation}
Choose fixed parameters
\begin{equation}\label{le:parameters}
 mq<2p<2(1-\eta)<2,\qquad p>0,\quad\eta>0.
\end{equation}
The condition $mq<2$ guarantees that such a choice is possible.
The a priori assumptions are
\begin{equation}\label{le:low}
 \begin{gathered}
 c_AA_s\le Z\le C_AA_s,\qquad |b|\le b_*,\qquad |U|\le 2M,\\
 |\nabla U|\le 2M\br^{-p},\qquad
 |\nabla^2U|\le 2M\br^{-2p},\qquad
 \|U\|_{W^{3,\infty}}\le 2M.
 \end{gathered}
\end{equation}
Here $c_A,C_A,b_*,M$ are fixed before the high derivative order is chosen.
The small coercivity neighborhood of the background profile will be
specified in Lemma~\ref{le:coercive}.

Unless indicated otherwise, constants may depend on the fixed physical
coefficients, the selected profile, $c_A,C_A,b_*,M,p,\eta$, and the
differentiation order. They do not depend on $s$, $d_s$, the
weight cap, or the final radius used to cut off the initial profile.
Constants denoted by $C_N$ may depend on $N$. The coefficient $C_0$
in the transport estimate is independent of $N$, so it can be absorbed
by the $N\sigma$ damping.

\subsection{Radial commutator identities}
Let $N=2k_N$ be even and let $D_N=\Delta^{k_N}$ be the Cartesian Laplacian. For a scalar radial function $f=f(R)$,
\begin{equation}\label{le:radial-laplacian}
 \Delta f=f''+\frac2R f'
 =\frac1R\partial_R^2(Rf).
\end{equation}
Iterating this identity gives
\begin{equation}\label{le:scalar-radial-power}
 D_Nf=f^{(N)}+\frac NR f^{(N-1)},\qquad R>0.
\end{equation}
If $V=v(R)n$, choose a local radial potential $g$ with $g'=v$.
Commutation of the Cartesian Laplacian with the gradient gives
\begin{align}\label{le:vector-radial-power}
 D_NV&=\nabla D_Ng\notag\\
 &=\left(v^{(N)}+\frac NRv^{(N-1)}
                    -\frac N{R^2}v^{(N-2)}\right)n.
\end{align}
These formulas identify the highest radial derivatives. Near the
origin we use the Cartesian formulas and radial parity below.

\begin{lemma}[Cartesian product expansion]\label{le:product-lemma}
For smooth scalar functions $f,g$ and an integer $k\ge0$,
\begin{equation}\label{le:product-formula}
 \Delta^k(fg)=
 \sum_{a+b+j=k}\frac{k!2^j}{a!b!j!}
 \sum_{i_1,\ldots,i_j=1}^3
 (\partial_{i_1}\cdots\partial_{i_j}\Delta^af)
 (\partial_{i_1}\cdots\partial_{i_j}\Delta^bg).
\end{equation}
The formula applies componentwise to products of tensors.
\end{lemma}
\begin{proof}
The case $k=0$ is immediate. The product rule
\begin{equation}
 \Delta(fg)=(\Delta f)g+f\Delta g
                  +2\sum_{i=1}^3\partial_if\partial_ig
\end{equation}
shows that one further Laplacian either increases $a$, increases $b$,
or increases $j$. The resulting coefficient of a term with
$a+b+j=k+1$ is
\begin{equation}
 \frac{k!2^j}{(a-1)!b!j!}
 +\frac{k!2^j}{a!(b-1)!j!}
 +\frac{k!2^j}{a!b!(j-1)!}
 =\frac{(k+1)!2^j}{a!b!j!},
\end{equation}
with terms containing negative factorial indices omitted. This proves
\eqref{le:product-formula} by induction.
\end{proof}

For each fixed Cartesian index $j$, the product formula gives
\begin{align}\label{le:orders}
 D_N(F\partial_jg)
 ={}&F\partial_jD_Ng
   +N\sum_{i=1}^3(\partial_iF)\partial_{ij}D_{N-2}g\notag\\
 &+(D_NF)\partial_jg+\mathcal R_{N,j}(F,g),
\end{align}
where $D_{N-2}=\Delta^{N/2-1}$ and $D_0=I$.
The remainder is a finite linear combination, with constant coefficients,
of products
\[
 (\partial^\xi F)(\partial^\zeta g),\qquad
 |\xi|+|\zeta|=N+1,\qquad |\xi|\ge2,\quad |\zeta|\ge2.
\]
Here $\xi,\zeta\in\mathbb N_0^3$ are Cartesian multi-indices.
In \eqref{le:product-formula}, the terms with one derivative on $F$
have $a=0$, $b=k_N-1$, and one paired derivative. Their coefficient
is $2k_N=N$, as in the second term of \eqref{le:orders}.

For $X=(Z,B)^{\mathsf T}$, $Z>0$, we have defined $b=\frac BZ$, $e=\exp\left(\frac{2b}{d}\right)$.
The coefficient in the pressure force $\alpha\mathcal F(X)\nabla Z$ is
\begin{equation}\label{le:F}
 \mathcal F(X)=Z\exp\left(\frac{2B}{dZ}\right)=eZ.
\end{equation}
It is homogeneous of degree one:
\[
 \mathcal F(tX)=t\mathcal F(X),\qquad t>0.
\]
Differentiation with respect to the state variables gives
\[
 \begin{aligned}
 \mathcal F_Z
 &=e+Ze\left(-\frac{2B}{dZ^2}\right)
   =e\left(1-\frac{2b}{d}\right),\\
 \mathcal F_B
 &=Ze\frac{2}{dZ}
   =\frac{2e}{d}.
 \end{aligned}
\]
Thus, for a state increment $\Xi=(\Xi_Z,\Xi_B)^{\mathsf T}$,
\[
 \mathcal F_X[\Xi]
 =e\left(1-\frac{2b}{d}\right)\Xi_Z
  +\frac{2e}{d}\Xi_B.
\]
Consequently,
\begin{equation}\label{le:chain-F}
 D_N\mathcal F(X)
 =e\left(1-\frac{2b}{d}\right)D_NZ
  +\frac{2e}{d}D_NB+C_{\mathcal F,N},
\end{equation}
where
\[
 C_{\mathcal F,N}
 :=D_N\mathcal F(X)-\mathcal F_X[D_NX].
\]
By the repeated Cartesian chain rule, $C_{\mathcal F,N}$ is a finite
linear combination, with constant coefficients, of terms
\[
 \mathcal F^{(a)}(X)
 [\partial^{\xi_1}X,\ldots,\partial^{\xi_a}X],
 \qquad
 2\le a\le N,\quad |\xi_i|\ge1,\quad
 \sum_{i=1}^a|\xi_i|=N.
\]
Here $\mathcal F^{(a)}$ denotes the $a$th differential with respect
to $X$. In particular,
\[
 \max_{1\le i\le a}|\xi_i|
 \le N-a+1\le N-1.
\]
For example, when $N=2$,
\[
 \mathcal F_{XX}
 =\frac{4e}{d^2Z}
 \begin{pmatrix}
 b^2&-b\\
 -b&1
 \end{pmatrix},
\]
and therefore
\[
 \begin{aligned}
 \Delta\mathcal F(X)
 &=\mathcal F_X[\Delta X]
   +\sum_{i=1}^3
      (\partial_iX)^{\mathsf T}
      \mathcal F_{XX}(\partial_iX)\\
 &=e\left(1-\frac{2b}{d}\right)\Delta Z
   +\frac{2e}{d}\Delta B
   +\frac{4e}{d^2Z}|\nabla B-b\nabla Z|^2.
 \end{aligned}
\]
In particular,
\[
 C_{\mathcal F,2}
 =\frac{4e}{d^2Z}|\nabla B-b\nabla Z|^2.
\]

For the radial contractions, let
\[
 R=|y|>0,\qquad n=\frac yR,\qquad
 W=w(R)n,\qquad H=a(R)n,
\]
and let $f=f(R)$ and $h=h(R)$ be scalar radial functions.
All vector derivatives below act componentwise in Cartesian coordinates,
and repeated Cartesian indices are summed. We use
\[
 \partial_iR=n_i,\qquad
 \partial_in_j=\frac{\delta_{ij}-n_in_j}{R},\qquad
 n_i\partial_in_j=0.
\]
It follows that
\[
 \partial_iW_j
 =w'n_in_j+\frac wR(\delta_{ij}-n_in_j),
 \qquad
 \partial_{ij}h
 =h''n_in_j+\frac{h'}R(\delta_{ij}-n_in_j).
\]
The scalar and vector Laplacians are
\[
 \Delta h=h''+\frac2Rh',
 \qquad
 \Delta H=\left(a''+\frac2Ra'-\frac2{R^2}a\right)n,
\]
while
\[
 \Div H=a'+\frac2Ra.
\]
Contracting the preceding formulas gives
\begin{align}\label{le:contractions}
 \partial_iW_j\partial_{ij}h
 &=w'\Delta h
   -2\left(w'-\frac wR\right)\frac{h'}R,\notag\\
 \partial_iW_j\partial_{ij}H
 &=w'\Delta H
   -2\left(w'-\frac wR\right)\frac{\partial_RH}{R}
   +2\left(w'-\frac wR\right)\frac H{R^2},\\
 \partial_if\partial_i\nabla h
 &=f'n\Delta h-2\frac{f'}R\nabla h,\notag\\
 \nabla f\cdot\nabla\Div H
 &=\nabla f\cdot\Delta H.\notag
\end{align}
Here $w=\beta R+v$. 
Smooth radial scalar functions are even in $R$; smooth radial vector
amplitudes are odd. In particular,
\begin{equation}\label{le:parity}
 f'(0)=0,\quad v(0)=v''(0)=0,\quad
 w'-w/R=v'-v/R=O(R^2).
\end{equation}
The useful quantitative bounds are
\begin{equation}\label{le:origin-bounds}
 \left|\frac{f'(R)}R\right|\le\|f''\|_\infty,
 \qquad
 \left|\frac{v'(R)-v(R)/R}{R^2}\right|
                          \le\frac13\|v'''\|_\infty.
\end{equation}
For the second bound, use $v/R=\int_0^1v'(tR)\dd t$ and
$|v''(z)|\le z\|v'''\|_\infty$. These identities ensure that the
geometric remainders in \eqref{le:contractions} have bounded coefficients
multiplying at most $N-1$ derivatives of the state.

\subsection{The differentiated system}
In radial variables the inviscid equations are
\begin{equation}\label{le:radial-system}
 \partial_s\begin{pmatrix}v\\Z\\B\end{pmatrix}
 +A_R\partial_R\begin{pmatrix}v\\Z\\B\end{pmatrix}
 +\begin{pmatrix}\la v\\(\la+2\alpha v/R)Z\\
                        (\la+2\alpha v/R)B\end{pmatrix}=0,
\end{equation}
where
\begin{equation}\label{le:AR}
 A_R=\begin{pmatrix}
 w&\alpha eZ&0\\\alpha Z&w&0\\\alpha B&0&w
 \end{pmatrix}.
\end{equation}
Let $D_NV=v_Nn$ and set
\begin{equation}\label{le:FN}
 F_N=(v_N,z_N,B_N)^{\mathsf T},\qquad
 z_N=D_NZ,\quad B_N=D_NB.
\end{equation}
In these three-component formulas, $S$ denotes
$\operatorname{diag}(1,S_2)$; this has the same quadratic form as the
Cartesian five-component symmetrizer on radial fields.

\begin{lemma}[Principal and endpoint matrices]\label{le:DN-lemma}
Let $N\ge2$ be even and let
\[
 D_N=\Delta^{N/2},\qquad
 D_NV=v_Nn,\qquad
 z_N=D_NZ,\qquad B_N=D_NB,
 \qquad F_N=(v_N,z_N,B_N)^{\mathsf T}.
\]
Here $D_N$ acts componentwise in Cartesian coordinates on vector
fields. For a smooth radial solution with $Z>0$, the differentiated
equations on $R>0$ take the form
\begin{equation}\label{le:DN-system}
 \partial_sF_N+A_R\partial_RF_N+G_RF_N
 +NL_1F_N+(\la I+K_0)F_N
 =\mathcal R_N+\eps\mathcal N_N,
\end{equation}
where
\[
 \mathcal N_N=
 \begin{pmatrix}
 n\cdot D_N\mathcal N_V\\
 D_N\mathcal N_Z\\
 D_N\mathcal N_B
 \end{pmatrix},
\]
Since $n=y/|y|$ depends on $y$, we first apply $D_N$ to each
Cartesian component of $\mathcal N_V$ and then take the radial
component.

The matrices $L_1$ and $G_R$ are given by
\begin{equation}\label{le:L1}
 L_1=
 \begin{pmatrix}
 w'&\alpha(eZ)'&0\\
 \alpha Z'&w'&0\\
 \alpha B'&0&w'
 \end{pmatrix},
 \qquad
 G_R=
 \begin{pmatrix}
 0&0&0\\
 2\alpha Z/R&0&0\\
 2\alpha B/R&0&0
 \end{pmatrix}.
\end{equation}
The endpoint matrix is
\begin{equation}\label{le:K0}
 K_0=
 \begin{pmatrix}
 v'&\alpha e(1-2b/d)Z'&2\alpha eZ'/d\\
 Z'&\alpha\Div V&0\\
 B'&0&\alpha\Div V
 \end{pmatrix}.
\end{equation}
Its coefficients are independent of $N$.
The remainder $\mathcal R_N$ consists of the mixed-product,
chain-rule, and geometric terms specified in the proof.
After expanding the coefficient compositions, every differentiated
state factor in these terms has order at most $N-1$.
\end{lemma}

\begin{proof}
Set
\[
 \mathcal F=eZ,\qquad
 \omega=w'-\frac wR=v'-\frac vR,
 \qquad
 V_{N-2}=D_{N-2}V.
\]
For $\psi=Z$ or $B$, write
\[
 \psi_N=D_N\psi,\qquad
 \psi_{N-2}=D_{N-2}\psi.
\]
The Cartesian equations are
\[
 \begin{aligned}
 \partial_sV+W\cdot\nabla V+\la V
       +\alpha\mathcal F\nabla Z
 &=\eps\mathcal N_V,\\
 \partial_s\psi+W\cdot\nabla\psi+\la\psi
       +\alpha\psi\Div V
 &=\eps\mathcal N_\psi,
 \qquad \psi\in\{Z,B\}.
 \end{aligned}
\]

For a scalar coefficient $a$ and a scalar or vector field $g$,
write the product expansion \eqref{le:orders} as
\[
 \begin{aligned}
 D_N(a\partial_jg)
 ={}&a\partial_jD_Ng
 +N\sum_{i=1}^3(\partial_i a)
                  \partial_{ij}D_{N-2}g\\
 &+(D_Na)\partial_jg+\mathsf P_{N,j}(a,g).
 \end{aligned}
\]
For vector-valued $g$, this identity is applied componentwise.
The remainder is a finite linear combination of products
\[
 (\partial^\xi a)(\partial^\zeta g),
 \qquad
 |\xi|+|\zeta|=N+1,\qquad
 |\xi|\ge2,\quad |\zeta|\ge2.
\]
Define
\[
 \begin{aligned}
 \mathsf T_N(g)
 &=\sum_{j=1}^3\mathsf P_{N,j}(W_j,g),\\
 \mathsf P_N
 &=\bigl(\mathsf P_{N,j}(\mathcal F,Z)\bigr)_{j=1}^3,\\
 \mathsf C_N(\psi)
 &=\sum_{j=1}^3\mathsf P_{N,j}(\psi,V_j).
 \end{aligned}
\]

Since $N\ge2$,
\[
 D_NW=D_N(\beta y+V)=D_NV=v_Nn.
\]
The differentiated velocity transport is therefore
\[
 \begin{aligned}
 D_N(W\cdot\nabla V)
 ={}&W\cdot\nabla D_NV
 +N\partial_iW_j\partial_{ij}V_{N-2}\\
 &+(D_NV)\cdot\nabla V+\mathsf T_N(V).
 \end{aligned}
\]
Using \eqref{le:contractions} and radiality,
\[
 \begin{aligned}
 W\cdot\nabla D_NV&=wv_N'n,\\
 (D_NV)\cdot\nabla V&=v_Nv'n,\\
 \partial_iW_j\partial_{ij}V_{N-2}
 &=w'D_NV-\frac{2\omega}{R}\partial_RV_{N-2}
                  +\frac{2\omega}{R^2}V_{N-2}.
 \end{aligned}
\]
Hence
\[
 D_N(W\cdot\nabla V)
 =(wv_N'+Nw'v_N+v'v_N)n
   +\mathcal G_{V,N}+\mathsf T_N(V),
\]
where
\[
 \mathcal G_{V,N}
 =-\frac{2N\omega}{R}\partial_RV_{N-2}
   +\frac{2N\omega}{R^2}V_{N-2}.
\]
For either scalar $\psi$, the same calculation gives
\[
 D_N(W\cdot\nabla\psi)
 =w\psi_N'+Nw'\psi_N+v_N\psi'
   +\mathcal G_{\psi,N}+\mathsf T_N(\psi),
\]
with
\[
 \mathcal G_{\psi,N}
 =-\frac{2N\omega}{R}\partial_R\psi_{N-2}.
\]

For the pressure term, the product formula yields
\[
 \begin{aligned}
 D_N(\mathcal F\nabla Z)
 ={}&\mathcal F\nabla z_N
 +N\partial_i\mathcal F\,\partial_i\nabla Z_{N-2}\\
 &+(D_N\mathcal F)\nabla Z+\mathsf P_N.
 \end{aligned}
\]
The radial contraction is
\[
 \partial_i\mathcal F\,\partial_i\nabla Z_{N-2}
 =\mathcal F'z_Nn-\frac{2\mathcal F'}R\nabla Z_{N-2}.
\]
Moreover,
\begin{equation}
 \mathcal F_Z=e\left(1-\frac{2b}{d}\right),
 \qquad
 \mathcal F_B=\frac{2e}{d},
 \qquad
 D_N\mathcal F
 =\mathcal F_Zz_N+\mathcal F_BB_N+C_{\mathcal F,N}.
\end{equation}
Consequently,
\[
 \begin{aligned}
 D_N(\mathcal F\nabla Z)
 ={}&
 \left\{
 \mathcal Fz_N'+N\mathcal F'z_N
 +Z'(\mathcal F_Zz_N+\mathcal F_BB_N)
 \right\}n\\
 &+\mathcal G_{P,N}
   +C_{\mathcal F,N}\nabla Z+\mathsf P_N,
 \end{aligned}
\]
where
\[
 \mathcal G_{P,N}
 =-\frac{2N\mathcal F'}R\nabla Z_{N-2}.
\]

It remains to differentiate the compression terms.
For $\psi\in\{Z,B\}$,
\[
 \begin{aligned}
 D_N(\psi\Div V)
 ={}&\psi\Div(D_NV)
 +N\nabla\psi\cdot\nabla\Div V_{N-2}\\
 &+\psi_N\Div V+\mathsf C_N(\psi).
 \end{aligned}
\]
The vector field $V_{N-2}$ is radial, so
\[
 \nabla\Div V_{N-2}
 =\Delta V_{N-2}=D_NV=v_Nn.
\]
Together with
\[
 \Div(D_NV)=v_N'+\frac{2v_N}{R},
\]
this gives the exact identity
\[
 D_N(\psi\Div V)
 =\psi v_N'+\frac{2\psi}{R}v_N
   +N\psi'v_N+(\Div V)\psi_N+\mathsf C_N(\psi).
\]

Substituting these expansions into the three equations gives
\[
 \begin{aligned}
 \partial_sv_N
 &+wv_N'+\alpha\mathcal Fz_N'
 +Nw'v_N+N\alpha\mathcal F'z_N\\
 &+(\la+v')v_N
 +\alpha Z'(\mathcal F_Zz_N+\mathcal F_BB_N)
 =-n\cdot\mathcal E_{V,N}
   +\eps\,n\cdot D_N\mathcal N_V,
 \end{aligned}
\]
and, for $\psi=Z,B$,
\[
 \begin{aligned}
 \partial_s\psi_N
 &+w\psi_N'+\alpha\psi v_N'
 +\frac{2\alpha\psi}{R}v_N
 +Nw'\psi_N+N\alpha\psi'v_N\\
 &+\la\psi_N+\psi'v_N+\alpha(\Div V)\psi_N
 =-\mathcal E_{\psi,N}+\eps D_N\mathcal N_\psi,
 \end{aligned}
\]
where
\[
 \begin{aligned}
 \mathcal E_{V,N}
 ={}&\mathcal G_{V,N}+\alpha\mathcal G_{P,N}
     +\mathsf T_N(V)+\alpha\mathsf P_N
     +\alpha C_{\mathcal F,N}\nabla Z,\\
 \mathcal E_{\psi,N}
 ={}&\mathcal G_{\psi,N}
     +\mathsf T_N(\psi)+\alpha\mathsf C_N(\psi).
 \end{aligned}
\]
Thus \eqref{le:DN-system} holds with
\[
 \mathcal R_N
 =-\begin{pmatrix}
 n\cdot\mathcal E_{V,N}\\
 \mathcal E_{Z,N}\\
 \mathcal E_{B,N}
 \end{pmatrix},
\]
and the matrices are precisely
\eqref{le:L1}--\eqref{le:K0}.

In the mixed products, both differentiated factors have order at least
two and their orders sum to $N+1$; hence each has order at most $N-1$.
The chain-rule remainder has the same upper bound on the order of each
differentiated state factor. The geometric terms contain
$\partial_RV_{N-2}$, $V_{N-2}$, $\nabla Z_{N-2}$, or
$\partial_R\psi_{N-2}$, and therefore involve at most $N-1$ derivatives
of the state.

Finally, $G_R$ comes from the radial divergence
\[
 \alpha\psi\Div(D_NV)
 =\alpha\psi\left(v_N'+\frac{2v_N}{R}\right).
\]
It is retained as part of the radial first-order operator.
For smooth radial fields,
\[
 v_N=O(R),\qquad
 \omega=O(R^2),\qquad
 \mathcal F'=O(R)
 \qquad (R\to0).
\]
The formulas above consequently have the smooth Cartesian
interpretation at the origin. In particular, no separate boundedness
of the matrix $G_R$ at $R=0$ is asserted.
\end{proof}
\subsection{The spatial weight}
The background assumptions \eqref{eq:profile-bounds} give
\begin{equation}\label{le:profile-coercivity}
 \bar w'-\alpha|\bar Z'|\ge\sigma_0>0,
 \qquad \bar w=\beta R+\bar v.
\end{equation}
Fix a large radius $R_\phi$. Choose a smooth $\chi_\phi$ which is zero
on $[0,R_\phi]$, one on $[2R_\phi,\infty)$, and takes values in $[0,1]$.
Define
\begin{equation}\label{le:phi}
 \phi(R)=\exp\int_0^R\frac{2(1-\eta)\chi_\phi(z)}z\dd z,
 \qquad \omega_\phi=(\log\phi)'=\frac{2(1-\eta)\chi_\phi(R)}R.
\end{equation}
Then $\phi=1$ near the origin and $\phi\asymp\langle R\rangle^{2(1-\eta)}$.
For $K\ge1$, define
\begin{equation}\label{le:capped-weight}
 W_K=\frac{\phi^N}{1+\phi^N/K},\qquad
 \omega_K=\frac{(\log W_K)'}N
            =\frac{\omega_\phi}{1+\phi^N/K}.
\end{equation}

\begin{lemma}[Uniform coercivity of the differentiated system]
\label{le:coercive}
Fix $0<\eta<1$. Assume that the background profile satisfies
\[
 \bar w'-\alpha|\bar Z'|\ge \sigma_0>0,
 \qquad
 |\bar v|+|\bar Z|\le C\langle R\rangle^{-q},
 \qquad
 |\bar v'|+|\bar Z'|\le C\langle R\rangle^{-q-1},
\]
where $\bar w=\beta R+\bar v$ and $q>0$.

There exist $R_\phi\ge1$, $\epsilon_*>0$, and $\sigma>0$
such that the following assertion holds.
Let $(V,Z,B)$ be a smooth radial state with $Z>0$, and we have
\[
 w=\beta R+v,\qquad b=\frac BZ,\qquad e=\exp\{2b/d\}.
\]
Suppose
\begin{equation}\label{le:small-neighborhood}
 \|(V-\bar V,Z-\bar Z)\|_{W^{1,\infty}}
 +\|B\|_{W^{1,\infty}}+\|b\|_{L^\infty}
 \le\epsilon_*.
\end{equation}
For the weights defined in
\eqref{le:phi}--\eqref{le:capped-weight}, one then has
\begin{equation}\label{le:coercive-form}
 \xi^{\mathsf T}
 \left(
   \frac{SL_1+L_1^{\mathsf T}S}{2}
   -\frac{\omega_K}{2}SA_R
 \right)\xi
 \ge \sigma\,\xi^{\mathsf T}S\xi
 \qquad
 (\xi\in\mathbb R^3,\ R\ge0,\ K\ge1).
\end{equation}
Here $S=\operatorname{diag}(1,S_2)$ is the radial
three-component symmetrizer.

The constants $R_\phi$, $\epsilon_*$, and $\sigma$
are independent of the cap $K$ and of any positive
far-field plateau.
\end{lemma}

\begin{proof}
For a real parameter $\omega$, define the symmetric matrix
\begin{equation}\label{le:Momega-definition}
 \mathcal M_\omega
 :=\frac{SL_1+L_1^{\mathsf T}S}{2}
       -\frac{\omega}{2}SA_R.
\end{equation}
The second term is symmetric because
$SA_R=A_R^{\mathsf T}S$.

We first reduce its quadratic form to Euclidean coordinates.
Since
\[
 S=
 \begin{pmatrix}
 1&0&0\\
 0&e(1+b^2)&-eb\\
 0&-eb&e
 \end{pmatrix},
\]
one has
\[
 \xi^{\mathsf T}S\xi
 =\xi_1^2+e\xi_2^2+e(\xi_3-b\xi_2)^2.
\]
Define
\begin{equation}\label{le:normalized-vector}
 T=
 \begin{pmatrix}
 1&0&0\\
 0&\sqrt e&0\\
 0&-b\sqrt e&\sqrt e
 \end{pmatrix},
 \qquad
 \widehat\xi=T\xi.
\end{equation}
Then
\begin{equation}\label{le:T-factorization}
 T^{\mathsf T}T=S,\qquad
 \xi^{\mathsf T}S\xi=|\widehat\xi|^2,
 \qquad
 T^{-1}=
 \begin{pmatrix}
 1&0&0\\
 0&e^{-1/2}&0\\
 0&be^{-1/2}&e^{-1/2}
 \end{pmatrix}.
\end{equation}
Consequently,
\begin{equation}\label{le:quadratic-change}
 \xi^{\mathsf T}\mathcal M_\omega\xi
 =
 \widehat\xi^{\mathsf T}
 \bigl(T^{-\mathsf T}\mathcal M_\omega T^{-1}\bigr)
 \widehat\xi.
\end{equation}

The identities
\[
 B'=bZ'+Zb',
 \qquad
 (eZ)'=e\left(Z'+\frac{2Zb'}d\right)
\]
give
\begin{align}\label{le:quadratic-expanded}
 \xi^{\mathsf T}\mathcal M_\omega\xi
 ={}&
 \left(w'-\frac{\omega w}{2}\right)
       \xi^{\mathsf T}S\xi
 \notag\\
 &+2\alpha e
 \left(
   Z'+\frac{Zb'}d-\frac{bZb'}2-\frac{\omega Z}{2}
 \right)\xi_1\xi_2
 +\alpha eZb'\xi_1\xi_3.
\end{align}
Substituting
\[
 \xi_1=\widehat\xi_1,\qquad
 \xi_2=e^{-1/2}\widehat\xi_2,\qquad
 \xi_3=e^{-1/2}
       (\widehat\xi_3+b\widehat\xi_2)
\]
cancels the terms containing $bZb'\widehat\xi_1\widehat\xi_2$.
Thus
\begin{equation}\label{le:normalized-matrix}
 T^{-\mathsf T}\mathcal M_\omega T^{-1}
 =
 \begin{pmatrix}
 a_\omega&A_\omega&E_\omega\\
 A_\omega&a_\omega&0\\
 E_\omega&0&a_\omega
 \end{pmatrix},
 \qquad
 \begin{aligned}
 a_\omega&=w'-\frac{\omega w}{2},\\
 A_\omega&=\alpha\sqrt e
       \left(Z'+\frac{Zb'}d-\frac{\omega Z}{2}\right),\\
 E_\omega&=\frac{\alpha\sqrt e}{2}Zb'.
 \end{aligned}
\end{equation}

For completeness, if $\zeta\in\mathbb R^3$, then
\begin{align}\label{le:normalized-lower-bound}
 &a_\omega|\zeta|^2
       +2A_\omega\zeta_1\zeta_2
       +2E_\omega\zeta_1\zeta_3
 \notag\\
 &\quad\ge
 a_\omega|\zeta|^2
 -2\sqrt{A_\omega^2+E_\omega^2}\,
       |\zeta_1|\sqrt{\zeta_2^2+\zeta_3^2}
 \notag\\
 &\quad\ge
 \left(a_\omega-\sqrt{A_\omega^2+E_\omega^2}\right)
 |\zeta|^2.
\end{align}
Equivalently, the eigenvalues of the matrix in
\eqref{le:normalized-matrix} are
\[
 a_\omega,\qquad
 a_\omega-\sqrt{A_\omega^2+E_\omega^2},\qquad
 a_\omega+\sqrt{A_\omega^2+E_\omega^2}.
\]

We next establish a positive lower bound at the background.
There $B=b=0$ and $e=1$, so the smallest eigenvalue is
\begin{equation}\label{le:background-minimum}
 \bar m_\omega
 =
 \bar w'-\frac{\omega\bar w}{2}
 -\alpha\left|\bar Z'-\frac{\omega\bar Z}{2}\right|.
\end{equation}
At $\omega=0$, the assumed condition gives
\begin{equation}\label{le:background-zero-weight}
 \bar m_0
 =\bar w'-\alpha|\bar Z'|
 \ge\sigma_0.
\end{equation}

For $R\ge1$, put
\[
 \Omega(R)=\frac{2(1-\eta)}R.
\]
Using $\bar w=\beta R+\bar v$, we obtain
\[
 \bar a_\Omega
 =\beta\eta+\bar v'
       -(1-\eta)\frac{\bar v}{R},
 \qquad
 \bar A_\Omega
 =\alpha\left(
       \bar Z'-(1-\eta)\frac{\bar Z}{R}
       \right).
\]
Hence
\begin{align}\label{le:background-full-weight}
 \bar m_\Omega
 &\ge
 \beta\eta-|\bar v'|
 -(1-\eta)\frac{|\bar v|}{R}
 -\alpha|\bar Z'|
 -\alpha(1-\eta)\frac{\bar Z}{R}
 \notag\\
 &\ge \beta\eta-CR^{-q-1}.
\end{align}
Choose $R_\phi\ge1$ sufficiently large that
\begin{equation}\label{le:Rphi-choice}
 CR_\phi^{-q-1}\le\frac{\beta\eta}{2}.
\end{equation}
Then
\[
 \bar m_{\Omega(R)}\ge\frac{\beta\eta}{2}
 \qquad(R\ge R_\phi).
\]
Set
\begin{equation}\label{le:background-margin}
 c_{\rm bg}
 :=\min\left\{\sigma_0,\frac{\beta\eta}{2}\right\}>0.
\end{equation}

At the background $(V,Z,B)=(\bar V,\bar Z,0)$, one has
$b=0$, $e=1$, and $S=T=I_3$.
Define
\begin{equation}\label{le:background-matrix}
 \overline{\mathcal M}_\omega(R)
 :=
 \left.
 \left(
   \frac{SL_1+L_1^{\mathsf T}S}{2}
   -\frac{\omega}{2}SA_R
 \right)
 \right|_{(V,Z,B)=(\bar V,\bar Z,0)}.
\end{equation}
Explicitly,
\[
 \overline{\mathcal M}_\omega(R)
 =
 \begin{pmatrix}
 \bar w'-\dfrac{\omega\bar w}{2}
 &
 \alpha\left(\bar Z'-\dfrac{\omega\bar Z}{2}\right)
 &0\\[2mm]
 \alpha\left(\bar Z'-\dfrac{\omega\bar Z}{2}\right)
 &
 \bar w'-\dfrac{\omega\bar w}{2}
 &0\\[2mm]
 0&0&
 \bar w'-\dfrac{\omega\bar w}{2}
 \end{pmatrix},
 \qquad
 \bar w(R)=\beta R+\bar v(R),
\]
where all profile quantities are evaluated at $R$.
Fix $R\ge R_\phi$ and $0\le\omega\le\Omega(R)$.
Set $t=\omega/\Omega(R)\in[0,1]$.
Since \eqref{le:background-matrix} is affine in $\omega$,
\[
 \overline{\mathcal M}_\omega(R)
 =(1-t)\overline{\mathcal M}_0(R)
   +t\,\overline{\mathcal M}_{\Omega(R)}(R).
\]
Using the lower bounds at $\omega=0$ and $\omega=\Omega(R)$,
we obtain, for every $\zeta\in\R^3$,
\begin{equation}\label{le:background-all-weights}
 \begin{aligned}
 \zeta^{\mathsf T}\overline{\mathcal M}_\omega(R)\zeta
 &\ge (1-t)c_{\rm bg}|\zeta|^2+t\,c_{\rm bg}|\zeta|^2\\
 &=c_{\rm bg}|\zeta|^2.
 \end{aligned}
\end{equation}

The capped weight satisfies
\begin{equation}\label{le:omega-admissible}
 \omega_K=0\quad(0\le R\le R_\phi),
 \qquad
 0\le\omega_K\le\frac{2(1-\eta)}R
       \quad(R\ge R_\phi).
\end{equation}
Thus \eqref{le:background-zero-weight} and
\eqref{le:background-all-weights} give the same background
lower bound for every $R\ge0$ and every $K\ge1$.

It remains to control the perturbation uniformly when $Z$
may be small. Let
\[
 \mathfrak d
 :=
 \|(V-\bar V,Z-\bar Z)\|_{W^{1,\infty}}
 +\|B\|_{W^{1,\infty}}+\|b\|_\infty
 \le1.
\]
The only differentiated quotient appearing in
\eqref{le:normalized-matrix} is $Zb'$. Since $B=bZ$,
\begin{equation}\label{le:Zbp}
 Zb'=B'-bZ'.
\end{equation}
Consequently,
\begin{equation}\label{le:Zbp-small}
 |Zb'|
 \le |B'|+|b|\,|Z'|
 \le C\mathfrak d.
\end{equation}
Also,
\[
 |\sqrt e-1|
 =|\exp\{b/d\}-1|
 \le C\mathfrak d.
\]
The constants use the fixed background bounds and
$\mathfrak d\le1$, but no positive lower bound for $Z$.

For the same value of $\omega$, the coefficients satisfy
\[
 a_\omega-\bar a_\omega
 =(v'-\bar v')-\frac{\omega}{2}(v-\bar v),
\]
and
\[
 A_\omega-\bar A_\omega
 =
 \alpha\left[
  (\sqrt e-1)\left(\bar Z'-\frac{\omega\bar Z}{2}\right)
  +\sqrt e\left(
       Z'-\bar Z'-\frac{\omega}{2}(Z-\bar Z)
       +\frac{Zb'}d
  \right)
 \right].
\]
By \eqref{le:omega-admissible}, $\omega_K$ is uniformly
bounded. It follows that
\begin{equation}\label{le:coefficient-perturbation}
 |a_{\omega_K}-\bar a_{\omega_K}|
 +|A_{\omega_K}-\bar A_{\omega_K}|
 +|E_{\omega_K}|
 \le C\mathfrak d,
\end{equation}
where $C$ is independent of $K$ and of the plateau.
Therefore
\begin{equation}\label{le:perturbed-margin}
 \zeta^{\mathsf T}
 \left(T^{-\mathsf T}\mathcal M_{\omega_K}T^{-1}\right)
 \zeta
 \ge (c_{\rm bg}-C\mathfrak d)|\zeta|^2.
\end{equation}

Choose
\[
 \epsilon_*\le
 \min\left\{1,\frac{c_{\rm bg}}{2C}\right\},
 \qquad
 \sigma=\frac{c_{\rm bg}}2.
\]
Applying \eqref{le:perturbed-margin} with
$\zeta=T\xi$ and using \eqref{le:T-factorization} yields
\[
 \xi^{\mathsf T}\mathcal M_{\omega_K}\xi
 \ge \sigma|T\xi|^2
 =\sigma\,\xi^{\mathsf T}S\xi.
\]
This is \eqref{le:coercive-form}.
No step requires a uniform positive lower bound for $Z$,
which proves the asserted independence of the plateau.
\end{proof}

\subsection{Dyadic localization}
We cover $\mathbb R^3$ by a ball around the origin and
overlapping annuli whose radii increase by a factor of two.
More precisely, set
\[
 \Omega_1^0=B_2,\qquad
 \Omega_L^0=\{y:L/2<|y|<2L\},
 \qquad L=2,4,8,\ldots.
\]
Thus, apart from the first ball, $\Omega_L^0$ contains
points whose distance from the origin is comparable to $L$.

For local estimates, we also use three larger regions:
\[
 \Omega_1^j=B_{2^{j+1}},\qquad
 \Omega_L^j=
 \left\{y:\frac{L}{2^{j+1}}<|y|<2^{j+1}L\right\},
 \qquad j=1,2,3,\quad L\ge2.
\]
In particular,
\[
 \Omega_L^0\Subset\Omega_L^1
 \Subset\Omega_L^2\Subset\Omega_L^3.
\]
The space between successive boundaries allows us to
insert smooth cutoff functions.
For each fixed $j$, every point belongs to only a
bounded number of the regions $\Omega_L^j$.
Each enlarged region is covered by a bounded number
of the original regions at neighboring dyadic scales.
These bounds are independent of $L$.

On the shell of scale $L$, put
\begin{equation}\label{le:AL}
 A_L=L^{-q}+d_s,\qquad
 c_L=W_K(L)L^{-2N}.
\end{equation}

\begin{lemma}[Uniform shell comparison]\label{le:comparison}
There exist constants $C_N,C\ge1$, independent of the
dyadic scale $L$, such that the following inequalities
hold for every $L\in\{1,2,4,\ldots\}$ and every
$y\in\Omega_L^3$:
\begin{equation}\label{le:comparison-conclusion}
 \begin{aligned}
 C_N^{-1}W_K(L)&\le W_K(y)\le C_NW_K(L),\\
 C^{-1}A_L&\le A_s(y)\le CA_L,\\
 C^{-1}A_L^m|\xi|^2
 &\le \Pi(y)\xi^{\mathsf T}S(y)\xi
       \le CA_L^m|\xi|^2,\\
 C^{-1}A_L^2&\le\Theta(y)\le CA_L^2.
 \end{aligned}
\end{equation}
Here $A_L=L^{-q}+d_s$, and $W_K(L)$ denotes the radial
weight evaluated at radius $L$.
The third inequality holds for every vector $\xi$ of the
same dimension as $S$; it compares quadratic forms,
rather than individual matrix entries.

The constants depend only on the fixed parameters,
shell geometry, and bounds in \eqref{le:low};
$C_N$ may additionally depend on $N$.
They are independent of $L$, time, $K\ge1$, and
$0\le d_s\le1$.
\end{lemma}
\begin{proof}
For $F_K(a)=a/(1+a/K)$,
\begin{equation}
 \frac{F_K(a)}{F_K(b)}=\frac ab\frac{K+b}{K+a},\qquad
 \min(1,a/b)\le\frac{F_K(a)}{F_K(b)}\le\max(1,a/b).
\end{equation}
Thus capping decreases multiplicative weight ratios. Since $\phi$ has
fixed polynomial comparison on fixed-ratio annuli, so does $W_K$,
even if an annulus crosses the transition $\phi^N=K$.
For $A_d(R)=\langle R\rangle^{-q}+d$,
\begin{equation}
 \frac{A_d(R)}{A_d(L)}
 =\vartheta\left(\frac{\langle R\rangle}{\langle L\rangle}\right)^{-q}
 +(1-\vartheta),\quad
 \vartheta=\frac{\langle L\rangle^{-q}}{\langle L\rangle^{-q}+d}\in[0,1].
\end{equation}
This convex combination has fixed positive bounds on each collar.
The preceding comparison and \eqref{le:low} give
\[
 cA_L\le Z\le CA_L,\qquad |b|\le b_*,
 \qquad exp\{-2b_*/d\}\le e\le \exp\{2b_*/d\}.
\]
For $\xi=(\xi_V,\xi_Z,\xi_B)$, the symmetrizer satisfies
\[
 \xi^{\mathsf T}S\xi
 =|\xi_V|^2
   +e\bigl(\xi_Z^2+(\xi_B-b\xi_Z)^2\bigr).
\]
Since $b$ is bounded, the change of variables
$(\xi_Z,\xi_B)\mapsto(\xi_Z,\xi_B-b\xi_Z)$
and its inverse have uniformly bounded coefficients.
Consequently,
\[
 c|\xi|^2\le\xi^{\mathsf T}S\xi\le C|\xi|^2.
\]
Using $\Pi=C_RC_\theta Z^m$, we obtain
\[
 cA_L^m|\xi|^2
 \le\Pi\,\xi^{\mathsf T}S\xi
 \le CA_L^m|\xi|^2.
\]
Similarly, $\Theta=C_\theta eZ^2$ yields
\[
 cA_L^2\le\Theta\le CA_L^2.
\]
All constants depend only on the fixed parameters and
state bounds, and are independent of $L$, $K$, and $d_s$.
\end{proof}
For an integer $j\ge0$ and $i=0,1,2,3$, define
\begin{equation}\label{le:shell-norm}
 \|f\|_{j,L,i}^2
 :=
 \sum_{|\zeta|\le j}L^{2|\zeta|}
 \int_{\Omega_L^i}|\partial^\zeta f(y)|^2\,\mathrm dy.
\end{equation}
For vector-valued functions, the integrand uses the
Euclidean norm of the differentiated vector.

In the definitions below, we use the enlarged region
$\Omega_L^3$. Thus the abbreviated notation is
\[
 \|f\|_{j,L}:=\|f\|_{j,L,3}.
\]
Recall
\[
 A_L=L^{-q}+d_s,\qquad
 c_L=W_K(L)L^{-2N}.
\]
Define the nonnegative scalar quantities
\begin{equation}\label{le:shell-variables}
 \begin{aligned}
 X_L
 &:=c_L^{1/2}A_L^{m/2}\|X\|_{N,L,3},\\
 V_L
 &:=c_L^{1/2}A_L^{m/2}\|V\|_{N,L,3},\\
 T_L
 &:=c_L^{1/2}L^{-1}\|\Theta\|_{N+1,L,3},\\
 K_L
 &:=c_L^{1/2}A_LL^{-1}\|V\|_{N+1,L,3}.
 \end{aligned}
\end{equation}
Here $X=(Z,B)$.
The quantities $X_L$ and $V_L$ measure the localized
$N$th-order thermodynamic and velocity norms, while
$T_L$ and $K_L$ use derivatives through order $N+1$
of temperature and velocity, respectively.
The parameter $K$ is the weight cap and is distinct
from the scalar quantity $K_L$.
\subsection{Weighted elliptic estimates}
Define the energy and dissipative quadratic form by
\begin{equation}\label{le:energy}
 E_{N,K}=\int W_K\Pi F_N^{\mathsf T}SF_N,\qquad
 \mathfrak D_{N,K}=\int W_K
   \left(\Theta|\nabla D_NV|^2+|\nabla D_N\Theta|^2\right).
\end{equation}

\begin{lemma}[Shell elliptic hierarchy]\label{le:elliptic-hierarchy}
If $2N\eta>3$, then
\begin{align}\label{le:hierarchy}
 \sum_L(X_L^2+V_L^2)&\le C_N(E_{N,K}+1),\\
 \sum_L(T_L^2+K_L^2)&\le C_N\mathfrak D_{N,K}
 +C_N\sum_LA_L^{2-m}L^{-2}(X_L^2+V_L^2).\notag
\end{align}
The constants are uniform in $K$ and $d_s$.
\end{lemma}
\begin{proof}
On a unit annulus, the constant-coefficient interior estimates for
$P_N=\Delta^{N/2}$ and $Q_N=\nabla\Delta^{N/2}$ are
\begin{align}
 \|f\|_{H^N(\Omega^1)}
 &\le C_N\big(\|P_Nf\|_{L^2(\Omega^2)}+\|f\|_{L^2(\Omega^2)}\big),\notag\\
 \|f\|_{H^{N+1}(\Omega^1)}
 &\le C_N\big(\|Q_Nf\|_{L^2(\Omega^2)}+\|f\|_{L^2(\Omega^2)}\big).
\end{align}
For $g\in C_c^\infty$, Plancherel gives
\begin{equation}\label{le:Fourier-elliptic}
 \|g\|_{H^j}^2\le C_j\big(\|\mathcal P_jg\|_2^2+\|g\|_2^2\big),
 \qquad (j,\mathcal P_j)=(N,P_N)\text{ or }(N+1,Q_N).
\end{equation}
In both cases $|\widehat{\mathcal P_j}(\xi)|^2=|\xi|^{2j}$.
Applying \eqref{le:Fourier-elliptic} to a cutoff of $f$ gives
\begin{equation}\label{le:elliptic-cutoff}
 \|f\|_{H^j(\Omega')}\le C\big(\|\mathcal P_jf\|_{2,\Omega''}
            +\|f\|_{H^{j-1}(\Omega'')}\big).
\end{equation}
Choose nested collars $\Omega^1=\mathcal O_0\Subset\mathcal O_1
\Subset\cdots\Subset\Omega^2$ with successive separations comparable
to $2^{-\ell}$. Cutoff derivatives and interpolation give, for some
$M_j>0$ and every fixed $0<\vartheta<1$,
\begin{equation}\label{le:elliptic-iteration}
 \begin{gathered}
 H_\ell\le\vartheta H_{\ell+1}
       +C_{j,\vartheta}2^{M_j\ell}\mathcal D_j,\\
 H_\ell=\|f\|_{H^j(\mathcal O_\ell)},\qquad
 \mathcal D_j=\|\mathcal P_jf\|_{2,\Omega^2}+\|f\|_{2,\Omega^2}.
 \end{gathered}
\end{equation}
Indeed, choose $\chi_\ell=1$ on $\mathcal O_\ell$, supported in
$\mathcal O_{\ell+1}$, with
$|\partial^\zeta\chi_\ell|\le C_\zeta2^{|\zeta|\ell}$.
Applying the whole-space elliptic estimate to $\chi_\ell f$
and expanding
\[
 \mathcal P_j(\chi_\ell f)
 =\chi_\ell\mathcal P_jf+[\mathcal P_j,\chi_\ell]f
\]
gives
\[
 H_\ell\le C_j\mathcal D_j
       +C_j2^{j\ell}
          \|f\|_{H^{j-1}(\mathcal O_{\ell+1})}.
\]
The chosen nested balls or annuli have uniform Sobolev
extension bounds, so interpolation yields
\[
 \|f\|_{H^{j-1}(\mathcal O_{\ell+1})}
 \le\epsilon H_{\ell+1}
 +C_j\epsilon^{-(j-1)}
       \|f\|_{L^2(\mathcal O_{\ell+1})},
 \qquad 0<\epsilon\le1.
\]
Taking $\epsilon=\vartheta/(C_j2^{j\ell})$, we obtain
\[
 H_\ell\le\vartheta H_{\ell+1}
       +C_{j,\vartheta}2^{j^2\ell}\mathcal D_j.
\]
Thus one may take $M_j=j^2$ in
\eqref{le:elliptic-iteration}.
Taking $\vartheta 2^{M_j}<1$ and iterating,
\begin{equation}
 \begin{aligned}
 H_0&\le\vartheta^J H_J+
 C_{j,\vartheta}\mathcal D_j
       \sum_{\ell=0}^{J-1}(\vartheta 2^{M_j})^\ell\\
 &\le\vartheta^J\|f\|_{H^j(\Omega^2)}+C_j\mathcal D_j.
 \end{aligned}
\end{equation}
The terminal term tends to zero for smooth $f$; approximation gives
the corresponding local Sobolev estimate.
Rescaling $y=Lz$ gives
\begin{align}\label{le:scaled-elliptic}
 \|f\|_{N,L,1}^2&\le C_N\big(
 L^{2N}\|P_Nf\|_{L^2(\Omega_L^2)}^2+
 \|f\|_{L^2(\Omega_L^2)}^2\big),\\
 \|f\|_{N+1,L,1}^2&\le C_N\big(
 L^{2N+2}\|Q_Nf\|_{L^2(\Omega_L^2)}^2+
 \|f\|_{L^2(\Omega_L^2)}^2\big).\notag
\end{align}
Multiply the first inequality by $c_LA_L^m$ and sum over $L$.
The highest-order terms are bounded by $C_NE_{N,K}$ using
Lemma~\ref{le:comparison} and finite overlap. The zero-order terms obey
\begin{align}\label{le:zero-energy}
 \sum_L W_K(L)A_L^mL^{-2N}\|U\|_{L^2(\Omega_L^2)}^2
 &\le C_NM^2\sum_LL^{3-2N\eta}\notag\\
 &\le C_N,
\end{align}
because $A_L\le2$ and $W_K(L)\le C_NL^{2N(1-\eta)}$.
This proves the first inequality. The zero-order contribution remains
finite despite the nonzero far-field value of $Z$.

For the second inequality, multiply the second line of
\eqref{le:scaled-elliptic} by $c_LL^{-2}$ for $f=\Theta$ and by
$c_LA_L^2L^{-2}$ for $f=V$. The highest-order terms sum to at most
$C_N\mathfrak D_{N,K}$. The remaining terms are
\begin{equation}
 \sum_LW_K(L)L^{-2N-2}
 \big(\|\Theta\|_{L^2(\Omega_L^2)}^2
              +A_L^2\|V\|_{L^2(\Omega_L^2)}^2\big).
\end{equation}
Since $|\Theta|\le CA_L|X|$, this is bounded by the lower-order sum in
\eqref{le:hierarchy}. A finite covering by neighboring collars and
Lemma~\ref{le:comparison} complete the proof.
\end{proof}

The useful coefficient consequences of \eqref{le:parameters} are
\begin{equation}\label{le:tail-powers}
 A_L^{2-m}L^{-2}\le L^{(m-2)q-2}\le1,
 \qquad A_L^{-m}L^{-2p}\le L^{mq-2p}\le1.
\end{equation}
The constants in these estimates follow from constant-coefficient
ellipticity and the shell comparison of Lemma~\ref{le:comparison}.

\subsection{Composition and commutator estimates}
The thermodynamic coefficients have the following degrees in $X$:
\begin{equation}\label{le:degrees}
 \begin{array}{c|ccccc}
 F&\mathcal F&\Theta&\Theta_X&a_X&\cR^{-1}\\\hline
 \text{homogeneous degree}&1&2&1&1-m&2-m
 \end{array}
\end{equation}

\begin{lemma}\label{le:composition}
Suppose $F$ is smooth on $Z>0$ and homogeneous of degree $e_F$.
On each collar satisfying \eqref{le:low},
\begin{equation}\label{le:composition-bound}
 \|F(X)\|_{j,L}\le C_{j,F}A_L^{e_F-1}\|X\|_{j,L},\qquad j\ge0.
\end{equation}
The constants are independent of $A_L>0$.
\end{lemma}
\begin{proof}
Fix the time and the dyadic scale $L$. Then
$A_L=L^{-q}+d_s>0$ is constant with respect to the
spatial variables. Set
\[
 D=L^{-1}\Omega_L^3,\qquad
 z=y/L,\qquad
 \xi(z)=\frac{X(Lz)}{A_L}.
\]
Thus $X(Lz)=A_L\xi(z)$.
By the choice of the dyadic regions, $D$ is a fixed
annulus for $L\ge2$, and a fixed ball for $L=1$.

We first check the range of the normalized variable $\xi$.
The shell comparison and the bounds in \eqref{le:low}
give constants $c_0,C_0>0$, independent of $L$ and $d_s$,
such that
\[
 c_0A_L\le Z(y)\le C_0A_L
 \qquad(y\in\Omega_L^3).
\]
Dividing by $A_L$ gives
\[
 c_0\le\xi_Z(z)\le C_0
 \qquad(z\in D).
\]
Moreover, the common normalization of $Z$ and $B$
preserves their ratio:
\[
 \frac{\xi_B(z)}{\xi_Z(z)}
 =\frac{B(Lz)}{Z(Lz)}.
\]
Hence $|B/Z|\le b_*$ implies
\[
 |\xi_B(z)|\le b_*\xi_Z(z).
\]
Consequently, $\xi(D)$ is contained in the fixed set
\[
 \mathcal C
 =\{(\xi_Z,\xi_B):
       c_0\le\xi_Z\le C_0,\ 
       |\xi_B|\le b_*\xi_Z\}.
\]
This set is compact and stays a positive distance from
$\{\xi_Z=0\}$.

Since $F$ is smooth on $\{Z>0\}$, its derivatives through
order $j$ are bounded on a fixed neighborhood of
$\mathcal C$. Also, $\|\xi\|_{L^\infty(D)}$ is bounded
by the preceding range estimates.
The standard integer-order Sobolev composition estimate
therefore gives
\[
 \|F(\xi)\|_{H^j(D)}
 \le C_{j,F}\bigl(1+\|\xi\|_{H^j(D)}\bigr).
\]
The constant is uniform because both the domain geometry
and the range of $\xi$ are fixed.
Furthermore,
\[
 \|\xi\|_{H^j(D)}
 \ge\|\xi_Z\|_{L^2(D)}
 \ge c_0|D|^{1/2}.
\]
Since $D$ is one of two fixed domains of positive volume,
the constant term can be absorbed, yielding
\begin{equation}\label{le:normalized-composition}
 \|F(\xi)\|_{H^j(D)}
 \le C_{j,F}\|\xi\|_{H^j(D)}.
\end{equation}

It remains to return to the original variables.
For every multi-index $\zeta$,
\[
 (\partial_y^\zeta X)(Lz)
 =A_LL^{-|\zeta|}\partial_z^\zeta\xi(z),
 \qquad \mathrm dy=L^3\,\mathrm dz.
\]
Thus, with $\|\cdot\|_{j,L}=\|\cdot\|_{j,L,3}$,
\[
 \begin{aligned}
 \|X\|_{j,L}^2
 &=\sum_{|\zeta|\le j}L^{2|\zeta|}
       \int_{\Omega_L^3}|\partial_y^\zeta X|^2\,\mathrm dy\\
 &=A_L^2L^3
       \sum_{|\zeta|\le j}
       \int_D|\partial_z^\zeta\xi|^2\,\mathrm dz\\
 &=A_L^2L^3\|\xi\|_{H^j(D)}^2.
 \end{aligned}
\]
By homogeneity,
\[
 F(X(Lz))=F(A_L\xi(z))=A_L^{e_F}F(\xi(z)).
\]
The same change of variables therefore gives
\[
 \|F(X)\|_{j,L}
 =A_L^{e_F}L^{3/2}\|F(\xi)\|_{H^j(D)}.
\]
Combining this identity with
\eqref{le:normalized-composition}, we obtain
\[
 \begin{aligned}
 \|F(X)\|_{j,L}
 &\le C_{j,F}A_L^{e_F}L^{3/2}
                   \|\xi\|_{H^j(D)}\\
 &=C_{j,F}A_L^{e_F-1}\|X\|_{j,L}.
 \end{aligned}
\]
The constant is independent of $L$ and $d_s$.
\end{proof}
\begin{lemma}[Local product and commutator bounds]\label{le:commutator}
For a homogeneous constant-coefficient differential operator $D$ of
order $N\ge2$ and smooth fields on fixed nested collars,
\begin{align}\label{le:local-product}
 \|fg\|_{N,L}
 &\le C_N\big(\|f\|_\infty\|g\|_{N,L}
                    +\|g\|_\infty\|f\|_{N,L}\big),\\
 \|[D,a]G\|_{L^2(\Omega_L^0)}
 &\le C_NL^{-N}\big[
 (L\|\nabla a\|_\infty+\|a\|_\infty)\|G\|_{N-1,L}
                    +\|a\|_{N,L}\|G\|_\infty\big].\label{le:local-comm}
\end{align}
All norms on the right are taken on enlarged collars.
\end{lemma}
\begin{proof}
Scale to a unit annulus and extend with fixed cutoffs. In the product
rule for a derivative of total order $N$, a mixed term is bounded by
\begin{equation}
 \|\partial^jf\,\partial^{N-j}g\|_2
 \le C_N\|f\|_\infty^{1-j/N}\|f\|_{H^N}^{j/N}
             \|g\|_\infty^{j/N}\|g\|_{H^N}^{1-j/N}.
\end{equation}
This follows by H\"older with reciprocal exponents $j/(2N)$ and
$(N-j)/(2N)$ and the corresponding Gagliardo--Nirenberg bounds.
Weighted arithmetic--geometric mean bounds the product by the two
endpoints in \eqref{le:local-product}. The lower total orders are
handled by the same estimate with inhomogeneous norms.
For the commutator, at least one derivative falls on $a$. Write a
term with $j$ coefficient derivatives as
$\partial^{j-1}(\nabla a)\partial^{N-j}G$, $1\le j\le N$.
Interpolation between $L^\infty$ and $H^{N-1}$, with parameters
\begin{equation}
 \vartheta=\frac{j-1}{N-1},\qquad 1-\vartheta=\frac{N-j}{N-1},
\end{equation}
gives its $L^2$ norm at most
\begin{equation}
 C_N\big(\|\nabla a\|_\infty\|G\|_{H^{N-1}}\big)^{1-\vartheta}
       \big(\|\nabla a\|_{H^{N-1}}\|G\|_\infty\big)^\vartheta.
\end{equation}
The endpoint cases $j=1,N$ are included. Summation and the
arithmetic--geometric mean inequality give the usual integer-order
commutator estimate. When the coefficient is extended with a cutoff,
$\|\nabla(\chi a)\|_\infty$ is bounded by
$C(\|\nabla a\|_\infty+\|a\|_\infty)$. The undifferentiated
coefficient term therefore accounts for the cutoff derivatives.
Rescaling replaces the unit-scale coefficient gradient
by $L\|\nabla a\|_\infty$ and yields the common $L^{-N}$, proving
\eqref{le:local-comm}.
\end{proof}

\subsection{The dissipative terms}
Write $X=(Z,B)^{\mathsf T}$. By \eqref{eq:Zh-system} and
\eqref{eq:B-system}--\eqref{eq:aX}, the source terms in the
equations for $V$ and $X$ are $\eps(s)\mathcal N_V$ and
$\eps(s)\mathcal N_X$, respectively, where
\begin{equation}\label{le:source}
 \begin{aligned}
 \mathcal N_V&=\cR^{-1}\LL V,\\
 \mathcal N_X&=\binom{\mathcal N_Z}{\mathcal N_B}
       =a_X\bigl(\kappa\Delta\Theta+Q(V)\bigr),
 \qquad
 a_X=\frac{c(\gamma-1)Z}{P}\binom{d}{1+db}.
 \end{aligned}
\end{equation}
With $D=D_N$, put
\begin{equation}\label{le:source-pairing}
 I_{N,K}=\int W_K\Pi\left\{
 DV\cdot D\mathcal N_V+(DX)^{\mathsf T}S_2D\mathcal N_X\right\}\dd y.
\end{equation}
There are two terms from each of conduction, heating, and viscosity:
\begin{align}\label{le:six}
 I_{\mathrm{th},0}&=\kappa\int W_K\Pi(DX)^{\mathsf T}S_2a_X\Delta D\Theta,
 &I_{\mathrm{th},1}&=\kappa\int W_K\Pi(DX)^{\mathsf T}S_2[D,a_X]\Delta\Theta,
 \notag\\
 I_{\mathrm{ht},0}&=\int W_K\Pi(DX)^{\mathsf T}S_2a_XDQ(V),
 &I_{\mathrm{ht},1}&=\int W_K\Pi(DX)^{\mathsf T}S_2[D,a_X]Q(V),
 \\[-2pt]
 I_{\mathrm{v},0}&=\int W_K\Pi\cR^{-1}DV\cdot\LL DV,
 &I_{\mathrm{v},1}&=\int W_K\Pi DV\cdot[D,\cR^{-1}]\LL V.
 \notag
\end{align}
Their sum is $I_{N,K}$. Viscous heating produces one derivative of $V$
above the energy level, which will be absorbed by velocity dissipation.

On a shell of radius $L$ write $A=A_L$ and set
\begin{align}\label{le:g-small}
 g_X&=\|\nabla X\|_{\infty,\Omega_L^3}+A/L,
 &g_V&=\|\nabla V\|_{\infty,\Omega_L^3}
                        +\|V\|_{\infty,\Omega_L^3}/L,\\
 \sigma_L&=A^{-m/2}(L^{-p}+A/L),
 &\Lambda_L&=A^{-m}L^{-2p}+A^{2-m}L^{-2}.
 \notag
\end{align}
The low-order hypotheses imply
\begin{equation}\label{le:g-bounds}
 g_X\le C(L^{-p}+A/L),\qquad g_V\le CL^{-p},\qquad
 \sigma_L^2\le C\Lambda_L\le C.
\end{equation}
The last inequality uses both inequalities in \eqref{le:tail-powers}.
Since $m=2\gamma/(\gamma-1)>2$ and $A\ge L^{-q}$, each negative
power of $A$ is estimated using the algebraic lower bound $L^{-q}$.
The estimates are consequently uniform in the plateau $d_s$.
The differentiated temperature satisfies
\begin{equation}\label{le:theta-low}
 |\nabla\Theta|\le CA|\nabla X|,
 \qquad |\Delta\Theta|
 \le C\big(A|\nabla^2X|+|\nabla X|^2\big)
 \le CL^{-2p}.
\end{equation}
Here $A\le2$, and the derivatives of $\Theta$ as a function of $X$
have degrees one and zero.

\subsubsection{The principal conduction term}
Define the nonlinear chain remainder
\begin{equation}\label{le:Ctheta}
 C_D=D\Theta-\Theta_X[DX].
\end{equation}
Using the exact thermodynamic pairing in \eqref{eq:pair} and \eqref{le:thermo}, integration
by parts gives
\begin{align}\label{le:thermal-identity}
 I_{\mathrm{th},0}
 &=-\kappa\int W_K|\nabla D\Theta|^2
   +\kappa\int W_K\nabla C_D\cdot\nabla D\Theta\notag\\
 &\hspace{12mm}
   -\kappa\int\nabla W_K\cdot\Theta_X[DX]\nabla D\Theta.
\end{align}
The testing factor $\Theta_X[DX]$ produces the chain remainder $C_D$.
Since $D$ commutes with Cartesian derivatives,
\begin{align}\label{le:grad-Ctheta}
 \nabla C_D
 &=D(\Theta_X\nabla X)-\Theta_X\nabla DX
                         -(\nabla\Theta_X)DX\notag\\
 &=[D,\Theta_X]\nabla X-(\nabla\Theta_X)DX.
\end{align}
The coefficient $\Theta_X$ is homogeneous of degree one,
whereas $\Theta_{XX}$ has degree zero. Thus
Lemma~\ref{le:composition} and the chain rule give
\[
 \|\Theta_X\|_\infty\le CA_L,\qquad
 \|\nabla\Theta_X\|_\infty
 \le C\|\nabla X\|_\infty,\qquad
 \|\Theta_X\|_{N,L}\le C_N\|X\|_{N,L}.
\]
Here the norms on the right are taken on $\Omega_L^3$,
and $\|\cdot\|_{j,L}=\|\cdot\|_{j,L,3}$.
The definition of the scaled shell norm also yields
\[
 \|\nabla X\|_{N-1,L}\le CL^{-1}\|X\|_{N,L},
 \qquad
 \|DX\|_{L^2(\Omega_L^0)}
 \le C_NL^{-N}\|X\|_{N,L}.
\]

Applying Lemma~\ref{le:commutator} componentwise with
$a=\Theta_X$ and $G=\nabla X$, we obtain
\begin{align*}
 \|[D,\Theta_X]\nabla X\|_{L^2(\Omega_L^0)}
 \le{}&C_NL^{-N}\Big[
 \bigl(L\|\nabla\Theta_X\|_\infty+\|\Theta_X\|_\infty\bigr)
       \|\nabla X\|_{N-1,L}\\
 &\hspace{30mm}
 +\|\Theta_X\|_{N,L}\|\nabla X\|_\infty
 \Big]\\
 \le{}&C_NL^{-N}
 \Big[
   \bigl(L\|\nabla X\|_\infty+A_L\bigr)L^{-1}
   +\|\nabla X\|_\infty
 \Big]\|X\|_{N,L}\\
 \le{}&C_Ng_XL^{-N}\|X\|_{N,L},
\end{align*}
where
\[
 g_X=\|\nabla X\|_{L^\infty(\Omega_L^3)}+\frac{A_L}{L}.
\]
The remaining product in \eqref{le:grad-Ctheta} satisfies
\[
 \begin{aligned}
 \|(\nabla\Theta_X)DX\|_{L^2(\Omega_L^0)}
 &\le\|\nabla\Theta_X\|_\infty
          \|DX\|_{L^2(\Omega_L^0)}\\
 &\le C_N\|\nabla X\|_\infty L^{-N}\|X\|_{N,L}\\
 &\le C_Ng_XL^{-N}\|X\|_{N,L}.
 \end{aligned}
\]
Combining these bounds with \eqref{le:grad-Ctheta} gives
\begin{equation}\label{le:Ctheta-bound}
 \|\nabla C_D\|_{L^2(\Omega_L^0)}
 \le C_Ng_XL^{-N}\|X\|_{N,L}.
\end{equation}
The weight derivative satisfies
\begin{equation}\label{le:weight-derivative}
 |\nabla\log W_K|\le C_N/L
 \quad\text{on }\Omega_L^0,
\end{equation}
with a constant independent of $K$.On a shell of radius $L$, write $A=A_L$ and denote the
two error terms by
\[
 \begin{aligned}
 I_{1,L}
 &:=\kappa\int_{\Omega_L^0}
       W_K\nabla C_D\cdot\nabla D\Theta\,\mathrm dy,\\
 I_{2,L}
 &:=-\kappa\int_{\Omega_L^0}
       \nabla W_K\cdot
       \bigl(\Theta_X[DX]\nabla D\Theta\bigr)\,\mathrm dy.
 \end{aligned}
\]
Since $\nabla D$ has order $N+1$, the scaled shell norm gives
\[
 \|\nabla D\Theta\|_{L^2(\Omega_L^0)}
 \le C_NL^{-N-1}\|\Theta\|_{N+1,L}.
\]
Using the shell comparison for $W_K$, the Cauchy--Schwarz
inequality, and \eqref{le:Ctheta-bound}, we obtain
\[
 \begin{aligned}
 |I_{1,L}|
 &\le C_NW_K(L)
       \|\nabla C_D\|_{L^2(\Omega_L^0)}
       \|\nabla D\Theta\|_{L^2(\Omega_L^0)}\\
 &\le C_NW_K(L)g_XL^{-2N-1}
       \|X\|_{N,L}\|\Theta\|_{N+1,L}.
 \end{aligned}
\]

For the second term, the degree-one homogeneity of
$\Theta_X$ and the shell bounds on $Z$ give
$\|\Theta_X\|_{L^\infty(\Omega_L^3)}\le CA$.
Consequently,
\[
 \begin{aligned}
 \|\Theta_X[DX]\|_{L^2(\Omega_L^0)}
 &\le CA\|DX\|_{L^2(\Omega_L^0)}\\
 &\le C_NAL^{-N}\|X\|_{N,L}.
 \end{aligned}
\]
By \eqref{le:weight-derivative} and the shell comparison,
\[
 |\nabla W_K(y)|
 \le \frac{C_NW_K(L)}L
 \qquad(y\in\Omega_L^0).
\]
Therefore,
\[
 \begin{aligned}
 |I_{2,L}|
 &\le \frac{C_NW_K(L)}L
       \|\Theta_X[DX]\|_{L^2(\Omega_L^0)}
       \|\nabla D\Theta\|_{L^2(\Omega_L^0)}\\
 &\le C_NW_K(L)AL^{-2N-2}
       \|X\|_{N,L}\|\Theta\|_{N+1,L}\\
 &\le C_NW_K(L)g_XL^{-2N-1}
       \|X\|_{N,L}\|\Theta\|_{N+1,L},
 \end{aligned}
\]
where the last inequality uses
\[
 g_X=\|\nabla X\|_{L^\infty(\Omega_L^3)}+\frac AL
 \ge\frac AL.
\]
Combining the two estimates gives
\[
 |I_{1,L}|+|I_{2,L}|
 \le C_NW_K(L)L^{-2N-1}g_X
       \|X\|_{N,L}\|\Theta\|_{N+1,L}.
\]

By the definitions of $X_L$, $T_L$, and $c_L$,
\[
 \begin{aligned}
 X_LT_L
 &=c_LA^{m/2}L^{-1}
       \|X\|_{N,L}\|\Theta\|_{N+1,L}\\
 &=W_K(L)A^{m/2}L^{-2N-1}
       \|X\|_{N,L}\|\Theta\|_{N+1,L}.
 \end{aligned}
\]
Moreover, the low-order derivative bounds imply
\[
 g_X\le C\left(L^{-p}+\frac AL\right).
\]
Recalling
\[
 \sigma_L=A^{-m/2}\left(L^{-p}+\frac AL\right),
\]
we conclude that
\begin{align}\label{le:thermal-principal-bound}
 |I_{1,L}|+|I_{2,L}|
 &\le C_NA^{-m/2}g_XX_LT_L\notag\\
 &\le C_N\sigma_LX_LT_L.
\end{align}
Thus the error estimate uses derivatives of $X$ only
through order $N$, together with derivatives of $\Theta$
through order $N+1$, as supplied by the thermal dissipation.

\subsubsection{The conduction commutator}
Homogeneity of $a_X$ gives
\begin{equation}\label{le:aX-endpoints}
 |a_X|\le CA^{1-m},\qquad
 |\nabla a_X|\le CA^{-m}|\nabla X|,\qquad
 \|a_X\|_{N,L}\le C_NA^{-m}\|X\|_{N,L}.
\end{equation}
Apply \eqref{le:local-comm} with $G=\Delta\Theta$. The scaled shell norm and \eqref{le:theta-low} give
\[
 \|\Delta\Theta\|_{N-1,L}
 \le CL^{-2}\|\Theta\|_{N+1,L},
 \qquad
 \|\Delta\Theta\|_\infty\le CL^{-2p}.
\]
Moreover, \eqref{le:aX-endpoints} implies
\[
 L\|\nabla a_X\|_\infty+\|a_X\|_\infty
 \le CA^{-m}\bigl(L\|\nabla X\|_\infty+A\bigr)
 =CA^{-m}Lg_X.
\]
Applying Lemma~\ref{le:commutator} with $G=\Delta\Theta$,
we therefore obtain
\begin{align}\label{le:thermal-comm-raw}
 \|[D,a_X]\Delta\Theta\|_{L^2(\Omega_L^0)}
 \le{}&C_NL^{-N}\Big[
 \bigl(L\|\nabla a_X\|_\infty+\|a_X\|_\infty\bigr)
       \|\Delta\Theta\|_{N-1,L}
 +\|a_X\|_{N,L}\|\Delta\Theta\|_\infty
 \Big]\notag\\
 \le{}&C_NA^{-m}L^{-N}\Big[
 Lg_X\,L^{-2}\|\Theta\|_{N+1,L}
 +\|X\|_{N,L}L^{-2p}
 \Big]\notag\\
 \le{}&C_NA^{-m}\left(
 g_XL^{-N-1}\|\Theta\|_{N+1,L}
 +L^{-N-2p}\|X\|_{N,L}
 \right).
\end{align}
The testing factor satisfies
\[
 \begin{aligned}
 \|W_K\Pi S_2DX\|_{L^2(\Omega_L^0)}
 &\le C_NW_K(L)A^m
       \|DX\|_{L^2(\Omega_L^0)}\\
 &\le C_NW_K(L)A^mL^{-N}\|X\|_{N,L},
 \end{aligned}
\]
where we used the shell comparison, the uniform bound
on $S_2$, and the definition of the scaled shell norm. Multiplying and using the definitions
of the shell variables gives
\begin{align}\label{le:thermal-comm-bound}
 |I_{\mathrm{th},1}|_{\Omega_L^0}
 &\le C_N\left(A^{-m/2}g_XX_LT_L
                       +A^{-m}L^{-2p}X_L^2\right)\notag\\
 &\le C_N\left(\sigma_LX_LT_L+\Lambda_LX_L^2\right).
\end{align}

\subsubsection{The principal heating term}
The viscous heating is a quadratic form in $\nabla V$:
\begin{equation}\label{le:Qform}
 Q(V)
 =\frac{\mu}{2}
   \left|\nabla V+(\nabla V)^{\mathsf T}\right|^2
   +\lambda(\Div V)^2.
\end{equation}
The local product estimate, including the lower-order cutoff terms,
gives
\begin{equation}\label{le:Qhigh}
 \|Q(V)\|_{N,L}
 \le C_N\frac{g_V}{L}\|V\|_{N+1,L}.
\end{equation}
The identity $\Pi S_2a_X=\Theta_X$ then gives
\begin{align}\label{le:heating-principal-bound}
 |I_{\mathrm{ht},0}|_{\Omega_L^0}
 &\le C_NW_K(L)A L^{-2N-1}g_V
                     \|X\|_{N,L}\|V\|_{N+1,L}\notag\\
 &=C_NA^{-m/2}g_VX_LK_L
 \le C_N\sigma_LX_LK_L.
\end{align}

\subsubsection{The heating commutator}
At one lower derivative order the quadratic form satisfies
\begin{equation}\label{le:Qlower}
 \|Q(V)\|_{N-1,L}\le C_N\frac{g_V}{L}\|V\|_{N,L},
 \qquad \|Q(V)\|_{\infty,\Omega_L^3}\le CL^{-2p}.
\end{equation}
Equations \eqref{le:aX-endpoints}, \eqref{le:local-comm}, and
\eqref{le:Qlower} imply
\begin{align}\label{le:heating-comm-raw}
 \|[D,a_X]Q(V)\|_{L^2(\Omega_L^0)}
 \le{}&C_NL^{-N}\Big[
 \bigl(L\|\nabla a_X\|_\infty+\|a_X\|_\infty\bigr)
       \|Q(V)\|_{N-1,L}
 +\|a_X\|_{N,L}\|Q(V)\|_\infty
 \Big]\notag\\
 \le{}&C_NL^{-N}\left[
 A^{-m}Lg_X\,\frac{g_V}{L}\|V\|_{N,L}
 +A^{-m}\|X\|_{N,L}L^{-2p}
 \right]\notag\\
 \le{}&C_NA^{-m}L^{-N}
 \left(
 g_Xg_V\|V\|_{N,L}
 +L^{-2p}\|X\|_{N,L}
 \right).
\end{align}
After multiplication by the same state testing factor as above,
\begin{align}\label{le:heating-comm-bound}
 |I_{\mathrm{ht},1}|_{\Omega_L^0}
 &\le C_N\left(A^{-m}g_Xg_VX_LV_L
                    +A^{-m}L^{-2p}X_L^2\right)\notag\\
 &\le C_N\Lambda_L(X_L^2+V_L^2).
\end{align}
For the last inequality use
\begin{equation}
 A^{-m}g_Xg_V
 \le C\left(A^{-m}L^{-2p}
                    +A^{1-m}L^{-1-p}\right)
 \le C\Lambda_L,
\end{equation}
where the mixed term is the geometric mean of the two terms in
$\Lambda_L$.

\subsubsection{The principal viscosity term}
The thermodynamic coefficients satisfy
\begin{equation}\label{le:viscous-coefficient}
 \Pi\cR^{-1}=\Theta.
\end{equation}
Since $\LL=\mu\Delta+(\mu+\lambda)\nabla\Div$,
\begin{align}\label{le:viscous-principal}
 I_{\mathrm{v},0}
 &=-\int W_K\Theta
       \left(\mu|\nabla DV|^2+(\mu+\lambda)|\Div DV|^2\right)
       +E_{\mathrm v},\\
 E_{\mathrm v}
 &=-\mu\int\nabla(W_K\Theta)\cdot\nabla DV\cdot DV\notag\\
 &\quad-(\mu+\lambda)\int\nabla(W_K\Theta)\cdot DV\,\Div DV.
 \notag
\end{align}
The physical ellipticity condition yields
$\mu+\lambda\ge\mu/3>0$. Moreover,
\begin{equation}\label{le:viscous-weight-bound}
 |\Theta\nabla\log W_K+\nabla\Theta|
 \le C_N(A^2/L+A|\nabla X|)\le C_NA g_X.
\end{equation}
Thus the error on a shell is bounded by
\begin{align}\label{le:viscous-principal-error}
 |E_{\mathrm v}|_{\Omega_L^0}
 &\le C_NW_K(L)A g_XL^{-2N-1}
                         \|V\|_{N,L}\|V\|_{N+1,L}\notag\\
 &=C_NA^{-m/2}g_XV_LK_L
 \le C_N\sigma_LV_LK_L.
\end{align}

\subsubsection{The viscosity commutator}
The coefficient $a_V=\cR^{-1}$ has degree $2-m$. Therefore
\begin{equation}\label{le:aV-endpoints}
 |a_V|\le CA^{2-m},\qquad
 |\nabla a_V|\le CA^{1-m}|\nabla X|,\qquad
 \|a_V\|_{N,L}\le C_NA^{1-m}\|X\|_{N,L}.
\end{equation}
The Lam\'e operator has constant coefficients and order two, so
\begin{align}\label{le:viscous-comm-raw}
 \|[D,a_V]\LL V\|_{2,\Omega_L^0}
 &\le C_NL^{-N}\Big[
 (L\|\nabla a_V\|_\infty+\|a_V\|_\infty)
       \|\LL V\|_{N-1,L}
 +\|a_V\|_{N,L}\|\LL V\|_\infty\Big]\notag\\
 &\le C_NA^{1-m}L^{-N}\Big[
 (L\|\nabla X\|_\infty+A)L^{-2}\|V\|_{N+1,L}
 +L^{-2p}\|X\|_{N,L}\Big]\notag\\
 &\le C_NA^{1-m}\left(
 g_XL^{-N-1}\|V\|_{N+1,L}
 +L^{-N-2p}\|X\|_{N,L}\right).
\end{align}
The second term uses $|\LL V|\le CL^{-2p}$. Multiplication by
$CW_K(L)A^mL^{-N}\|V\|_{N,L}$ gives
\begin{align}\label{le:viscous-comm-bound}
 |I_{\mathrm{v},1}|_{\Omega_L^0}
 &\le C_N\left(A^{-m/2}g_XV_LK_L
                    +A^{1-m}L^{-2p}X_LV_L\right)\notag\\
 &\le C_N\left(\sigma_LV_LK_L
                     +\Lambda_L(X_L^2+V_L^2)\right).
\end{align}
Here $A^{1-m}\le2A^{-m}$.

\begin{proposition}[Uniform estimate for the diffusive source]
\label{le:source-proposition}
Fix an even integer $N$ with $2N\eta>3$.
Assume \eqref{le:low} and \eqref{le:parameters}. At the time $s$
under consideration, suppose also that
\[
 (V,Z-d_s,B)(s)\in H^{N+2}(\R^3).
\]
This regularity follows from the weighted estimates of
Section~\ref{sec:local-flow} on each finite similarity interval.
Then there are constants $c_N,C_N>0$, independent of $K$, $d_s$
and the $H^{N+2}$ norm above, such that
\begin{equation}\label{le:source-conclusion}
 I_{N,K}\le-c_N\mathfrak D_{N,K}+C_N(E_{N,K}+1).
\end{equation}
\end{proposition}
\begin{proof}
For fixed $s$ and $K$, we have $\inf Z>0$ and $W_K\le K$.
By \eqref{le:source} and the Sobolev product estimates,
\[
 D_N V,\ D_N X,\ D_N\mathcal N_V,\ D_N\mathcal N_X
 \in L^2(\R^3).
\]
Since $\Pi$ and $S_2$ are bounded, the integral in
\eqref{le:source-pairing} converges absolutely.

The negative terms in \eqref{le:thermal-identity} and
\eqref{le:viscous-principal} control a fixed positive multiple
of $\mathfrak D_{N,K}$.
For each remaining error term $\int r_i\,\dd y$, the preceding
Cauchy--Schwarz estimates also bound the integral of $|r_i|$
on each shell. Hence
\[
 \left|\int_{\R^3}r_i\,\dd y\right|
 \le \int_{\R^3}|r_i|\,\dd y
 \le \sum_L\int_{\Omega_L^0}|r_i|\,\dd y .
\]
Summing the six estimates over the shells gives the bound
\begin{equation}\label{le:six-error-sum}
 C_N\sum_L\sigma_L(X_L+V_L)(T_L+K_L)
       +C_N\sum_L\Lambda_L(X_L^2+V_L^2).
\end{equation}
For any $a>0$, Young's inequality gives
\begin{equation}
 C_N\sigma_L(X_L+V_L)(T_L+K_L)
 \le a(T_L^2+K_L^2)+C_{N,a}\Lambda_L(X_L^2+V_L^2).
\end{equation}
For some $c_*>0$, \eqref{le:hierarchy} and
\eqref{le:tail-powers} therefore give
\begin{equation}\label{le:source-absorption}
 I_{N,K}\le-(c_*-aC_N)\mathfrak D_{N,K}
                +C_{N,a}(E_{N,K}+1).
\end{equation}
Taking $aC_N\le c_*/2$ proves \eqref{le:source-conclusion}.
\end{proof}

\subsection{The energy identity}

In this subsection, $S=\operatorname{diag}(1,S_2)$ acts on
$F_N=(v_N,z_N,B_N)^{\mathsf T}$. All unmarked integrals are
over $\R^3$, and primes denote radial derivatives.

We start from the differentiated system
\[
 \partial_sF_N+A_R\partial_RF_N+G_RF_N+NL_1F_N
       +(\la I+K_0)F_N
 =\mathcal R_N+\eps\mathcal N_N.
\]
Take its Euclidean inner product with $W_K\Pi SF_N$.
Since $W_K$ is independent of $s$ and $S^{\mathsf T}=S$,
\[
 \frac12\frac{\dd}{\dd s}E_{N,K}
 =\int W_K\Pi F_N^{\mathsf T}S\partial_sF_N
  +\frac12\int W_KF_N^{\mathsf T}
                    \partial_s(\Pi S)F_N.
\]
Substitution of the differentiated equations gives
\begin{align}\label{le:tested-energy}
 \frac12E_{N,K}'
 ={}&-\int W_K\Pi F_N^{\mathsf T}SA_R\partial_RF_N
     -\int W_K\Pi F_N^{\mathsf T}SG_RF_N\notag\\
 &-N\int W_K\Pi F_N^{\mathsf T}SL_1F_N
     -\int W_K\Pi F_N^{\mathsf T}S(\la I+K_0)F_N\notag\\
 &+\frac12\int W_KF_N^{\mathsf T}\partial_s(\Pi S)F_N
     +\int W_K\Pi F_N^{\mathsf T}S\mathcal R_N
     +\eps I_{N,K}.
\end{align}

We first compute the transport contribution and the derivatives
of the thermodynamic coefficients. Recall that
\[
 \Pi=C_RC_\theta Z^m,\qquad b=ch,\qquad m\alpha=\gamma.
\]
The equations for $Z$ and $h$ imply
\begin{align}\label{le:time-coefficients}
 \Ds\log\Pi
 &=m\frac{\Ds Z}{Z}\notag\\
 &=-m\la-m\alpha\Div V
       +\eps\frac{m\alpha}{\gamma}\mathcal Q
  =-m\la-\gamma\Div V+\eps\mathcal Q,\notag\\
 \Ds S
 &=S_b\Ds b=c\eps\mathcal Q S_b,
 \qquad S_b=\partial_bS.
\end{align}
Set
\begin{equation}\label{le:H-energy}
 H_K=\frac{SL_1+L_1^{\mathsf T}S}{2}
       -\frac{\omega_K}{2}SA_R,
 \qquad
 \omega_0=\frac{3\beta-m\la-(\gamma-1)\Div V}{2}.
\end{equation}

Separate the $wI$ part of $A_R$ and write its contribution,
together with the coefficient time derivative, as
\[
 \mathcal T
 =-\int W_K\Pi wF_N^{\mathsf T}S\partial_RF_N
  +\frac12\int W_KF_N^{\mathsf T}\partial_s(\Pi S)F_N.
\]

Throughout this subsection, spatial integrals are taken over
$\R^3$ with respect to $\dd y$. For a radial integrand,
\[
 \int_{\R^3}g(|y|)\dd y
 =4\pi\int_0^\infty g(R)R^2\dd R,
 \qquad R=|y|.
\]
We write the integration domain and measure explicitly below.

Since $S^{\mathsf T}=S$,
\[
 \partial_R(F_N^{\mathsf T}SF_N)
 =2F_N^{\mathsf T}S\partial_RF_N
       +F_N^{\mathsf T}S'F_N.
\]
Passing to radial coordinates and integrating by parts gives
\begin{align*}
 &-\int_{\R^3}W_K\Pi w
                  F_N^{\mathsf T}S\partial_RF_N\dd y\\
 &\quad=-4\pi\int_0^\infty R^2W_K\Pi w
                  F_N^{\mathsf T}S\partial_RF_N\dd R\\
 &\quad=2\pi\int_0^\infty
       (R^2W_K\Pi w)'F_N^{\mathsf T}SF_N\dd R
       +2\pi\int_0^\infty R^2W_K\Pi w
                         F_N^{\mathsf T}S'F_N\dd R\\
 &\quad=\frac12\int_{\R^3}
       \frac{(R^2W_K\Pi w)'}{R^2}
                         F_N^{\mathsf T}SF_N\dd y
       +\frac12\int_{\R^3}W_K\Pi w
                         F_N^{\mathsf T}S'F_N\dd y.
\end{align*}
In the last line we have returned to the three-dimensional
volume measure $\dd y$. Expanding the coefficient gives
\[
 \frac{(R^2W_K\Pi w)'}{R^2}
 =W_K\Pi\left(
       w'+\frac{2w}{R}
       +w\frac{W_K'}{W_K}
       +w\frac{\Pi'}{\Pi}\right).
\]
Also,
\[
 \partial_s(\Pi S)
 =\Pi\big((\partial_s\log\Pi)S+\partial_sS\big).
\]
Therefore,
\begin{align*}
 \mathcal T
 &:=-\int_{\R^3}W_K\Pi w
                  F_N^{\mathsf T}S\partial_RF_N\dd y
   +\frac12\int_{\R^3}W_KF_N^{\mathsf T}
                          \partial_s(\Pi S)F_N\dd y\\
 &=\frac12\int_{\R^3}W_K\Pi F_N^{\mathsf T}
 \left[
 \left(
 w'+\frac{2w}{R}
 +w\frac{W_K'}{W_K}
 +w\frac{\Pi'}{\Pi}
 +\partial_s\log\Pi
 \right)S
 +wS'+\partial_sS
 \right]F_N\dd y.
\end{align*}
Since $\Ds=\partial_s+w\partial_R$ on radial coefficients,
\[
 \partial_s\log\Pi+w\frac{\Pi'}{\Pi}=\Ds\log\Pi,
 \qquad
 \partial_sS+wS'=\Ds S.
\]
Hence
\[
 \mathcal T
 =\frac12\int_{\R^3}W_K\Pi F_N^{\mathsf T}
 \left[
 \left(w'+\frac{2w}{R}
       +w\frac{W_K'}{W_K}+\Ds\log\Pi\right)S
       +\Ds S
 \right]F_N\dd y.
\]
Since
\[
 w'+\frac{2w}{R}=3\beta+\Div V,
 \qquad
 \frac{W_K'}{W_K}=N\omega_K,
\]
equation~\eqref{le:time-coefficients} gives
\begin{align}\label{le:transport-contribution}
 \mathcal T
 ={}&\int W_K\Pi\omega_0F_N^{\mathsf T}SF_N
   +\frac N2\int W_K\Pi\omega_KwF_N^{\mathsf T}SF_N\notag\\
 &+\frac\eps2\int W_K\Pi\mathcal Q
                    F_N^{\mathsf T}(S+cS_b)F_N.
\end{align}

Next consider the acoustic coupling and the geometric term.
Direct multiplication gives
\[
 SA_R=wS+\alpha eZ
 \begin{pmatrix}
 0&1&0\\
 1&0&0\\
 0&0&0
 \end{pmatrix},
 \qquad
 F_N^{\mathsf T}SG_RF_N
 =\frac{2\alpha eZ}{R}v_Nz_N.
\]
Define the combined contribution of the acoustic coupling
and the radial geometric term by
\[
 \begin{aligned}
 \mathcal A
 :={}&-\int_{\R^3}W_K\Pi
 F_N^{\mathsf T}S(A_R-wI)\partial_RF_N\dd y\\
 &-\int_{\R^3}W_K\Pi
 F_N^{\mathsf T}SG_RF_N\dd y\\
 ={}&-\alpha\int_{\R^3}W_K\Pi eZ
 \left(v_Nz_N'+z_Nv_N'
       +\frac2R v_Nz_N\right)\dd y.
 \end{aligned}
\] 
Since $v_Nz_N'+z_Nv_N'=(v_Nz_N)'$, radial integration
by parts gives
\begin{align}\label{le:acoustic-parts}
 \mathcal A
 &=-4\pi\alpha\int_0^\infty R^2W_K\Pi eZ
       \left((v_Nz_N)'+\frac2R v_Nz_N\right)\dd R\notag\\
 &=4\pi\alpha\int_0^\infty
       \left[(R^2W_K\Pi eZ)'-2RW_K\Pi eZ\right]
       v_Nz_N\dd R\notag\\
 &=\alpha\int(W_K\Pi eZ)'v_Nz_N.
\end{align}
Thus the derivative of the radial volume factor cancels
the contribution of $G_R$. Moreover,
\[
 \frac{\Pi'}{\Pi}=m\frac{Z'}Z,\qquad
 \frac{e'}e=\frac{2b'}d,
\]
and hence
\begin{align}\label{le:acoustic-coefficient}
 (W_K\Pi eZ)'
 &=W_K\Pi e\left(
       \frac{W_K'}{W_K}Z+\frac{\Pi'}{\Pi}Z
       +\frac{e'}eZ+Z'\right)\notag\\
 &=W_K\Pi e\left(
       N\omega_KZ+(m+1)Z'+\frac{2Zb'}d\right).
\end{align}
Consequently,
\begin{align}\label{le:acoustic-contribution}
 \mathcal A
 ={}&N\alpha\int W_K\Pi\omega_KeZ\,v_Nz_N\notag\\
 &+\alpha\int W_K\Pi e
       \left((m+1)Z'+\frac{2Zb'}d\right)v_Nz_N.
\end{align}

We now combine all terms proportional to $N$. The identities
\[
 F_N^{\mathsf T}SA_RF_N
 =wF_N^{\mathsf T}SF_N+2\alpha eZ\,v_Nz_N,
 \qquad
 F_N^{\mathsf T}SL_1F_N
 =\frac12F_N^{\mathsf T}(SL_1+L_1^{\mathsf T}S)F_N
\]
give
\begin{align}\label{le:N-energy-terms}
 &-N\int W_K\Pi F_N^{\mathsf T}SL_1F_N
 +\frac N2\int W_K\Pi\omega_KwF_N^{\mathsf T}SF_N\notag\\
 &\qquad+N\alpha\int W_K\Pi\omega_KeZ\,v_Nz_N\notag\\
 &\quad=-N\int W_K\Pi F_N^{\mathsf T}
 \left(\frac{SL_1+L_1^{\mathsf T}S}{2}
       -\frac{\omega_K}{2}SA_R\right)F_N\notag\\
 &\quad=-N\int W_K\Pi F_N^{\mathsf T}H_KF_N.
\end{align}
Substituting \eqref{le:transport-contribution},
\eqref{le:acoustic-contribution}, and \eqref{le:N-energy-terms}
into \eqref{le:tested-energy}, we obtain
\begin{align}\label{le:exact-energy}
 \frac12\frac{\dd}{\dd s}E_{N,K}
 &=-N\int W_K\Pi F_N^{\mathsf T}H_KF_N\notag\\
 &\quad+\int W_K\Pi\left\{
 \omega_0F_N^{\mathsf T}SF_N
 -F_N^{\mathsf T}S(\la I+K_0)F_N\right.\notag\\
 &\hspace{38mm}\left.
 +\alpha e\left((m+1)Z'+\frac{2Zb'}d\right)v_Nz_N\right\}\notag\\
 &\quad+\frac\eps2\int W_K\Pi\mathcal Q
                   F_N^{\mathsf T}(S+cS_b)F_N\notag\\
 &\quad+\int W_K\Pi F_N^{\mathsf T}S\mathcal R_N
       +\eps I_{N,K}.
\end{align}

\begin{lemma}[Order-independent lower-order coefficient bound]
\label{le:Czero}
There is a constant $C_0$, independent of $N$, $K$, and $d_s$,
such that the second integral on the right-hand side of
\eqref{le:exact-energy} is bounded in absolute value by
$C_0E_{N,K}$. The third integral is bounded in absolute value
by $C\eps E_{N,K}$, with $C$ independent of $N$, $K$, and $d_s$.
\end{lemma}

\begin{proof}
For $|b|\le b_*$, the matrices $S$, $S^{-1}$, and $S_b$
have uniform norm bounds. In particular,
\[
 |F_N|^2\le C F_N^{\mathsf T}SF_N.
\]
The low-order assumptions \eqref{le:low} give
\[
 |\omega_0|+\|K_0\|_{{\infty}}\le C.
\]
Moreover, since $B=bZ$,
\[
 Zb'=B'-bZ',
 \qquad
 \left|(m+1)Z'+\frac{2Zb'}d\right|
 \le C(|Z'|+|B'|)\le C.
\]
All these constants are independent of $N$, $K$, and the plateau.

We estimate the three terms in the second integral separately:
\begin{align*}
 |\omega_0F_N^{\mathsf T}SF_N|
 &\le C F_N^{\mathsf T}SF_N,\\
 |F_N^{\mathsf T}S(\la I+K_0)F_N|
 &\le \|S\|_{\infty}\,\|\la I+K_0\|_{\infty}\,|F_N|^2
 \le C F_N^{\mathsf T}SF_N,\\
 \left|\alpha e\left((m+1)Z'+\frac{2Zb'}d\right)v_Nz_N\right|
 &\le C|v_Nz_N|
 \le \frac C2(v_N^2+z_N^2)
 \le C F_N^{\mathsf T}SF_N.
\end{align*}
Multiplying by the positive weight $W_K\Pi$ and integrating
over $\R^3$ therefore bounds the absolute value of the
second integral by
\[
 C_0\int_{\R^3}W_K\Pi F_N^{\mathsf T}SF_N\dd y
 =C_0E_{N,K}.
\]

For the third integral, first estimate $\mathcal Q$ uniformly.
The temperature coefficient satisfies
$|\Theta_X|\le CZ$ and $|\Theta_{XX}|\le C$, so
\[
 |\Delta\Theta|
 \le C\big(Z|\nabla^2X|+|\nabla X|^2\big)
 \le C\br^{-2p}.
\]
Together with $|\nabla V|^2\le C\br^{-2p}$ and
$Z\ge c_A\br^{-q}$, this gives
\begin{equation}\label{le:Qbounded}
 |\mathcal Q|
 \le CZ^{-m}\left(|\Delta\Theta|+|\nabla V|^2\right)
 \le C\br^{mq-2p}\le C,
\end{equation}
where $mq<2p$.
Furthermore,
\[
 \left|F_N^{\mathsf T}(S+cS_b)F_N\right|
 \le \big(\|S\|+c\|S_b\|\big)|F_N|^2
 \le C F_N^{\mathsf T}SF_N.
\]
Consequently,
\begin{align*}
 &\left|
 \frac{\eps}{2}\int_{\R^3}W_K\Pi\mathcal Q
           F_N^{\mathsf T}(S+cS_b)F_N\dd y
 \right|\\
 &\qquad\le
 C\eps\|\mathcal Q\|_\infty
       \int_{\R^3}W_K\Pi F_N^{\mathsf T}SF_N\dd y
 \le C\eps E_{N,K}.
\end{align*}
This proves both bounds.
\end{proof}

\subsection{The interior remainder}
Fix $R_0\ge2$ and use nested balls of radii comparable to $R_0$.
On these balls the lower bound in \eqref{le:low} gives
\begin{equation}\label{le:core-floor}
 Z\ge c_A\langle 4R_0\rangle^{-q}>0.
\end{equation}
This lower bound depends on $R_0$ and is uniform in $s$ and $d_s$.
All derivatives of the coefficient functions on the range of $X$ are
therefore bounded by constants depending on $R_0$ and the differentiation
order. Also $W_K\ge1/2$ for $K\ge1$, since $\phi\ge1$.
The elliptic estimate on nested balls gives
\begin{equation}\label{le:core-HN}
 \|U\|_{H^N(B_{2R_0})}
 \le C_{N,R_0}\left(E_{N,K}^{1/2}+1\right).
\end{equation}
The term $1$ contains the fixed low-order bound on the larger ball.

\begin{lemma}[Mixed products below the principal order]
\label{le:mixed-core}
For $N\ge6$ and $2\le j\le N-1$, on fixed nested balls,
\begin{align}\label{le:mixed-core-bound}
 \|\nabla^jF\,\nabla^{N+1-j}g\|_2
 \le C_{N,R_0}\big(&\|F\|_{W^{2,\infty}}\|g\|_{H^{N-1}}
                 +\|g\|_{W^{2,\infty}}\|F\|_{H^{N-1}}\big).
\end{align}
Smooth compositions of $X$ obey the same estimate with constants
depending additionally on the fixed state range in \eqref{le:core-floor}.
\end{lemma}
\begin{proof}
Apply interpolation between $L^\infty$ and $H^{N-3}$ to
$\nabla^2F$ and $\nabla^2g$. Write
\begin{equation}
 a=j-2,\quad b=N-1-j,\quad a+b=N-3,\qquad
 \theta_1=\frac a{N-3},\quad \theta_2=\frac b{N-3}.
\end{equation}
For $1/p_i=\theta_i/2$, the interpolation bounds read
\begin{align}
 \|\nabla^a\nabla^2F\|_{p_1}
 &\le C\|\nabla^2F\|_\infty^{1-\theta_1}
                 \|F\|_{H^{N-1}}^{\theta_1},\notag\\
 \|\nabla^b\nabla^2g\|_{p_2}
 &\le C\|\nabla^2g\|_\infty^{1-\theta_2}
                 \|g\|_{H^{N-1}}^{\theta_2}.
\end{align}
Localized versions include harmless lower-order terms controlled by the
inhomogeneous norms displayed here. Since $\theta_1+\theta_2=1$,
H\"older's inequality gives an $L^2$ product. Weighted arithmetic--geometric
mean then bounds this product by the right side of
\eqref{le:mixed-core-bound}. Tame composition on the compact positive
state range bounds the high norm of a smooth coefficient by
$C(1+\|X\|_{H^{N-1}})$ and its low norm by the fixed low-order
bounds, proving the final assertion.
\end{proof}

The chain remainder $C_{\mathcal F,N}$ consists of terms
\begin{equation}\label{le:chain-core-product}
 \mathcal F^{(a)}(X)
   [\partial^{\zeta_1}X,\ldots,\partial^{\zeta_a}X],
 \qquad a\ge2,\quad |\zeta_i|\ge1,\quad
 \sum_i|\zeta_i|=N,\quad \max_i|\zeta_i|\le N-1.
\end{equation}
For each factor interpolate derivatives of $\nabla X$ between
$L^\infty$ and $H^{N-2}$ with exponent
\begin{equation}\label{le:chain-exponents}
 \vartheta_i=\frac{|\zeta_i|-1}{N-2},\qquad
 \sum_i\vartheta_i=\frac{N-a}{N-2}\le1.
\end{equation}
The resulting H\"older exponent is at least $2$. Since the ball has
fixed finite measure, this bounds the product in $L^2$ by
$C(1+\|X\|_{H^{N-1}})$; the exponent of the high norm is at most
one. In particular,
\begin{equation}\label{le:chain-core-bound}
 \|C_{\mathcal F,N}\|_{L^2(B_{R_0})}
 \le C_{N,R_0}\left(1+\|X\|_{H^{N-1}(B_{2R_0})}\right).
\end{equation}
The linear dependence on $\|X\|_{H^{N-1}}$ will give a sublinear
bound in terms of the energy.

We now identify all the terms remaining in $\mathcal R_N$.
The principal terms $A_R\partial_RF_N+G_RF_N$, the
one-coefficient-derivative terms $NL_1F_N$, and the endpoint
terms $(\la I+K_0)F_N$ have already been placed on the
left-hand side of \eqref{le:DN-system}. The remaining
first-order terms split as
\[
 \mathcal R_N
 =\mathcal R_N^{\mathrm{mix}}
  +\mathcal R_N^{\mathrm{chain}}
  +\mathcal R_N^{\mathrm{geom}}.
\]
The dissipative term $\eps\mathcal N_N$ is kept separate.
We estimate these three remainders on $B_{R_0}$, using
norms of the state on the larger ball $B_{2R_0}$.

\medskip
\noindent\textit{Mixed-product terms.}
The Cartesian product expansion shows that
$\mathcal R_N^{\mathrm{mix}}$ consists of finite sums of
the following products, with the appropriate contractions
of Cartesian indices:
\[
 \begin{array}{c|l}
 \text{equation}&\text{mixed products}\\ \hline
 V&
 \partial^\zeta V_i\,\partial^\xi V_j,\qquad
 \partial^\zeta\mathcal F(X)\,\partial^\xi Z\\[1mm]
 Z&
 \partial^\zeta V_i\,\partial^\xi Z,\qquad
 \partial^\zeta Z\,\partial^\xi V_i\\[1mm]
 B&
 \partial^\zeta V_i\,\partial^\xi B,\qquad
 \partial^\zeta B\,\partial^\xi V_i
 \end{array}
\]
Here
\[
 |\zeta|+|\xi|=N+1,
 \qquad 2\le|\zeta|,|\xi|\le N-1.
\]
The linear part $\beta y$ of $W$ contributes no mixed
products, since all its derivatives of order at least two
vanish. The momentum remainder is identified with the
radial amplitude of its Cartesian vector expression;
this identification preserves its $L^2$ norm.

For products involving only components of $U$, 
Lemma~\ref{le:mixed-core} and the fixed low-order bounds give
\[
 \|\partial^\zeta U_a\,\partial^\xi U_b\|_{L^2(B_{R_0})}
 \le C_{N,R_0}\|U\|_{H^{N-1}(B_{2R_0})}.
\]
For the pressure coefficient $\mathcal F(X)=eZ$, the
positive core bound \eqref{le:core-floor} and smooth
composition give
\[
 \|\mathcal F(X)\|_{W^{2,\infty}(B_{2R_0})}\le C_{R_0},
 \qquad
 \|\mathcal F(X)\|_{H^{N-1}(B_{2R_0})}
 \le C_{N,R_0}
       \bigl(1+\|X\|_{H^{N-1}(B_{2R_0})}\bigr).
\]
Consequently, applying Lemma~\ref{le:mixed-core} to
$\mathcal F(X)$ and $Z$ yields
\[
 \|\partial^\zeta\mathcal F(X)\,
               \partial^\xi Z\|_{L^2(B_{R_0})}
 \le C_{N,R_0}
       \bigl(1+\|U\|_{H^{N-1}(B_{2R_0})}\bigr).
\]
There are only finitely many such terms for fixed $N$.
Thus
\[
 \|\mathcal R_N^{\mathrm{mix}}\|_{L^2(B_{R_0})}
 \le C_{N,R_0}
       \bigl(1+\|U\|_{H^{N-1}(B_{2R_0})}\bigr).
\]

\medskip
\noindent\textit{The chain-rule remainder.}
In the pressure term, the endpoint
$\alpha D_N\mathcal F(X)\nabla Z$ is decomposed using
\[
 D_N\mathcal F(X)
 =\mathcal F_X[D_NX]+C_{\mathcal F,N}.
\]
The first term is already included in $K_0F_N$.
Moving the remaining term to the right-hand side gives
\[
 \mathcal R_N^{\mathrm{chain}}
 =-\alpha C_{\mathcal F,N}
             \begin{pmatrix}Z'\\0\\0\end{pmatrix}.
\]
Hence \eqref{le:chain-core-bound} and the bound on $Z'$
imply
\begin{align*}
 \|\mathcal R_N^{\mathrm{chain}}\|_{L^2(B_{R_0})}
 &\le \alpha\|Z'\|_{L^\infty(B_{R_0})}
               \|C_{\mathcal F,N}\|_{L^2(B_{R_0})}\\
 &\le C_{N,R_0}
       \bigl(1+\|X\|_{H^{N-1}(B_{2R_0})}\bigr).
\end{align*}

\medskip
\noindent\textit{The radial geometric remainders.}
To display these terms explicitly, write
\[
 \Delta^{k_N-1}V=v_{N-2}n,\qquad
 z_{N-2}=\Delta^{k_N-1}Z,\qquad
 B_{N-2}=\Delta^{k_N-1}B.
\]
The radial contraction identities
\eqref{le:contractions}, after their principal terms have
been included in $NL_1F_N$, give
\begin{equation}\label{le:geometric-rem}
 \begin{aligned}
 \mathcal R_N^{\mathrm{geom}}
 ={}&
 2N\frac{w'-w/R}{R}
       \begin{pmatrix}
        v_{N-2}'\\z_{N-2}'\\B_{N-2}'
       \end{pmatrix}
 -2N\frac{w'-w/R}{R^2}
       \begin{pmatrix}
        v_{N-2}\\0\\0
       \end{pmatrix}\\
 &+2N\alpha\frac{\mathcal F'}R
       \begin{pmatrix}
        z_{N-2}'\\0\\0
       \end{pmatrix}.
 \end{aligned}
\end{equation}
The first two terms come from the transport commutator;
the last comes from the pressure commutator.
For the divergence couplings, radiality gives the exact
identities
\[
 \nabla Z\cdot\nabla\Div(\Delta^{k_N-1}V)=Z'v_N,
 \qquad
 \nabla B\cdot\nabla\Div(\Delta^{k_N-1}V)=B'v_N.
\]
These contributions are already included in $NL_1F_N$.

The coefficients in \eqref{le:geometric-rem} are bounded
at the origin. Indeed, $v(0)=v''(0)=0$ and
\[
 w'-\frac wR
 =v'-\frac vR
 =\frac1R\int_0^R t\,v''(t)\dd t,
 \qquad
 |v''(t)|\le t\|v'''\|_\infty.
\]
Also, $\mathcal F(X)$ is a smooth radial scalar, so
$\mathcal F'(0)=0$. Therefore, on $B_{R_0}$,
\begin{equation}\label{le:geometric-coefficients}
 \begin{gathered}
 \left\|\frac{w'-w/R}{R}\right\|_\infty
       \le\frac{R_0}{3}\|v'''\|_\infty,\qquad
 \left\|\frac{w'-w/R}{R^2}\right\|_\infty
       \le\frac13\|v'''\|_\infty,\\
 \left\|\frac{\mathcal F'}R\right\|_\infty
       \le\|\mathcal F''\|_\infty\le C_{R_0}.
 \end{gathered}
\end{equation}
The radial derivative norms on the right may be taken over
$0\le R\le2R_0$. The last bound follows from
\[
 |\mathcal F''|
 \le C_{R_0}\bigl(|X''|+|X'|^2\bigr)
\]
and the fixed low-order assumptions.

We can now estimate each geometric term. Since
$\Delta^{k_N-1}$ has order $N-2$, a further radial
derivative uses at most $N-1$ Cartesian derivatives.
Thus
\begin{align*}
 \left\|
 \frac{w'-w/R}{R}
 \begin{pmatrix}
  v_{N-2}'\\z_{N-2}'\\B_{N-2}'
 \end{pmatrix}
 \right\|_{L^2(B_{R_0})}
 &\le C_{N,R_0}\|U\|_{H^{N-1}(B_{2R_0})},\\
 \left\|
 \frac{w'-w/R}{R^2}v_{N-2}
 \right\|_{L^2(B_{R_0})}
 &\le C_{N,R_0}\|V\|_{H^{N-2}(B_{2R_0})},\\
 \left\|
 \frac{\mathcal F'}R z_{N-2}'
 \right\|_{L^2(B_{R_0})}
 &\le C_{N,R_0}\|Z\|_{H^{N-1}(B_{2R_0})}.
\end{align*}
For the vector component, the derivative estimate uses
$|v_{N-2}'|\le|\nabla(\Delta^{k_N-1}V)|$.
It follows that
\[
 \|\mathcal R_N^{\mathrm{geom}}\|_{L^2(B_{R_0})}
 \le C_{N,R_0}\|U\|_{H^{N-1}(B_{2R_0})}.
\]

Combining the three remainder estimates gives
\begin{equation}\label{le:core-rem}
 \|\mathcal R_N\|_{L^2(B_{R_0})}
 \le C_{N,R_0}
       \left(1+\|U\|_{H^{N-1}(B_{2R_0})}\right).
\end{equation}
The factors depending on $N$ in the product expansion
and the geometric corrections are included in
$C_{N,R_0}$. They do not enter the order-independent
coefficient bound $C_0$ of Lemma~\ref{le:Czero}.

Interpolation on nested balls and \eqref{le:core-HN} give
\begin{equation}\label{le:core-interpolate}
 \|U\|_{H^{N-1}(B_{2R_0})}
 \le C_{N,R_0}
       \left(1+E_{N,K}^{(N-1)/(2N)}\right).
\end{equation}
On the fixed ball $B_{R_0}$, the matrix $W_K\Pi S$ is
bounded above uniformly in $K$ and the plateau.
Cauchy--Schwarz and \eqref{le:core-rem} therefore yield
\begin{equation}\label{le:core-pairing}
 \left|\int_{B_{R_0}}W_K\Pi
       F_N^{\mathsf T}S\mathcal R_N\dd y\right|
 \le C_{N,R_0}
       \left(1+E_{N,K}^{\,1-1/(2N)}\right).
\end{equation}
The exponent $1-1/(2N)<1$ permits absorption by Young's
inequality after $N$ and $R_0$ have been fixed.
\subsection{The exterior remainder}

We estimate the full commutators on exterior dyadic shells.
Their coefficients provide a spatial decay factor, which
will make the exterior energy contribution small when
$R_0$ is large.

First separate the linear dilation:
\begin{equation}\label{le:dilation}
 [D_N,\beta y\cdot\nabla]=N\beta D_N.
\end{equation}
Indeed, $D_N$ is a homogeneous constant-coefficient
operator of order $N$, and
$[\partial^\zeta,y\cdot\nabla]=|\zeta|\partial^\zeta$.
The remaining nonlinear commutators are
\begin{align}\label{le:full-comm}
 \mathcal C_V
 &=[D_N,V\cdot\nabla]V
       +\alpha[D_N,\mathcal F]\nabla Z,\notag\\
 \mathcal C_Z
 &=[D_N,V\cdot\nabla]Z
       +\alpha[D_N,Z]\Div V,\\
 \mathcal C_B
 &=[D_N,V\cdot\nabla]B
       +\alpha[D_N,B]\Div V.\notag
\end{align}
Here $[D_N,a]f=D_N(af)-aD_Nf$ for a scalar
coefficient $a$.

The vector $\mathcal C_V$ is radial. Write
$\mathcal C_V=c_{V,N}n$ and define
\[
 \mathcal C_N
 =\begin{pmatrix}c_{V,N}\\ \mathcal C_Z\\ \mathcal C_B\end{pmatrix}.
\]
Keeping the full nonlinear commutators on the right,
the differentiated equations become
\[
 \partial_sF_N+A_R\partial_RF_N+G_RF_N
       +(N\beta+\la)F_N
 =-\mathcal C_N+\eps\mathcal N_N..
\]
Comparison with \eqref{le:DN-system} therefore gives
\begin{equation}\label{le:exact-exterior-rem}
 \mathcal R_N
 =-\mathcal C_N+
       \bigl(N(L_1-\beta I)+K_0\bigr)F_N.
\end{equation}

Fix an exterior shell of radius $L$ and write $A=A_L$.
All right-hand norms in the local estimates below are
taken on the fixed enlarged shell, with the same
convention as in the definitions of $X_L$ and $V_L$.
Recall
\[
 g_X=\|\nabla X\|_\infty+\frac AL,
 \qquad
 g_V=\|\nabla V\|_\infty+\frac{\|V\|_\infty}{L}.
\]
The localized commutator estimate, applied with
$G=\partial_jf$, gives
\begin{align}\label{le:exterior-local-comm}
 \|[D_N,a]\partial_jf\|_{L^2(\Omega_L^0)}
 &\le C_NL^{-N}\Big[
 (L\|\nabla a\|_\infty+\|a\|_\infty)
                  \|\partial_jf\|_{N-1,L}
 +\|a\|_{N,L}\|\partial_jf\|_\infty\Big]\notag\\
 &\le C_NL^{-N}\Big[
 (\|\nabla a\|_\infty+L^{-1}\|a\|_\infty)
                  \|f\|_{N,L}
 +\|a\|_{N,L}\|\nabla f\|_\infty\Big].
\end{align}
In the second step we used
\[
 \|\partial_jf\|_{N-1,L}\le L^{-1}\|f\|_{N,L}.
\]
We apply this estimate to the three types of commutators
in \eqref{le:full-comm}.

\medskip
\noindent\textit{Transport commutators.}
Expanding the transport operator componentwise gives
\[
 [D_N,V\cdot\nabla]V
 =\sum_{j=1}^3[D_N,V_j]\partial_jV,
 \qquad
 [D_N,V\cdot\nabla]X
 =\sum_{j=1}^3[D_N,V_j]\partial_jX.
\]
For the velocity equation, \eqref{le:exterior-local-comm}
yields
\begin{align*}
 \|[D_N,V\cdot\nabla]V\|_{L^2(\Omega_L^0)}
 &\le C_NL^{-N}\Big[
 g_V\|V\|_{N,L}
 +\|V\|_{N,L}\|\nabla V\|_\infty\Big]\\
 &\le C_NL^{-N}g_V\|V\|_{N,L}.
\end{align*}
For the two scalar equations, the same calculation gives
\begin{align*}
 \|[D_N,V\cdot\nabla]X\|_{L^2(\Omega_L^0)}
 &\le C_NL^{-N}\Big[
 g_V\|X\|_{N,L}
 +\|V\|_{N,L}\|\nabla X\|_\infty\Big]\\
 &\le C_NL^{-N}\Big[
 g_V\|X\|_{N,L}+g_X\|V\|_{N,L}\Big].
\end{align*}

\medskip
\noindent\textit{The pressure commutator.}
Since $\mathcal F(X)=eZ$ has degree one and $|b|\le b_*$,
\[
 \|\mathcal F(X)\|_\infty\le CA,\qquad
 \|\nabla\mathcal F(X)\|_\infty
       \le C\|\nabla X\|_\infty,\qquad
 \|\mathcal F(X)\|_{N,L}\le C_N\|X\|_{N,L}.
\]
Thus
\[
 \|\nabla\mathcal F(X)\|_\infty
       +L^{-1}\|\mathcal F(X)\|_\infty\le Cg_X.
\]
Applying \eqref{le:exterior-local-comm} to each component
of $\nabla Z$, we obtain
\begin{align*}
 \|[D_N,\mathcal F]\nabla Z\|_{L^2(\Omega_L^0)}
 &\le C_NL^{-N}\Big[
 g_X\|Z\|_{N,L}
 +\|X\|_{N,L}\|\nabla Z\|_\infty\Big]\\
 &\le C_NL^{-N}g_X\|X\|_{N,L}.
\end{align*}

\medskip
\noindent\textit{The divergence-coupling commutators.}
Here
\[
 [D_N,Z]\Div V
 =\sum_{j=1}^3[D_N,Z]\partial_jV_j,
 \qquad
 [D_N,B]\Div V
 =\sum_{j=1}^3[D_N,B]\partial_jV_j.
\]
Since $Z\asymp A$ and $|B|\le b_*Z$, the low-order
coefficient factors for both $Z$ and $B$ are bounded by
$Cg_X$. Therefore,
\begin{align*}
 &\|[D_N,Z]\Div V\|_{L^2(\Omega_L^0)}
  +\|[D_N,B]\Div V\|_{L^2(\Omega_L^0)}\\
 &\qquad\le C_NL^{-N}\Big[
 g_X\|V\|_{N,L}
 +\|X\|_{N,L}\|\nabla V\|_\infty\Big]\\
 &\qquad\le C_NL^{-N}\Big[
 g_X\|V\|_{N,L}+g_V\|X\|_{N,L}\Big].
\end{align*}

Combining the transport, pressure, and divergence-coupling
estimates gives
\begin{equation}\label{le:full-comm-bound}
 \|\mathcal C_N\|_{L^2(\Omega_L^0)}
 \le C_NL^{-N}(g_X+g_V)
              \bigl(\|X\|_{N,L}+\|V\|_{N,L}\bigr).
\end{equation}

It remains to estimate the matrix term in
\eqref{le:exact-exterior-rem}. On an exterior shell,
\[
 w'-\beta=v',\qquad
 \mathcal F'
 =e\left(1-\frac{2b}{d}\right)Z'
       +\frac{2e}{d}B',
 \qquad
 |\Div V|\le |v'|+\frac{2|v|}{R}.
\]
Because $R\asymp L$ and $b$ is bounded, these identities
and the explicit formulas for $L_1$ and $K_0$ imply
\[
 \|L_1-\beta I\|+\|K_0\|\le C(g_X+g_V).
\]
Also, the scaled shell norm gives
\[
 \|F_N\|_{L^2(\Omega_L^0)}
 \le C_NL^{-N}
              \bigl(\|X\|_{N,L}+\|V\|_{N,L}\bigr).
\]
Consequently,
\[
 \|\mathcal R_N\|_{L^2(\Omega_L^0)}
 \le C_NL^{-N}(g_X+g_V)
              \bigl(\|X\|_{N,L}+\|V\|_{N,L}\bigr).
\]

We next estimate the energy pairing on this shell.
Using shell comparison and Cauchy--Schwarz,
\begin{align}\label{le:exterior-shell}
 &\int_{\Omega_L^0}W_K\Pi
       \left|F_N^{\mathsf T}S\mathcal R_N\right|\dd y
 \notag\\
 &\quad\le
 C W_K(L)A^m
       \|F_N\|_{L^2(\Omega_L^0)}
       \|\mathcal R_N\|_{L^2(\Omega_L^0)}
 \notag\\
 &\quad\le
 C_NW_K(L)A^mL^{-2N}(g_X+g_V)
       \bigl(\|X\|_{N,L}+\|V\|_{N,L}\bigr)^2
 \notag\\
 &\quad\le C_N(g_X+g_V)(X_L^2+V_L^2).
\end{align}
The last step uses
\[
 X_L^2+V_L^2
 =W_K(L)A^mL^{-2N}
       \bigl(\|X\|_{N,L}^2+\|V\|_{N,L}^2\bigr).
\]

Finally, the low-order assumptions give
\[
 g_X+g_V
 \le C\left(L^{-p}+\frac AL+\frac1L\right)
 \le CL^{-p},
\]
because $A\le2$, $L\ge1$, and $p<1$.
Every shell meeting $\{|y|\ge R_0\}$ has $L\ge cR_0$
for a fixed geometric constant $c>0$. Summing the
absolute-value estimate \eqref{le:exterior-shell}
over these shells and using \eqref{le:hierarchy}, we obtain
\begin{align}\label{le:exterior-pairing}
 &\left|\int_{|y|\ge R_0}W_K\Pi
             F_N^{\mathsf T}S\mathcal R_N\dd y\right|
 \notag\\
 &\quad\le
 \sum_{L\ge cR_0}
 \int_{\Omega_L^0}W_K\Pi
             |F_N^{\mathsf T}S\mathcal R_N|\dd y
 \notag\\
 &\quad\le
 C_N\sum_{L\ge cR_0}L^{-p}(X_L^2+V_L^2)
 \notag\\
 &\quad\le
 C_NR_0^{-p}\sum_L(X_L^2+V_L^2)
 \le C_NR_0^{-p}(E_{N,K}+1).
\end{align}
Shells crossing $R=R_0$ are estimated on the whole shell.
The spatial split is made after differentiation, at the
level of the energy integral, so it introduces no
derivatives of a cutoff.

\subsection{The high-order energy bound}
Applying Lemma~\ref{le:coercive},
Proposition~\ref{le:source-proposition},
Lemma~\ref{le:Czero}, and the interior and exterior
remainder pairing estimates \eqref{le:core-pairing}
and \eqref{le:exterior-pairing} to the energy identity
\eqref{le:exact-energy}, the resulting inequality is
\begin{align}\label{le:raw-energy}
 \frac12E_{N,K}'+c_N\eps\mathfrak D_{N,K}
 \le{}&-(N\sigma-C_0)E_{N,K}
                 +C_NR_0^{-p}(E_{N,K}+1)\notag\\
 &+C_{N,R_0}\left(1+E_{N,K}^{1-1/(2N)}\right)
                 +C_N\eps(E_{N,K}+1).
\end{align}
All constants in this formula are independent of the time-dependent
plateau and the cap. The parameters are fixed in the following order.
First choose $N$ even and sufficiently large that
\begin{equation}\label{le:N-choice}
 \begin{gathered}
 N\ge6,\qquad 2N\eta>3,\qquad a_N:=N\sigma-C_0>0,\\
 N(1-\eta-p)>\frac{mq-3p}{2}.
 \end{gathered}
\end{equation}
The last condition is equivalent to $p_N>p$, with $p_N$ defined in
\eqref{le:pN}. Next fix $R_0$ so large that
$C_NR_0^{-p}\le a_N/8$. Then require
\begin{equation}\label{le:eps-choice}
 \eps(s)\le\eps_0,\qquad C_N\eps_0\le a_N/8.
\end{equation}
For $x\ge0$ and $0<\theta=1-1/(2N)<1$, Young's inequality gives
\begin{equation}\label{le:sublinear-absorption}
 C_{N,R_0}x^\theta\le\frac{a_N}{4}x+C_{N,R_0,a_N}.
\end{equation}
Thus \eqref{le:raw-energy} implies, with fixed positive constants,
\begin{equation}\label{le:capped-closed}
 E_{N,K}'+\nu_NE_{N,K}
                 +c_N\eps\mathfrak D_{N,K}\le C_N^*.
\end{equation}
The constant $C_N^*$ depends on $N$ and the already fixed radius $R_0$.

\begin{proposition}[High-order bound]\label{le:closed-prop}
Suppose that the smooth solution belongs, on each finite interval, to
the weighted local-existence class used in the construction, and satisfies
\eqref{le:low} and the coercivity neighborhood. For the preceding choices
of parameters and every $s\ge s_0$ in that interval,
\begin{align}\label{le:uncapped-integrated}
 E_N(s)&+c_N\int_{s_0}^s \exp\{-\nu_N(s-\tau)\}
                     \eps(\tau)\mathfrak D_N(\tau)\dd\tau\notag\\
 &\le \exp\{-\nu_N(s-s_0)\}E_N(s_0)
           +\frac{C_N^*}{\nu_N}\left(1-\exp\{-\nu_N(s-s_0)\}\right),
\end{align}
where $E_N$ and $\mathfrak D_N$ are obtained by replacing $W_K$
with $\phi^N$ in \eqref{le:energy}.
\end{proposition}
\begin{proof}
Multiply \eqref{le:capped-closed} by $\exp\{\nu_Ns\}$ and integrate in
time. The functions $W_K$ increase pointwise to $\phi^N$ as
$K\to\infty$. The energy and dissipation integrands are nonnegative,
so monotone convergence applies to each time slice and to the
space-time integral. The right side converges because
$E_{N,K}(s_0)\uparrow E_N(s_0)<\infty$. This proves
\eqref{le:uncapped-integrated}.
\end{proof}

Proposition~\ref{ll:moments} places the positive-state local solution
in the required weighted class on each finite interval. The estimate
\eqref{le:uncapped-integrated} then gives the uniform bound
\begin{equation}\label{le:Ebar}
 E_N(s)\le\overline E,\qquad
 \overline E>\max\{E_N(s_0),C_N^*/\nu_N\},
\end{equation}
with strict improvement if the bootstrap ceiling is chosen larger than
the right side by a fixed factor.

\subsection{Pointwise derivative bounds}
Set $\bar U=(\bar V,\bar Z,0)$ and $f=U-\bar U$. Assume
\begin{equation}\label{le:GN-hyp}
 \|f\|_\infty\le a\le1,\qquad E_N\le\overline E.
\end{equation}
The low-order part of the construction provides the amplitude bound
in \eqref{le:GN-hyp}. Interpolation with the high-order energy yields
derivative smallness and spatial decay.
On a shell of radius $L$, the lower bounds for $\Pi S$ and $\phi^N$
give
\begin{equation}\label{le:GN-high-shell}
 \|D_NU\|_{2,\Omega_L^3}
 \le C_N\sqrt{\overline E}\,L^{-N(1-\eta)+mq/2}.
\end{equation}
The profile decay in \eqref{eq:profile-bounds} implies
\begin{equation}\label{le:GN-profile}
 \|D_N\bar U\|_{2,\Omega_L^3}
 \le C_NL^{3/2-N-q}.
\end{equation}
Apply the local elliptic estimate to $f_L(z)=f(Lz)$ on fixed nested
unit annuli. Scaling the $L^2$ norm produces the factor $L^{-3/2}$:
\begin{align}\label{le:GN-HN}
 \|f_L\|_{H^N(\Omega^1)}
 &\le C_N\big(L^{N-3/2}\|D_Nf\|_{2,\Omega_L^2}+a\big)\notag\\
 &\le C_N\left(\sqrt{\overline E}\,L^{s_N}+L^{-q}+a\right),
 \qquad s_N=N\eta-\frac32+\frac{mq}2.
\end{align}
The choice $2N\eta>3$ gives $s_N>0$. Hence the last line is bounded by
$C_N\sqrt{\overline E+1}\,L^{s_N}$.

We derive the interpolation inequality by a frequency split after
inserting a fixed cutoff on the unit annulus.
Let $g$ be the resulting compactly supported function. Its low and high
frequency pieces satisfy, for $j=1,2,3$ and $J\ge0$,
\begin{align}\label{le:frequency-split}
 \|\nabla^jP_{\le J}g\|_\infty
 &\le C_j2^{jJ}\|g\|_\infty,\notag\\
 \|\nabla^jP_{>J}g\|_\infty
 &\le C_N2^{-(N-j-3/2)J}\|g\|_{H^N}.
\end{align}
The first estimate is the $L^1$ kernel bound for the differentiated
low-frequency cutoff. For the second, each dyadic piece has
$L^\infty$ norm at most $C2^{3\ell/2}$ times its $L^2$ norm;
Cauchy--Schwarz and the convergent geometric series for
$\ell>J$ give the stated power. The condition $N>j+3/2$ is included
in \eqref{le:N-choice}.
Writing $H=\|g\|_{H^N}$, choose $J\ge0$ closest to the balance
$2^{(N-3/2)J}=H/a$ when $H\ge a$; otherwise take $J=0$.
This yields
\begin{equation}\label{le:GN-unit}
 \|\nabla^jg\|_\infty
 \le C_Na+C_Na^{1-j/(N-3/2)}H^{j/(N-3/2)}.
\end{equation}
The cutoff is fixed, so $\|g\|_\infty\le Ca$ and its $H^N$ norm
is bounded by the right side of \eqref{le:GN-HN}. Returning to scale
$L$ gives the pointwise estimate
\begin{equation}\label{le:GN-final}
 |\nabla^jf(y)|\le C_Na\br^{-j}
 +C_Na^{1-j/(N-3/2)}(\overline E+1)^{j/(2N-3)}\br^{-jp_N},
 \qquad j=1,2,3,
\end{equation}
where
\begin{equation}\label{le:pN}
 p_N=1-\frac{s_N}{N-3/2}
     =\frac{N(1-\eta)-mq/2}{N-3/2}.
\end{equation}
Since $p<1-\eta$, one has $p_N>p$ for all sufficiently large $N$.
With that choice fixed, select $a$ only after $\overline E$ is fixed.
The coefficients on the right side of \eqref{le:GN-final} can then
be made as small as required. Adding the fixed profile bounds recovers
\begin{equation}\label{le:GN-recovery}
 |\nabla U|\le M\br^{-p},\qquad
 |\nabla^2U|\le M\br^{-2p},\qquad
 \|U\|_{W^{3,\infty}}\le M,
\end{equation}
provided $M$ was initially chosen above the corresponding profile
norms. The same estimate for $j=1$, together with the independently
controlled entropy ratio $b$, recovers the coercivity neighborhood.

\begin{remark}[The full weight]\label{le:cap-caution}
The limit $K\to\infty$ must precede \eqref{le:GN-high-shell}.
Indeed, fix $K,d_s>0$ and $0\ne\psi\in C_c^\infty((-1,1))$.
For $f_L(R)=L^{-1}\psi(R-L)$,
\begin{equation}
 \begin{gathered}
 \sup_{L\ge2}\int W_K A_s^m|D_Nf_L|^2<\infty,\\
 L^{2p_N}\|\partial_R^2f_L\|_\infty
       =L^{2p_N-1}\|\psi''\|_\infty\longrightarrow\infty
 \quad(p_N>1/2).
 \end{gathered}
\end{equation}
Thus a fixed capped energy does not imply the spatial decay in
\eqref{le:GN-final}.
\end{remark}

\section{Pointwise estimates}\label{sec:pointwise}
\subsection{Bounds for the source terms}
Throughout this section put $t_s=s-s_0$ and
\begin{equation}\label{pw:plateau}
 d_s=d_0e^{-\la t_s},\qquad
 A_s(y)=\langle y\rangle^{-q}+d_s,
 \qquad 0<d_0\le1.
\end{equation}
Fix $p$ with $mq<2p<2$. On a positive-state solution interval assume
\begin{equation}\label{pw:low-hypotheses}
 \begin{gathered}
 c_TA_s\le Z\le C_TA_s,\qquad |b|\le b_*,\qquad |(V,Z,B)|\le M,\\
 |\nabla(V,Z,B)|\le M\langle y\rangle^{-p},\qquad
 |\nabla^2(V,Z,B)|\le M\langle y\rangle^{-2p}.
 \end{gathered}
\end{equation}
The constants in this section depend on the bounds in
\eqref{pw:low-hypotheses} and are uniform for $0<d_s\le1$.
These derivative bounds follow from the weighted interpolation estimate
\eqref{le:GN-final} under the bootstrap assumptions of
Section~\ref{sec:construction}.

The function $\Theta(Z,B)=C_\theta \exp\{2B/(dZ)\}Z^2$ is homogeneous of
degree two. On $|B/Z|\le b_*$,
\begin{equation}\label{pw:homogeneous-temperature}
 |\Theta_X|\le CZ,\qquad |\Theta_{XX}|\le C,
 \qquad |\Delta\Theta|
 \le C\{Z|\Delta X|+|\nabla X|^2\}
 \le C\langle y\rangle^{-2p}.
\end{equation}
The same bound holds for $|\Delta Z^2|$ and $Q(V)$.
Since $Z\ge c_T\langle y\rangle^{-q}$,
\begin{equation}\label{eq:source-bounded}
 Z^{-m}\{ |\Delta Z^2|+Q(V)+|\Delta\Theta|\}
       +|\cR^{-1}\LL V|\le C.
\end{equation}
For the last term use
$\cR^{-1}\lesssim Z^{-(m-2)}$ and
$(m-2)q< mq<2p$.
In particular,
\begin{equation}\label{pw:Q-bounded}
 |\mathcal Q|+|Z\mathcal Q|+
 |cZ(1+db)\mathcal Q|\le C.
\end{equation}
The bounds are uniform in $s$ under \eqref{pw:low-hypotheses}.
The parabolic coefficients are bounded on each finite interval on which
the density and temperature remain positive.

\subsection{The entropy estimate}
Let $Y=\exp\{-h/\gamma\}$. By \eqref{eq:reconstruction},
$\Theta=C_\theta Z^2/Y$. The last equation in
\eqref{eq:Zh-system} therefore gives
\begin{equation}\label{eq:Y}
 \Ds Y=-\eps c_\kappa YZ^{-m}\Delta(Z^2/Y)
        -\eps c_QYZ^{-m}Q(V),
 \quad c_\kappa=\frac\kappa{\gamma c_vC_R},\quad
 c_Q=\frac{\gamma-1}{\gamma C_P}.
\end{equation}
Expanding the Laplacian, we obtain
\begin{equation}\label{pw:Y-expansion}
 \begin{aligned}
 \Delta(Z^2/Y)
 &=Y^{-1}\Delta Z^2-Z^2Y^{-2}\Delta Y
       +2Z^2Y^{-3}|\nabla Y|^2\\
 &\hspace{8mm}-2Y^{-2}\nabla Z^2\cdot\nabla Y.
 \end{aligned}
\end{equation}
At a spatial extremum of $Y$, the gradient terms vanish and
\begin{equation}\label{eq:Y-extremum}
 \Ds Y=\eps c_\kappa Z^{2-m}Y^{-1}\Delta Y
       -\eps c_\kappa Z^{-m}\Delta Z^2-\eps c_QYZ^{-m}Q(V).
\end{equation}
The diffusion coefficient is positive. Define constants, independent of
$s$, by
\begin{equation}
 |c_\kappa Z^{-m}\Delta Z^2|\le C_1,
 \qquad 0\le c_Q Z^{-m}Q(V)\le C_2.
\end{equation}
Writing
\begin{equation}
 I(t_s)=\int_0^{t_s}\eps(s_0+z)\dd z
 =\frac{\eps_0}{\delta}(1-\exp\{-\delta t_s\}),\qquad
 \eps_0=\exp\{-\delta s_0\},
\end{equation}
consider the scalar barriers
\begin{align}\label{pw:Y-barriers}
 Y_+(t_s)&=\sup Y_0+C_1I(t_s),\notag\\
 Y_-(t_s)&=\exp\{-C_2I(t_s)\}\inf Y_0
 -C_1\int_0^{t_s}\eps(s_0+z)
              \exp\{-C_2(I(t_s)-I(z))\}\dd z.
\end{align}
They solve
\begin{equation}
 Y_+'=C_1\eps,
 \qquad Y_-'=-\eps(C_1+C_2Y_-).
\end{equation}
Choose $\|h_0\|_\infty+\eps_0/\delta$ small enough that
$1/2\le Y_-\le Y_+\le2$. At a first positive contact of
$Y-Y_+$ with zero, \eqref{eq:Y-extremum} gives
$\partial_s(Y-Y_+)\le0$. At a first negative contact of $Y-Y_-$,
$\Delta Y\ge0$ and the same equation gives
$\partial_s(Y-Y_-)\ge0$. Strict barriers followed by a limit yield
\begin{equation}\label{pw:Y-comparison}
 Y_-(t_s)\le Y(s,y)\le Y_+(t_s).
\end{equation}
At infinity, $Y\to1$ and $Y_-\le1\le Y_+$. Strict upper and lower
barriers therefore force any first contact into a bounded spatial set;
letting their strictness tend to zero proves the whole-space comparison.

Since $|e^{-z}-1|\le C|z|$ for small $z$,
\eqref{pw:Y-barriers} implies
\begin{equation}\label{eq:entropy-small}
 \|Y(s)-1\|_\infty+\|h(s)\|_\infty
 \le C\left(\|h_0\|_\infty+\frac{\eps_0}{\delta}\right).
\end{equation}
Estimate~\eqref{eq:entropy-small} gives uniform smallness of $h$.
The decay estimate below is for $B=cZh$; the factor $Z$ accounts for
the decreasing far-field value.

\subsection{The density lower bound}
Recall $D=Y^\alpha Z$ from \eqref{eq:masspower}. The entropy comparison
makes $D$ and $Z$ uniformly comparable. For a radial material
characteristic
\begin{equation}\label{pw:characteristic}
 \frac{\dd R}{\dd s}=w(s,R)=\beta R+v(s,R),
\end{equation}
the mass-power equation yields
\begin{align}\label{eq:mass-characteristic}
 \frac{\dd}{\dd s}\log(D(s,R(s))R(s)^q)
 &=-\la-\alpha\Div V+q(\beta+v/R)\notag\\
 &=-\alpha\Div V+qv/R.
\end{align}
Here we used $q\beta=\la$.
Choose a fixed radius $R_D$ so large that $|v|\le M$ implies
\begin{equation}\label{pw:outgoing-D}
 w\ge\beta R/2\qquad(R\ge R_D).
\end{equation}
For a characteristic segment remaining in that exterior,
\begin{equation}\label{pw:integrable-spatial-errors}
 \int_\sigma^s R(z)^{-p}\dd z\le\frac{2R_D^{-p}}{\beta p},
 \qquad
 \int_\sigma^s R(z)^{-1}\dd z\le\frac{2}{\beta R_D}.
\end{equation}
The low-order estimates give
\begin{equation}
 |{-\alpha\Div V+qv/R}|\le C(R^{-p}+R^{-1}).
\end{equation}
Integrating \eqref{eq:mass-characteristic} therefore proves
\begin{equation}\label{pw:D-ratio}
 C_D^{-1}\le
 \frac{D(s,R(s))R(s)^q}{D(\sigma,R(\sigma))R(\sigma)^q}
 \le C_D,
\end{equation}
where one may take
\begin{equation}
 C_D=\exp\left[C\left(\frac{2R_D^{-p}}{\beta p}
                           +\frac{2}{\beta R_D}\right)\right].
\end{equation}
Also,
\begin{equation}\label{pw:R-ratio}
 \log\frac{R(s)}{R(\sigma)}-\beta(s-\sigma)
 =\int_\sigma^s\frac{v(z,R(z))}{R(z)}\dd z,
\end{equation}
Since $|v|\le M$, \eqref{pw:R-ratio} and
\eqref{pw:integrable-spatial-errors} give
\[
 \left|\log\left(\frac{R(s)}{R(\sigma)e^{\beta(s-\sigma)}}\right)\right|
 \le M\int_\sigma^s\frac{\dd z}{R(z)}
 \le \frac{2M}{\beta R_D}.
\]
Exponentiating and multiplying by $R(\sigma)e^{\beta(s-\sigma)}$, we obtain
\[
 e^{-\frac{2M}{\beta R_D}}R(\sigma)e^{\beta(s-\sigma)}
 \le R(s)\le
 e^{\frac{2M}{\beta R_D}}R(\sigma)e^{\beta(s-\sigma)}.
\]
Thus $R(s)\asymp R(\sigma)e^{\beta(s-\sigma)}$, with constants
independent of $\sigma$ and $s$.

\begin{lemma}[Preservation of the positive plateau]\label{pw:mass-lemma}
Suppose the low-order velocity bounds hold and
\begin{equation}
 D(s_0,R)\asymp\langle R\rangle^{-q}+d_0.
\end{equation}
Suppose also that $D$ is bounded above and below by fixed positive
constants on $R\le R_D$ during the interval under consideration.
Then
\begin{equation}\label{eq:tail}
 Z(s,y)\asymp D(s,y)\asymp\langle y\rangle^{-q}
                         +d_0e^{-\la(s-s_0)}.
\end{equation}
The comparison constants depend on the core bounds and the fixed
low-order velocity bounds, but not on $d_0$ or $s-s_0$.
\end{lemma}
\begin{proof}
Write $R=|y|$ and $d_s=d_0e^{-\la(s-s_0)}$, where $0<d_0\le1$.
On the fixed ball $R\le R_D$, we have
\[
 \langle R_D\rangle^{-q}
 \le \langle R\rangle^{-q}+d_s\le 2.
\]
Since $D$ is bounded above and below by fixed positive constants on
this ball, it follows that
\[
 D(s,R)\asymp \langle R\rangle^{-q}+d_s
 \qquad (R\le R_D).
\]

Now fix $R>R_D$ and trace the material characteristic ending at
$(s,R)$ backward in time. Stop at the initial time $s_0$ or when
the characteristic first reaches $R_D$, and denote the stopping time
by $\sigma$. On $[\sigma,s]$ the characteristic stays in the exterior.
Hence \eqref{pw:D-ratio} and \eqref{pw:R-ratio} give
\[
 D(s,R)\asymp D(\sigma,R(\sigma))
                    \left(\frac{R(\sigma)}{R}\right)^q,
 \qquad
 \frac{R}{R(\sigma)}\asymp e^{\beta(s-\sigma)}.
\]
The comparison constants are uniform over all such characteristic
segments. We use these two estimates according to where the
characteristic starts.

\emph{If $\sigma=s_0$,} put $R_0=R(s_0)\ge R_D$. Since $R_D\ge1$,
the initial comparison gives $D(s_0,R_0)\asymp R_0^{-q}+d_0$.
Substituting this into the first characteristic estimate yields
\[
 \begin{aligned}
 D(s,R)
 &\asymp (R_0^{-q}+d_0)\left(\frac{R_0}{R}\right)^q\\
 &=R^{-q}+d_0\left(\frac{R_0}{R}\right)^q.
 \end{aligned}
\]
By the second characteristic estimate and $q\beta=\la$,
\[
 \left(\frac{R_0}{R}\right)^q
 \asymp e^{-q\beta(s-s_0)}=e^{-\la(s-s_0)}.
\]
Thus $D(s,R)\asymp R^{-q}+d_s$.

\emph{If $\sigma>s_0$,} then $R(\sigma)=R_D$. The core bounds give
$D(\sigma,R_D)\asymp1$. Since $R_D$ is fixed, the first characteristic
estimate gives
\[
 D(s,R)\asymp \left(\frac{R_D}{R}\right)^q\asymp R^{-q}.
\]
It remains to compare $d_s$ with $R^{-q}$ on this characteristic.
The upper bound $R\le C R_De^{\beta(s-\sigma)}$ gives
\[
 \begin{aligned}
 d_sR^q
 &\le C^qR_D^q\,d_0
       e^{-\la(s-s_0)}e^{q\beta(s-\sigma)}\\
 &=C^qR_D^q\,d_0e^{-\la(\sigma-s_0)}
 \le C^qR_D^q .
 \end{aligned}
\]
Consequently $d_s\le C'R^{-q}$, so
\[
 R^{-q}\le R^{-q}+d_s\le (1+C')R^{-q}.
\]
This proves $D(s,R)\asymp R^{-q}+d_s$ in the second case as well.

Since $R^{-q}\asymp\langle R\rangle^{-q}$ for $R\ge R_D$, the exterior
and core estimates together give
\[
 c\bigl(\langle y\rangle^{-q}+d_s\bigr)
 \le D(s,y)\le C\bigl(\langle y\rangle^{-q}+d_s\bigr).
\]
Finally, $Z=Y^{-\alpha}D$ and the entropy comparison bounds $Y$
above and below by fixed positive constants. The same two-sided
estimate therefore holds for $Z$, proving \eqref{eq:tail}.
\end{proof}

The core bounds in this lemma follow from small amplitude relative to
the fixed positive profile on $B_{R_D}$. This fixes the comparison
constants before the high-order norm and its derivative order are
chosen. The positive term $d_s$ is essential in the far-field comparison.

\subsection{Exterior decay of the entropy variable}

Fix $R_o>0$ so that both acoustic speeds $c_\pm=w\pm\alpha Z$
are positive at $R=R_o$. Since $\bar w(R)\ge\sigma_0R$ and
$w-\bar w=v-\bar v$, for sufficiently small perturbations we have
\[
 \frac{w(s,R)}{R}
 \ge \sigma_0-\frac{\|v(s)-\bar v\|_\infty}{R_o}
 \ge \frac{\sigma_0}{2},\qquad R\ge R_o.
\]
Thus the material characteristics move outward throughout this region.

Recall that
\begin{equation}\label{pw:B-exterior}
 B_s+wB_R+(\la+\alpha\Div V)B=\eps F_B,
 \qquad F_B=cZ(1+db)\mathcal Q,\qquad |F_B|\le C.
\end{equation}
By the decay of $\nabla V$, we can fix $R_1>R_o$ so that
$\la+\alpha\Div V\ge 3\la/4$ for $R\ge R_1$.
On $R_o\le R\le R_1$, however, this coefficient may change sign.
We therefore divide $B$ by a weight that increases across this annulus.

Let $M_1$ be a uniform bound for $|\alpha\Div V|$ on the annulus.
Choose a smooth nonnegative function $k_B$ equal to $2M_1/\sigma_0$
on $[R_o,R_1]$ and zero for $R\ge R_2$, where $R_2>R_1$ is fixed.
Set
\begin{equation}\label{pw:B-multiplier}
 g_B(R)=\exp\left(\int_{R_o}^R\frac{k_B(z)}{z}\dd z\right),
 \qquad \widehat B=\frac{B}{g_B}.
\end{equation}
Then $g_B(R_o)=1$ and $1\le g_B(R)\le g_B(R_2)$ for $R\ge R_o$.
Since $g_B'/g_B=k_B/R$, equation~\eqref{pw:B-exterior} gives
\[
 (\partial_s+w\partial_R)\widehat B
 +\left(\la+\alpha\Div V+\frac{w}{R}k_B\right)\widehat B
 =\frac{\eps F_B}{g_B}.
\]
On $[R_o,R_1]$ the added term $(w/R)k_B$ is at least $M_1$,
and beyond $R_1$ it is nonnegative. Hence
\[
 \la+\alpha\Div V+\frac{w}{R}k_B\ge\frac{\la}{2}
 \qquad (R\ge R_o).
\]

Write $t_s=s-s_0$ and suppose that
\begin{equation}\label{pw:zeta}
 |B(s,R_o)|\le K_{\rm in}e^{-\zeta t_s},
 \qquad 0<\zeta<\min\{\la/2,\delta\}.
\end{equation}
Trace the material characteristic through $(s,R)$ backward until
it reaches either $s=s_0$ or $R=R_o$. Denote this time by $\sigma$.
Along the characteristic,
\[
 \begin{aligned}
 |\widehat B(s,R)|
 &\le e^{-\frac{\la}{2}(s-\sigma)}
       |\widehat B(\sigma,R(\sigma))|\\
 &\quad+C\eps_0\int_\sigma^s
       e^{-\frac{\la}{2}(s-z)}e^{-\delta(z-s_0)}\dd z .
 \end{aligned}
\]
If $\sigma=s_0$, the first term is at most
$\|B_0\|_\infty e^{-\zeta t_s}$. If $R(\sigma)=R_o$, it is at most
\[
 K_{\rm in}e^{-\frac{\la}{2}(s-\sigma)}e^{-\zeta(\sigma-s_0)}
 \le K_{\rm in}e^{-\zeta t_s}.
\]
In either case,
\[
 \int_\sigma^s e^{-\frac{\la}{2}(s-z)}e^{-\delta(z-s_0)}\dd z
 \le e^{-\zeta t_s}\int_\sigma^s
       e^{-(\la/2-\zeta)(s-z)}\dd z
 \le \frac{e^{-\zeta t_s}}{\la/2-\zeta}.
\]
Multiplying by $g_B(R)$ and taking the supremum over $R\ge R_o$
gives
\begin{equation}\label{eq:B-decay}
 \|B(s)\|_{L^\infty(R\ge R_o)}
 \le C\bigl(\|B_0\|_\infty+K_{\rm in}+\eps_0\bigr)e^{-\zeta t_s}.
\end{equation}
The weight $g_B$ depends only on the profile and the fixed low-order
bounds, so it can be chosen before the perturbation amplitudes.

\subsection{Exterior acoustic estimates}
Write the radial velocity equation and the pressure equation as
\begin{align}\label{pw:radial-vz}
 v_s+wv_R+\la v+\alpha ZZ_R&=F_v,\notag\\
 Z_s+wZ_R+\la Z+\alpha Z(v_R+2v/R)&=F_z,
\end{align}
where
\begin{equation}\label{pw:forces-vz}
 F_v=\eps\cR^{-1}(\LL V)\cdot n-\alpha(e-1)ZZ_R,
 \qquad F_z=\eps\frac\alpha\gamma Z\mathcal Q.
\end{equation}
Because $|b|\le b_*$,
\begin{equation}
 |(e-1)Z|\le C|B|,
 \qquad |F_v|+|F_z|\le C\{\eps+|B|\langle R\rangle^{-p}\}.
\end{equation}
Set
\begin{equation}
 a_\pm=(v\pm Z)-(\bar v\pm\bar Z),\qquad
 c_\pm=w\pm\alpha Z,
 \qquad \bar c_\pm=\bar w\pm\alpha\bar Z.
\end{equation}
Adding and subtracting \eqref{pw:radial-vz}, and then subtracting the
profile equations gives
\begin{equation}\label{eq:acoustic-transport}
 (\partial_s+c_\pm\partial_R)a_\pm+\la a_\pm
 =-(c_\pm-\bar c_\pm)(\bar v\pm\bar Z)'
  \mp\frac{2\alpha}{R}(Zv-\bar Z\bar v)+F_v\pm F_z.
\end{equation}
The differences on the right are linear in $(a_+,a_-)$ with bounded
coefficients, because
\begin{equation}
 \widetilde v=(a_++a_-)/2,\quad
 \widetilde Z=(a_+-a_-)/2,\quad
 Zv-\bar Z\bar v=Z\widetilde v+\bar v\widetilde Z.
\end{equation}
Writing $a_1=a_+$, $a_{-1}=a_-$, and similarly for $c_i$, we obtain
\begin{equation}\label{pw:coupled-transport}
 (\partial_s+c_i\partial_R)a_i+\la a_i
       =\sum_{j\in\{-1,1\}}M_{ij}a_j+F_v+iF_z,
 \qquad i\in\{-1,1\},
\end{equation}
where the coefficients satisfy
\begin{equation}\label{pw:matrix-explicit}
 M_{ij}
 =-\frac{1+i\alpha j}{2}(\bar v+i\bar Z)'
   -\frac{i\alpha}{R}(Z+j\bar v),
 \qquad i,j\in\{-1,1\}.
\end{equation}
Consequently,
\begin{equation}\label{pw:row-bound}
 \sum_j|M_{ij}|\le C\left(
 |(\bar v,\bar Z)'|+\frac{|Z|+|\bar v|}{R}\right)\longrightarrow0
 \quad(R\to\infty)
\end{equation}
uniformly in time. Here $Z\le C(\langle R\rangle^{-q}+d_s)$ and
$d_s\le1$ suffice for the limit.

Choose a common bounded positive function
$g_A(R)=\exp(\int_{R_o}^R k_A(z)\dd z/z)$, where $k_A$ is smooth
and nonnegative on $[R_o,\infty)$, and vanishes for large $R$, so that
\begin{equation}\label{pw:acoustic-damping}
 \la+c_i\frac{g_A'}{g_A}-\sum_j|M_{ij}|\ge\la/2
 \qquad(i\in\{-1,1\}).
\end{equation}
This is possible by the positive lower bound for $c_i/R$ on the fixed
annulus and by \eqref{pw:row-bound} in the far exterior.
With $\widehat a_i=a_i/g_A$, the same matrix coefficients appear in the
coupling. If $|\widehat a_i|=\max_j|\widehat a_j|$, then
\begin{equation}\label{pw:contact-inequality}
 (\partial_s+c_i\partial_R)|\widehat a_i|
       +\frac\la2|\widehat a_i|
 \le \frac{|F_v|+|F_z|}{g_A}.
\end{equation}
The inequality is understood in the upper Dini sense at zeros.

Let
\begin{equation}
 A_0=\|(V_0-\bar V,Z_0-\bar Z,B_0)\|_\infty.
\end{equation}
Assume the full inner-boundary estimate
\begin{equation}
 |(\widetilde v,\widetilde Z,B)(s,R_o)|\le K_{\rm in}e^{-\zeta t_s}.
\end{equation}
A barrier $Ke^{-\zeta t_s}$ with $K$ a sufficiently large fixed
multiple of $A_0+K_{\rm in}+\eps_0$ dominates the initial values,
the inner-boundary values, and the forcing, since
\begin{equation}
 |F_v|+|F_z|
 \le C\eps_0e^{-\delta t_s}
     +C(A_0+K_{\rm in}+\eps_0)e^{-\zeta t_s},
 \qquad \la/2-\zeta>0.
\end{equation}
Thus
\begin{equation}\label{eq:exterior}
 \|(V-\bar V,Z-\bar Z,B)(s)\|_{L^\infty(R\ge R_o)}
 \le C(A_0+K_{\rm in}+\eps_0)e^{-\zeta t_s}.
\end{equation}
In this comparison the term $-\alpha(e-1)ZZ_R$ is included in $F_v$,
so the transport speeds are $c_\pm=w\pm\alpha Z$. The characteristic
speeds of the full nonisentropic system are $w\pm\alpha\sqrt e Z$.

With $A_s(y)=\langle y\rangle^{-q}+d_s$, estimates
\eqref{eq:entropy-small}, \eqref{eq:tail} and \eqref{eq:exterior} give
\begin{equation}\label{pw:three-conclusions}
 \begin{gathered}
 \|h(s)\|_\infty\lesssim \|h_0\|_\infty+\eps_0/\delta,\\
 m_Z A_s(y)\le Z(s,y)\le M_Z A_s(y),\\
 e^{\zeta t_s}\|(\widetilde V,\widetilde Z,B)(s)\|_{L^\infty(R\ge R_o)}
 \lesssim A_0+K_{\rm in}+\eps_0 .
 \end{gathered}
\end{equation}
The constants $m_Z,M_Z>0$ are independent of $s$, of $d_0$, and of
the constants $c_T,C_T$ in \eqref{pw:low-hypotheses}. Indeed, on
$B_{R_D}$ the bounds on $Z$ follow from its closeness to the fixed
positive profile $\bar Z$. In the exterior, Lemma~\ref{pw:mass-lemma}
uses these bounds, the initial comparison, and the fixed bounds on
$Y$ and the velocity. We may therefore choose $c_T\le m_Z/2$ and
$C_T\ge 2M_Z$ in Section~\ref{sec:construction}, so that the second
estimate improves both assumed bounds on $Z$.

In particular, on any fixed ball $B_R$ we have
$Z(s,y)\ge m_Z\langle R\rangle^{-q}>0$ uniformly in $s$.
Together with the local Sobolev bounds on $Z$, this allows us to
pass between estimates for $B$ and $h$ using $B=cZh$ and $h=B/(cZ)$.

\section{Linear analysis in the core}
\label{ls:section}\label{sec:selection}

We fix a profile satisfying \eqref{eq:profile-bounds} and write
$t=s-s_0$ for elapsed similarity time throughout this section.
Constants may depend on the profile and the Sobolev order, but are
independent of $s_0$, the far-field cutoff radius, and the initial
finite-dimensional parameter.

\subsection{Linearization}
\label{ls:linearization-subsection}

Write
\begin{equation}\label{ls:perturbations}
 V=\bar V+v,\qquad Z=\bar Z+z,\qquad
 \mathfrak q=(v,z,h),\qquad \mathfrak a=(v,z),\qquad
 \bar W=\beta y+\bar V.
\end{equation}
Here $v$ is a vector perturbation, whereas $\bar v$ denotes the radial
coefficient of $\bar V=\bar v(R)n$. The acoustic linearization is
\begin{equation}\label{ls:Lac}
 L_{\ac}\binom vz=
 \binom{
 -\bar W\cdot\nabla v-\la v-v\cdot\nabla\bar V
       -\alpha\bar Z\nabla z-\alpha z\nabla\bar Z}
 {-\bar W\cdot\nabla z-\la z-v\cdot\nabla\bar Z
       -\alpha\bar Z\Div v-\alpha z\Div\bar V}.
\end{equation}
The coupling from entropy into the acoustic equations is the multiplication
operator
\begin{equation}\label{ls:Cuntruncated}
 C_0h=\binom{-(\alpha/\gamma)\bar Z\nabla\bar Z\,h}{0}.
\end{equation}
Thus the complete first-order background operator is triangular:
\begin{equation}\label{ls:untruncated-block}
 \mathbb L_0\binom{\mathfrak a}h
 =\begin{pmatrix}L_{\ac}&C_0\\0&-\bar W\cdot\nabla\end{pmatrix}
   \binom{\mathfrak a}h.
\end{equation}
Set $e=e^{h/\gamma}$. Subtracting the profile equations from
\eqref{eq:Zh-system} gives
\begin{equation}\label{ls:exact-perturbation}
 \partial_s\mathfrak q=\mathbb L_0\mathfrak q+\mathfrak R(\mathfrak q)
                                      +\eps\mathfrak F(\mathfrak q),
\end{equation}
where
\begin{align}\label{ls:nonlinear-remainder}
 \mathfrak R_v={}&-v\cdot\nabla v-\alpha z\nabla z
 -\alpha(e-1)(\bar Z\nabla z+z\nabla\bar Z+z\nabla z)\notag\\
 &-\alpha(e-1-h/\gamma)\bar Z\nabla\bar Z,\\
 \mathfrak R_z={}&-v\cdot\nabla z-\alpha z\Div v,\qquad
 \mathfrak R_h=-v\cdot\nabla h,\notag
\end{align}
and
\begin{equation}\label{ls:dissipative-forcing}
 \mathfrak F=
 \left(\cR^{-1}\LL V,\frac\alpha\gamma Z\mathcal Q,\mathcal Q\right),
 \qquad
 \mathcal Q=\frac{\gamma-1}{C_PZ^m}
                  (\kappa\Delta\Theta+Q(V)).
\end{equation}
The background viscous and thermal residuals are included in
$\mathfrak F(0)$. Moreover,
\begin{equation}\label{ls:exponential-remainder}
 e^{h/\gamma}-1-h/\gamma
 =\frac{h^2}{\gamma^2}\int_0^1(1-\tau)e^{\tau h/\gamma}\dd\tau.
\end{equation}
Thus the remainder has neither a constant nor a linear term in the
perturbation. More precisely, for any fixed smooth
$\mathfrak q=(v,z,h)$,
\[
 \mathfrak R(0)=0,\qquad
 D\mathfrak R(0)[\mathfrak q]
 =\left.\frac{\mathrm d}{\mathrm d\tau}
        \mathfrak R(\tau\mathfrak q)\right|_{\tau=0}=0.
\]
Here $D$ denotes differentiation with respect to the perturbation.
Indeed, replacing $(v,z,h)$ by $(\tau v,\tau z,\tau h)$ multiplies
both $v$ and $\nabla h$ by $\tau$, so that
$\mathfrak R_h(\tau\mathfrak q)=-\tau^2 v\cdot\nabla h$.
The other terms in \eqref{ls:nonlinear-remainder} are likewise
$O(\tau^2)$, since $e^{\tau h/\gamma}-1=O(\tau)$ and, by
\eqref{ls:exponential-remainder},
$e^{\tau h/\gamma}-1-\tau h/\gamma=O(\tau^2)$.
Each term contains at most one spatial derivative.

\subsection{Localization and function spaces}
\label{ls:spaces-subsection}

Choose radii
\begin{equation}\label{ls:radii}
 R_o<R_1<R_2<R_3<R_4<R_5
\end{equation}
so that the background speeds are strictly outgoing on $R=R_1$.
Choose radial functions $0\le\chi_1,\chi_2\le1$ satisfying
\begin{equation}\label{ls:cutoffs}
 \begin{aligned}
 &\chi_1=1\quad(R\le R_1),\qquad
   \chi_1=0\quad(R\ge R_2),\\
 &\chi_2=1\quad(R\le R_3),\qquad
   \chi_2>0\quad(R<R_4),\qquad
   \chi_2=0\quad(R\ge R_4).
 \end{aligned}
\end{equation}
The cutoff $\chi_2$ is smooth, hence flat at $R_4$. In particular,
\begin{equation}\label{ls:separated-cutoffs}
 \chi_2=1\text{ on }\supp\chi_1,\qquad
 \supp\nabla\chi_2\subset\{\chi_1=0\}.
\end{equation}
Fix a sufficiently large even integer $k\ge6$ and set
\begin{equation}\label{ls:Hilbert-spaces}
 \begin{aligned}
 H_{\ac}&=H^k_{0,\mathrm{rad}}
        (B_{R_5};\R^3\times\R),\\
 H_h&=H^k_{0,\mathrm{rad}}(B_{R_5};\R),\qquad
 H=H_{\ac}\times H_h.
 \end{aligned}
\end{equation}
Here radial vector fields are rotation equivariant and radial scalars
are rotation invariant. All norms are the usual three-dimensional
Sobolev norms, restricted to these closed subspaces.

For even $k$, we use the equivalent Hilbert norm
\begin{equation}\label{ls:Hilbert-norm}
 \|f\|_{\mathcal H^k}^2
 =\|f\|_{L^2(B_{R_5})}^2+\|\Delta^{k/2}f\|_{L^2(B_{R_5})}^2.
\end{equation}
Zero extension identifies $H_0^k(B_{R_5})$ with a closed subspace of
$H^k(\R^3)$. The equivalence follows from the Fourier multipliers
$1+|\xi|^{2k}$ and $(1+|\xi|^2)^k$. We fix this Hilbert structure when
writing adjoints, orthogonal projections, and dissipativity inequalities.

Define, initially on smooth compactly supported radial data,
\begin{equation}\label{ls:cutoff-generators}
 A=\chi_2L_{\ac}-J(1-\chi_1)I,\qquad
 T=-\chi_2\bar W\cdot\nabla-J(1-\chi_1),\qquad C=\chi_2 C_0.
\end{equation}
In \eqref{ls:cutoff-generators}, the cutoffs act by multiplication
after the indicated differential operators.
The damping parameter $J$ is chosen after $k$ and satisfies both the
acoustic and entropy conditions below.

\subsection{The acoustic semigroup}
\label{ls:generation-subsection}

Write $f=(v,z)^{\mathsf T}$. Collecting the terms in
\eqref{ls:Lac} that contain derivatives of $v$ or $z$, we obtain
\[
 L_{\ac}f=-\sum_{j=1}^3\mathbb A_j(y)\partial_j f+\mathbb B(y)f,
\]
where
\begin{equation}\label{ls:symmetric-principal}
 \mathbb A_j(y)=
 \begin{pmatrix}
  \bar W_j I_3 & \alpha\bar Z e_j\\
  \alpha\bar Z e_j^{\mathsf T} & \bar W_j
 \end{pmatrix},
 \qquad \mathbb A_j^{\mathsf T}=\mathbb A_j .
\end{equation}
Here $e_j$ is the $j$th coordinate vector in $\R^3$. Indeed,
\[
 \sum_{j=1}^3\mathbb A_j\partial_j f
 =
 \binom{\bar W\cdot\nabla v+\alpha\bar Z\nabla z}
       {\bar W\cdot\nabla z+\alpha\bar Z\Div v}.
\]
The remaining terms are
\[
 \mathbb B(y)f
 =-\la f-
 \binom{v\cdot\nabla\bar V+\alpha z\nabla\bar Z}
       {v\cdot\nabla\bar Z+\alpha z\Div\bar V}.
\]
All derivatives in this expression fall on the smooth profile, so
$\mathbb B$ is a smooth matrix on $\overline B_{R_5}$.

To extend $A$ to $\R^3$, write \eqref{ls:cutoff-generators} as
\[
 Af=-\sum_{j=1}^3\chi_2\mathbb A_j\partial_j f
       +(\chi_2\mathbb B+J\chi_1 I)f-Jf .
\]
Both cutoffs vanish on $R_4\le |y|<R_5$. Hence the coefficients
$\chi_2\mathbb A_j$ and $\chi_2\mathbb B+J\chi_1 I$ extend smoothly
by zero across $\partial B_{R_5}$. With this extension,
$Af=-Jf$ for $|y|\ge R_4$.

\begin{lemma}[The acoustic semigroup]\label{ls:generator-lemma}
Let $\mathcal D$ be the space of smooth, compactly supported radial
pairs $(v,z)$ in $B_{R_5}$. The closure of $A|_{\mathcal D}$ in
$H_{\ac}$ generates a strongly continuous semigroup. Its domain is
\begin{equation}\label{ls:domain}
 D(A)=\{f\in H_{\ac}:Af\in H_{\ac}
              \text{ in the sense of distributions}\}.
\end{equation}
For every $t_0>0$,
\begin{equation}\label{ls:rough-semigroup-bound}
 \sup_{0\le t\le t_0}\|e^{tA}\|_{H_{\ac}\to H_{\ac}}
 \le C(k,J,t_0).
\end{equation}
\end{lemma}

\begin{proof}
We first solve $f_t=Af$ on $\R^3$ with the coefficients extended
as above. Write
\[
 A=-\sum_{j=1}^3 P_j\partial_j+P_0,\qquad
 P_j=\chi_2\mathbb A_j,\qquad
 P_0=\chi_2\mathbb B-J(1-\chi_1)I.
\]
The matrices $P_j$ are symmetric for $j=1,2,3$.

\emph{Energy estimate.}
Let $\mathcal J_\epsilon$ denote convolution with a standard smooth
radial mollifier. Set
\[
 A_\epsilon=\mathcal J_\epsilon A\mathcal J_\epsilon,\qquad
 f_\epsilon(t)=e^{tA_\epsilon}f_0.
\]
For fixed $\epsilon>0$, $A_\epsilon$ is bounded on $H^k(\R^3)$.
Put $u_\epsilon=\mathcal J_\epsilon f_\epsilon$ and
$u_{\epsilon,\nu}=\partial^\nu u_\epsilon$.
Since $\mathcal J_\epsilon$ is self-adjoint and commutes with
$\partial^\nu$, we have
\[
 \frac12\frac{\dd}{\dd t}\|\partial^\nu f_\epsilon\|_2^2
 =\langle u_{\epsilon,\nu},A u_{\epsilon,\nu}\rangle
  +\langle u_{\epsilon,\nu},[\partial^\nu,A]u_\epsilon\rangle .
\]
By symmetry and integration by parts,
\[
 -\int u_{\epsilon,\nu}\cdot P_j\partial_j u_{\epsilon,\nu}
 =\frac12\int u_{\epsilon,\nu}\cdot
                  (\partial_jP_j)u_{\epsilon,\nu}.
\]
In the commutator, at least one derivative falls on a coefficient.
Thus, for $|\nu|\le k$,
\[
 \|[\partial^\nu,A]u_\epsilon\|_2
 \le C_k\|u_\epsilon\|_{H^k}
 \le C_k\|f_\epsilon\|_{H^k}.
\]
Summing over $\nu$ gives
\begin{equation}\label{ls:symmetric-energy}
 \frac{\dd}{\dd t}\|f_\epsilon\|_{H^k}^2
 \le C_k\|f_\epsilon\|_{H^k}^2 .
\end{equation}
Here $C_k$ depends on $J$ and the fixed coefficients, but is
independent of $\epsilon$. The same estimate holds at every integer
order.

\emph{Passage to the limit.}
Take $f_0\in C_c^\infty(\R^3)$ for now. Since
\[
 A_\epsilon-A
 =(\mathcal J_\epsilon-I)A\mathcal J_\epsilon
       +A(\mathcal J_\epsilon-I),
 \qquad
 \|(\mathcal J_\epsilon-I)g\|_{H^j}
 \le C\epsilon\|g\|_{H^{j+1}},
\]
and $A$ is first order, we obtain
\begin{equation}\label{ls:regularization-error}
 \|(A_\epsilon-A_\eta)g\|_{H^k}
 \le C_k(\epsilon+\eta)\|g\|_{H^{k+2}} .
\end{equation}
The difference $u=f_\epsilon-f_\eta$ satisfies
\[
 u_t=A_\epsilon u+(A_\epsilon-A_\eta)f_\eta,\qquad u(0)=0.
\]
Applying \eqref{ls:symmetric-energy} to $u$ at order $k$ and to
$f_\eta$ at order $k+2$ gives
\begin{equation}\label{ls:regularization-Cauchy}
 \begin{aligned}
 \sup_{0\le t\le t_0}\|f_\epsilon(t)-f_\eta(t)\|_{H^k}
 &\le C_{t_0}\int_0^{t_0}
            \|(A_\epsilon-A_\eta)f_\eta(s)\|_{H^k}\dd s\\
 &\le C_{t_0}(\epsilon+\eta)\|f_0\|_{H^{k+2}} .
 \end{aligned}
\end{equation}
Denote the limit by $S(t)f_0$. By \eqref{ls:symmetric-energy}
and density, $S(t)f_0$ is defined for every $f_0\in H^k$ and
\[
 S(\cdot)f_0\in C([0,t_0];H^k),\qquad
 \sup_{0\le t\le t_0}\|S(t)f_0\|_{H^k}
 \le C_{t_0}\|f_0\|_{H^k}.
\]
Passing to the limit in the integrated equation gives
\[
 S(t)f_0-f_0=\int_0^t AS(s)f_0\dd s
 \qquad\text{in }H^{k-1}.
\]
The $L^2$ energy estimate gives uniqueness. Applying it to
$S(t+s)f_0$ and $S(t)S(s)f_0$ as functions of $t$ yields
$S(t+s)=S(t)S(s)$.

For $|y|\ge R_4$ the equation reduces to $f_t=-Jf$, so
\[
 S(t)f_0(y)=e^{-Jt}f_0(y),\qquad |y|\ge R_4.
\]
Thus data extended by zero outside $B_{R_5}$ remain zero there.
Rotational symmetry is preserved by uniqueness. Hence $S(t)$
restricts to a strongly continuous semigroup on $H_{\ac}$ with
the bound \eqref{ls:rough-semigroup-bound}. Moreover,
$S(t)\mathcal D\subset\mathcal D$, by the estimates at all orders
and the formula above.

\emph{Domain of the generator.}
Let $G$ be the generator of $S(t)$ on $H_{\ac}$. For $f\in D(G)$,
the integrated equation gives
\[
 \frac{S(t)f-f}{t}
 =\frac1t\int_0^t AS(s)f\dd s
 \longrightarrow Af\qquad\text{in }H^{k-1}.
\]
The left-hand side converges to $Gf$ in $H_{\ac}$, so $Af=Gf$.

Conversely, suppose $f\in H_{\ac}$ and $g=Af\in H_{\ac}$ in
distributions. Set
\[
 u(t)=f+\int_0^t S(s)g\dd s .
\]
Using the integrated equation for $S(t)g$, we find
\[
 Au(t)=g+\int_0^t AS(s)g\dd s=S(t)g=u_t(t).
\]
Since $u(0)=f$, uniqueness gives $u(t)=S(t)f$. Consequently,
\[
 \frac{S(t)f-f}{t}
 =\frac1t\int_0^t S(s)g\dd s
 \longrightarrow g\qquad\text{in }H_{\ac}.
\]
This proves $f\in D(G)$ and identifies $D(G)$ with the right-hand
side of \eqref{ls:domain}.

\emph{Approximation in the graph norm.}
Let $f\in D(G)$ and choose $f_n\in\mathcal D$ with $f_n\to f$
in $H_{\ac}$. For $h>0$, put
\[
 f_{n,h}=\frac1h\int_0^h S(t)f_n\dd t\in\mathcal D .
\]
Integrating $\partial_t S(t)f_n=AS(t)f_n$ gives
\[
 Af_{n,h}=\frac{S(h)f_n-f_n}{h}.
\]
For fixed $h$, let $n\to\infty$. Then, in $H_{\ac}$,
\[
 f_{n,h}\longrightarrow \frac1h\int_0^h S(t)f\dd t,
 \qquad
 Af_{n,h}\longrightarrow \frac{S(h)f-f}{h}.
\]
As $h\downarrow0$, these two limits tend to $f$ and $Gf$,
respectively. Choosing a diagonal sequence $g_j\in\mathcal D$,
we obtain
\begin{equation}\label{ls:Friedrichs-graph}
 \|g_j-f\|_{H_{\ac}}+\|Ag_j-Gf\|_{H_{\ac}}
 \longrightarrow0 .
\end{equation}
Since $G$ is closed and agrees with $A$ on $\mathcal D$, it follows
that $G=\overline{A|_{\mathcal D}}$.
\end{proof}
\subsection{Dissipativity modulo a compact operator}
\label{ls:garding-subsection}

Let $D_k=\Delta^{k/2}$. If $f=(v,z)$ is radial, write $D_kv=v_kn$ and
$D_kz=z_k$. In the region $\chi_2=1$, the terms proportional to $k$ in
the differentiated acoustic equation are
\begin{equation}\label{ls:acoustic-leading-matrix}
 -k\begin{pmatrix}
 \bar w'&\alpha\bar Z'\\
 \alpha\bar Z'&\bar w'
 \end{pmatrix}\binom{v_k}{z_k}.
\end{equation}
The eigenvalues of this matrix before multiplication by $-k$ are
$\bar w'\pm\alpha\bar Z'$. Hence
\begin{equation}\label{ls:radial-repulsivity-form}
 \bar w'(|v_k|^2+|z_k|^2)+2\alpha\bar Z'v_kz_k
 \ge\sigma_0(|v_k|^2+|z_k|^2).
\end{equation}
The remaining zeroth-order coefficients acting on $(v_k,z_k)$
are bounded independently of $k$.

The radial identities needed to locate the remaining derivatives are,
for a radial scalar $g$ and radial vector $G$, with
$h=\Delta^{k/2-1}g$ and $H=\Delta^{k/2-1}G$,
\begin{align}\label{ls:radial-identities}
 \partial_i\bar W_j\partial_{ij}h
 &=\bar w'D_kg-2(\bar w'-\bar w/R)h_R/R,\notag\\
 \partial_i\bar W_j\partial_{ij}H
 &=\bar w'D_kG-2(\bar w'-\bar w/R)\partial_RH/R
                  +2(\bar w'-\bar w/R)H/R^2,\\
 \partial_if\partial_i\nabla h
 &=f'nD_kg-2(f'/R)\nabla h,\notag\\
 \partial_if\partial_i\Div H
 &=f'n\cdot D_kG.\notag
\end{align}
At $R=0$, $\bar w'-\bar w/R=O(R^2)$ and $f'=O(R)$.
The last terms of \eqref{ls:radial-identities} consequently involve at
most $k-1$ derivatives with smooth bounded coefficient operators on
radial fields. All background coefficients have bounded derivatives on
the fixed ball.

\begin{lemma}[Acoustic G\aa rding estimate]\label{ls:garding-lemma}
For some even $k\ge6$ and all sufficiently large $J=J(k)$,
there are constants $c_A,C_A>0$ such that
\begin{equation}\label{ls:garding}
 \Re\langle Af,f\rangle_{\mathcal H^k}
 \le -c_A\|f\|_{\mathcal H^k}^2
      +C_A\|f\|_{H^{k-1}}^2,
 \qquad f\in D(A).
\end{equation}
\end{lemma}

\begin{proof}
Take $f=(v,z)\in\mathcal D$ and write
\[
 D_k=\Delta^{k/2},\qquad
 F=D_kf=(v_k n,z_k),\qquad F_r=\binom{v_k}{z_k}.
\]
Here $n=y/R$ and $|F_r|=|F|$. By the choice of the inner product,
\[
 \langle Af,f\rangle_{\mathcal H^k}
 =\langle Af,f\rangle_{L^2}
  +\langle AF,F\rangle_{L^2}
  +\langle[D_k,A]f,F\rangle_{L^2}.
\]

\emph{The terms of order $k$.}
Recall that
\[
 A=-\sum_{j=1}^3P_j\partial_j+\chi_2\mathbb B-J(1-\chi_1)I,
 \qquad P_j=\chi_2\mathbb A_j.
\]
Since $P_j$ is symmetric, integration by parts over $B_{R_5}$ gives
\[
 \begin{aligned}
 \Re\langle AF,F\rangle_{L^2}
 &=\frac12\sum_{j=1}^3\int F^*(\partial_jP_j)F
   +\Re\int\chi_2 F^*\mathbb B F
   -J\int(1-\chi_1)|F|^2\\
 &\le \int\bigl(C_b-J(1-\chi_1)\bigr)|F|^2,
 \end{aligned}
\]
where
\[
 C_b=\frac12\sum_{j=1}^3\|\partial_jP_j\|_\infty
                 +\|\chi_2\mathbb B\|_\infty
\]
is independent of $k$ and $J$.

In $[D_k,A]f$, the terms of order $k$ come from differentiating
a first-order coefficient exactly once. Indeed,
\[
 [D_k,A]f
 =-k\sum_{i,j=1}^3(\partial_iP_j)
                  \partial_{ij}\Delta^{k/2-1}f+E_k,
 \qquad
 \|E_k\|_2\le C_{k,J}\|f\|_{H^{k-1}}.
\]
The factor $k$ comes from the $k/2$ Laplacians, each contributing
a factor of two in the product rule.

Apply \eqref{ls:radial-identities} with $\bar w$ and $\bar Z$
replaced by $\chi_2\bar w$ and $\chi_2\bar Z$. We obtain
\[
 \Re\langle[D_k,A]f,F\rangle_{L^2}
 =-k\int F_r^*M(R)F_r+\mathcal E_k,
\]
where
\[
 M(R)=
 \begin{pmatrix}
  (\chi_2\bar w)' & \alpha(\chi_2\bar Z)'\\
  \alpha(\chi_2\bar Z)' & (\chi_2\bar w)'
 \end{pmatrix}.
\]
All remaining terms, including those with a derivative on
$J(1-\chi_1)$, contain at most $k-1$ derivatives of $f$. Hence
\begin{equation}\label{ls:lower-order-bound}
 |\mathcal E_k|
 \le C_{k,J}\|f\|_{H^{k-1}}\|F\|_2
 \le \|F\|_2^2+C_{k,J}\|f\|_{H^{k-1}}^2.
\end{equation}

\emph{Choice of $k$ and $J$.}
For $R\le R_3$, we have $\chi_2=1$. By
\eqref{ls:radial-repulsivity-form},
\[
 F_r^*M(R)F_r
 \ge \bigl(\bar w'-\alpha|\bar Z'|\bigr)|F|^2
 \ge \sigma_0|F|^2.
\]
Choose $k\ge6$ even so that $k\sigma_0>C_b+4$.

On $R_3<R<R_4$, the derivatives of $\chi_2$ enter $M(R)$.
Here $\chi_1=0$, so the damping contributes $-J|F|^2$.
Set
\[
 M_k^{\ac}=C_b+k\sup_{R_3<R<R_4}\|M(R)\|_{\rm op}.
\]
Here $\|M(R)\|_{\mathrm{op}}$ denotes the matrix operator norm
induced by the Euclidean norm on $\mathbb R^2$. For $R\ge R_4$, we have $A=-JI$. Combining the three regions gives
\[
 \begin{aligned}
 \Re\langle D_kAf,F\rangle_{L^2}
 \le{}&-(k\sigma_0-C_b)\int_{R\le R_3}|F|^2\\
      &-(J-M_k^{\ac})\int_{R_3<R<R_4}|F|^2
        -J\int_{R\ge R_4}|F|^2+|\mathcal E_k|.
 \end{aligned}
\]
Thus, for $J>M_k^{\ac}+4$, \eqref{ls:lower-order-bound} yields
\[
 \Re\langle D_kAf,D_kf\rangle_{L^2}
 \le -3\|D_kf\|_2^2+C_{k,J}\|f\|_{H^{k-1}}^2.
\]
The same integration by parts at order zero gives
$\Re\langle Af,f\rangle_{L^2}\le C_b\|f\|_2^2$.
Since
\[
 \|D_kf\|_2^2=\|f\|_{\mathcal H^k}^2-\|f\|_2^2,
 \qquad \|f\|_2\le\|f\|_{H^{k-1}},
\]
we obtain \eqref{ls:garding} on $\mathcal D$.
The graph norm approximation \eqref{ls:Friedrichs-graph}
extends the estimate to $D(A)$.
\end{proof}

We use the same $J$ in the acoustic and entropy equations.
With $k$ fixed, the constant in the exterior entropy estimate
\eqref{ls:entropy-exterior-energy} can be taken to be
\[
 M_k^h=C_k\bigl(1+\|\chi_2\bar W\|_{W^{k+1,\infty}}\bigr).
\]
Both $M_k^{\ac}$ and $M_k^h$ are independent of $J$.
We therefore fix
\begin{equation}\label{ls:J-choice}
 J>\max\{M_k^{\ac}+4,\ M_k^h+2c_*+1\},
 \qquad c_*=\bar w'(0).
\end{equation}

\paragraph{A finite-rank correction.}
We now use compactness to absorb the $H^{k-1}$ term in
\eqref{ls:garding} except on a finite-dimensional subspace.
Let
\[
 \mathcal I:H_{\ac}\hookrightarrow H^{k-1}(B_{R_5}),
 \qquad K=\mathcal I^*\mathcal I.
\]
Then $K$ is compact, nonnegative and self-adjoint, with
\[
 \langle Kf,f\rangle_{\mathcal H^k}=\|f\|_{H^{k-1}}^2.
\]
Let $P_n$ be the orthogonal projection onto the eigenspaces of $K$
with eigenvalues greater than $1/n$. Its rank is finite, and
\begin{equation}\label{ls:compact-tail}
 \begin{aligned}
 \|\mathcal I(I-P_n)f\|_{H^{k-1}}^2
 &=\langle K(I-P_n)f,(I-P_n)f\rangle_{\mathcal H^k}\\
 &\le \frac1n\|(I-P_n)f\|_{\mathcal H^k}^2 .
 \end{aligned}
\end{equation}
Since $KP_n=P_nK$, the cross term vanishes. Hence
\[
 \|f\|_{H^{k-1}}^2
 \le \|K\|\,\|P_nf\|_{\mathcal H^k}^2
       +\frac1n\|f\|_{\mathcal H^k}^2 .
\]
Choose $n$ so that $C_A/n\le c_A/4$ and set $C_n=C_A\|K\|$.
Then
\begin{equation}\label{ls:compact-domination}
 C_A\|f\|_{H^{k-1}}^2
 \le \frac{c_A}{4}\|f\|_{\mathcal H^k}^2
       +C_n\|P_nf\|_{\mathcal H^k}^2 .
\end{equation}

Set $K_f=C_nP_n$ and $d_A=c_A/2$. Since
$\langle K_ff,f\rangle_{\mathcal H^k}=C_n\|P_nf\|_{\mathcal H^k}^2$,
substitution in \eqref{ls:garding} gives
\begin{equation}\label{ls:dissipative-shift}
 \Re\langle(A-K_f+d_AI)f,f\rangle_{\mathcal H^k}
 \le -\frac{c_A}{4}\|f\|_{\mathcal H^k}^2,
 \qquad f\in D(A).
\end{equation}
Thus $A_0:=A-K_f+d_AI$ is dissipative. By
Lemma~\ref{ls:generator-lemma} and the bounded perturbation theorem,
$A_0$ generates a strongly continuous semigroup on $H_{\ac}$ with
$D(A_0)=D(A)$. In particular,
\[
 \operatorname{Ran}(\lambda I-A_0)=H_{\ac}
 \qquad\text{for all sufficiently large }\lambda>0.
\]
By the Lumer--Phillips theorem, $A_0$ is maximally dissipative
\cite[Chapters 1 and 3]{Pazy1983}. We have therefore obtained
\begin{equation}\label{ls:Adecomposition}
 A=A_0-d_AI+K_f,\qquad
 \|e^{tA_0}\|_{H_{\ac}\to H_{\ac}}\le1\quad(t\ge0),
 \qquad \operatorname{rank}K_f<\infty .
\end{equation}
\subsection{Spectral decomposition}
\label{ls:spectral-subsection}

On the complexification of $H_{\ac}$, the finite-rank perturbation
argument in
\cite[Lemma 7.11]{BCGS2025}, applied to \eqref{ls:Adecomposition}, gives a
finite spectral set in the half-plane $\Re\lambda\ge-d_A/2$.
Indeed, the variation-of-constants formula gives
\begin{equation}\label{ls:semigroup-compact}
 e^{tA}-e^{t(A_0-d_AI)}
 =\int_0^t e^{(t-z)(A_0-d_AI)}K_fe^{zA}\dd z.
\end{equation}
For fixed $t>0$, the integrand is a norm-continuous compact-operator
valued function. Indeed, the range and co-range of $K_f$ are finite
dimensional, and both semigroups and their adjoints are strongly continuous
on a Hilbert space. The integral is compact. The essential norm of a bounded linear operator $T$ on $H_{\ac}$
is its distance in operator norm to the compact operators on $H_{\ac}$,
\[
 \|T\|_{\mathrm{ess}}
 :=\inf\bigl\{\|T-K\|_{H_{\ac}\to H_{\ac}}
       \,\big|\, K\text{ is compact on }H_{\ac}\bigr\}.
\]
By \eqref{ls:semigroup-compact}, we may take
$K=e^{tA}-e^{t(A_0-d_AI)}$ in this infimum. Since $e^{tA_0}$
is a contraction, we obtain
\begin{equation}\label{ls:essential-bound}
 \|e^{tA}\|_{\mathrm{ess}}
 \le \|e^{t(A_0-d_AI)}\|_{H_{\ac}\to H_{\ac}}
 = e^{-d_At}\|e^{tA_0}\|_{H_{\ac}\to H_{\ac}}
 \le e^{-d_At}.
\end{equation}
Set $U=e^A$ and $r_0=e^{-d_A/2}$. By \eqref{ls:essential-bound},
\[
 r_{\rm ess}(U)\le \|U\|_{\rm ess}\le e^{-d_A}<r_0<1.
\]
Hence $U$ has only finitely many spectral points in $|\mu|\ge r_0$.
Each is an isolated eigenvalue of finite algebraic multiplicity.
Let $P$ be the sum of their Riesz projections and put $Y=\ker P$.
Since $e^{tA}$ commutes with $U$, it also commutes with $P$.
Thus both $Y$ and $\operatorname{Ran}P$ are invariant under $e^{tA}$.

On $Y$, the spectral radius satisfies $r(U|_Y)<r_0$.
Choose $r(U|_Y)<r_1<r_0$. By the spectral radius formula,
\[
 \lim_{n\to\infty}\|(U|_Y)^n\|^{1/n}=r(U|_Y),
 \qquad
 \|(U|_Y)^n\|\le C r_1^n \quad(n\ge0).
\]
Write $t=n+\tau$, where $n=\lfloor t\rfloor$ and $0\le\tau<1$.
Using \eqref{ls:rough-semigroup-bound}, we obtain
\[
 \begin{aligned}
 \|e^{tA}|_Y\|
 &\le \sup_{0\le\tau\le1}\|e^{\tau A}\|\,\|(U|_Y)^n\|\\
 &\le C r_1^n
 \le C r_1^{-1}e^{-\nu_0t},
 \qquad \nu_0=-\log r_1>d_A/2.
 \end{aligned}
\]
It follows that $\sigma(A|_Y)\subset\{\Re\lambda\le-\nu_0\}$.

On the finite-dimensional space $\operatorname{Ran}P$, the generator
is a matrix. Each of its eigenvalues $\lambda$ satisfies
\[
 |e^\lambda|\ge r_0,\qquad \Re\lambda\ge-d_A/2.
\]
Thus $\operatorname{Ran}P$ is precisely the sum of the generalized
eigenspaces of $A$ for $\Re\lambda\ge-d_A/2$.

For a union $\Gamma$ of small positively oriented contours enclosing these
eigenvalues and no others, define the bounded Riesz projection
\begin{equation}\label{ls:Riesz}
 P_{\mathrm{fin}}=\frac1{2\pi i}\int_\Gamma(\lambda-A)^{-1}\dd\lambda.
\end{equation}
This projection commutes with $A$ on its domain and with the semigroup.
Its range is finite dimensional. Separate that range according to whether
$\Re\lambda<0$ or $\Re\lambda\ge0$, retaining the entire generalized
eigenspace for each eigenvalue. Incorporate the negative part into the
stable complement. The resulting projections satisfy
\begin{equation}\label{ls:projector-identities}
 P_-+P_+=I,\qquad P_\pm^2=P_\pm,\qquad
 P_-P_+=P_+P_-=0,\qquad AP_\pm=P_\pm A.
\end{equation}
They need not be orthogonal. Let
\begin{equation}\label{ls:Epm}
 E_\pm=P_\pm H_{\ac},\qquad A_\pm=A|_{E_\pm}.
\end{equation}
Reducing the decay exponent if necessary to absorb finite-dimensional
Jordan polynomials, there exist $\nu_a>0$ and $M_a<\infty$ such that
\begin{equation}\label{ls:acoustic-splitting}
 \|e^{tA_-}\|\le M_ae^{-\nu_at},\qquad
 \dim E_+<\infty,\qquad\Re\sigma(A_+)\ge0.
\end{equation}
The real coefficients pair conjugate eigenspaces. Taking their real forms
gives a splitting of the original real Hilbert space.

On the finite-dimensional space $E_+$, for every $\epsilon>0$ there is
$C_\epsilon$ such that
\begin{equation}\label{ls:backward-finite}
 \|e^{-tA_+}\|\le C_\epsilon e^{\epsilon t},\qquad t\ge0.
\end{equation}
Indeed, on a Jordan block $\lambda I+N$,
\begin{equation*}
 e^{-t(\lambda I+N)}
 =e^{-t\lambda}\sum_{j=0}^{d-1}\frac{(-tN)^j}{j!},
 \qquad \Re\lambda\ge0.
\end{equation*}

The argument applies to every smooth radial profile satisfying the
repulsivity condition in \eqref{eq:profile-bounds}. These properties
for the generic MRRS profiles are recalled in
\cite[Section 1.3]{CGSS2026}.

\subsection{The entropy semigroup}
\label{ls:entropy-subsection}

Write $\bar W=\bar w(R)n$. Repulsivity and $\bar w(0)=0$ imply
\begin{equation}\label{ls:w-positive}
 \bar w(R)>0\quad(R>0),\qquad
 c_*:=\bar w'(0)=\beta-\frac\la{3\alpha}>0.
\end{equation}
The cutoff characteristic field is
$v_0(R)=\chi_2(R)\bar w(R)$, and $j_0(R)=J(1-\chi_1(R))$.
Let $\Phi_t$ be the flow of $v_0(R)n$. Its coefficients are smooth and
bounded, with bounded derivatives of all fixed orders. For a scalar $h_0$,
\begin{equation}\label{ls:entropy-flow}
 (e^{tT}h_0)(y)
 =h_0(\Phi_{-t}(y))
       \exp\left[-\int_0^t j_0(\Phi_{-z}(y))\dd z\right].
\end{equation}
Composition and multiplication estimates on each finite time interval
define a strongly continuous semigroup on $H_h$. Its generator has the
same graph-domain characterization as \eqref{ls:domain}, with $T$ in
place of $A$.
At the center, $v_0(0)=j_0(0)=0$, so
\begin{equation}\label{ls:center-evaluation}
 (e^{tT}h_0)(0)=h_0(0).
\end{equation}
Since $k>3/2$, the Sobolev embedding in three dimensions gives
\[
 |h(0)|\le \|h\|_{L^\infty(B_{R_5})}
        \le C\|h\|_{H^k(B_{R_5})}.
\]
Thus $h\mapsto h(0)$ is a bounded linear functional on $H_h$. Set
\begin{equation}\label{ls:Hstar}
 H_*:=\{h\in H_h:h(0)=0\}.
\end{equation}
If $h_n\in H_*$ and $h_n\to h$ in $H_h$, then
\[
 |h(0)|=|h(0)-h_n(0)|
 \le C\|h-h_n\|_{H^k(B_{R_5})}\longrightarrow0.
\]
Hence $h\in H_*$, so $H_*$ is closed.

To see that $H_*$ is invariant, take $h_0\in H_*$. By
\eqref{ls:center-evaluation},
\[
 (e^{tT}h_0)(0)=h_0(0)=0\qquad(t\ge0).
\]
Thus $e^{tT}H_*\subset H_*$ for every $t\ge0$.

\begin{lemma}[Decay on the zero-center entropy space]\label{ls:entropy-decay-lemma}
For $J$ chosen by \eqref{ls:J-choice}, there is a constant $M_h$ such that
\begin{equation}\label{ls:entropy-decay}
 \|e^{tT}h_0\|_{H^k}\le M_he^{-2c_*t}\|h_0\|_{H^k},
 \qquad h_0\in H_*.
\end{equation}
\end{lemma}

\begin{proof}
First consider a ball $R\le R_a<R_3$ that contains the support of
$\chi_1$ and a further collar. Here $\chi_2=1$. Put
\begin{equation}\label{ls:e-inner}
 e_{\mathrm{in}}(R)
 =\exp\left[-\int_0^R\frac{j_0(\xi)}{\bar w(\xi)}\dd\xi\right].
\end{equation}
The integrand is zero near the origin. Thus $e_{\mathrm{in}}$ is smooth,
strictly positive, and bounded above and below on this fixed ball.
Writing $h=e_{\mathrm{in}}g$ cancels the damping:
\begin{equation}
 h_t+\bar w h_R+j_0h
 =e_{\mathrm{in}}(g_t+\bar w g_R).
\end{equation}
Define
\begin{equation}\label{ls:radial-conjugacy}
 \varphi(R)=R\exp\int_0^R
             \left(\frac{c_*}{\bar w(\xi)}-\frac1\xi\right)\dd\xi.
\end{equation}
The odd Taylor expansion $\bar w(R)=c_*R+O(R^3)$ shows that the integrand
in \eqref{ls:radial-conjugacy} is a smooth odd function. Hence the map
$y\mapsto\varphi(R)n$ is a smooth local diffeomorphism at the origin.
For $R>0$,
\begin{equation}\label{ls:conjugacy-derivative}
 \frac{\varphi'(R)}{\varphi(R)}=\frac{c_*}{\bar w(R)}>0,\qquad
 \bar w(R)\varphi'(R)=c_*\varphi(R).
\end{equation}
It is therefore a diffeomorphism on the entire fixed ball.
In the new variable $z=\varphi(R)n$, the solution is
\begin{equation}\label{ls:dilation-solution}
 g(t,z)=g_0(e^{-c_*t}z).
\end{equation}
Backward characteristics starting in this ball stay in the ball, so no
boundary data outside it enter this formula.

Radiality gives $\nabla g_0(0)=0$, and $h_0(0)=0$ gives $g_0(0)=0$.
Taylor's theorem gives
\begin{equation}\label{ls:entropy-low-jets}
 |g_0(z)|\le\tfrac12|z|^2\|\nabla^2g_0\|_\infty,\qquad
 |\nabla g_0(z)|\le|z|\|\nabla^2g_0\|_\infty.
\end{equation}
The derivatives of orders $0,1,2$ in \eqref{ls:dilation-solution} thus
have $L^2$ norm bounded by $Ce^{-2c_*t}\|g_0\|_{H^k}$ on the fixed ball.
The third derivative is bounded by
$Ce^{-3c_*t}\|g_0\|_{W^{3,\infty}}$; this is controlled by $H^k$ for
$k\ge6$.
For $4\le j\le k$, change variables $\xi=e^{-c_*t}z$ to obtain
\begin{equation}\label{ls:entropy-high-jets}
 \|\nabla^jg(t)\|_{L^2(B)}
 \le e^{-(j-3/2)c_*t}\|\nabla^jg_0\|_{L^2(B)}
 \le e^{-2c_*t}\|g_0\|_{H^k(B)}.
\end{equation}
Let $\Psi(y)=\varphi(|y|)y/|y|$ for $y\ne0$, with $\Psi(0)=0$,
and write $B=\Psi(B_{R_a})=B_{\varphi(R_a)}$. In the original
coordinates,
\[
 h(t,y)=e_{\mathrm{in}}(|y|)\,g(t,\Psi(y)).
\]
The maps $\Psi$ and $\Psi^{-1}$ are smooth up to the boundary,
and $e_{\mathrm{in}}$ is smooth and bounded away from zero on
$\overline B_{R_a}$. Applying the chain rule and changing variables
in both directions gives
\[
 C^{-1}\|g(t)\|_{H^k(B)}
 \le \|h(t)\|_{H^k(B_{R_a})}
 \le C\|g(t)\|_{H^k(B)},
\]
with $C$ independent of $t$. Summing the derivative estimates above
and using the same norm comparison at $t=0$, we obtain
\begin{equation}\label{ls:entropy-inner-decay}
 \begin{aligned}
 \|h(t)\|_{H^k(B_{R_a})}
 &\le C\|g(t)\|_{H^k(B)}\\
 &\le C e^{-2c_*t}\|g_0\|_{H^k(B)}\\
 &\le C e^{-2c_*t}\|h_0\|_{H^k(B_{R_a})},
 \qquad t\ge0.
 \end{aligned}
\end{equation}

To cover the cutoff region, choose $\chi_e=1$ on a ball strictly larger
than $B_{R_2}$, with support in $B_{R_a}$. Set $h_e=(1-\chi_e)h$.
Since $j_0=J$ on its support,
\begin{equation}\label{ls:entropy-exterior}
 \partial_th_e+v_0\partial_Rh_e+Jh_e
 =-v_0\chi_e'h.
\end{equation}
The forcing is supported where the preceding inner estimate applies.
Differentiation through order $k$ and integration by parts give
\begin{equation}\label{ls:entropy-exterior-energy}
 \frac{\dd}{\dd t}\|h_e\|_{H^k}
 \le-(J-M_k^h)\|h_e\|_{H^k}
       +C_k e^{-2c_*t}\|h_0\|_{H^k}.
\end{equation}
Writing $\omega_e=J-M_k^h>2c_*+1$, we obtain
\begin{equation*}
 \begin{aligned}
 \|h_e(t)\|_{H^k}
 &\le e^{-\omega_et}\|h_e(0)\|_{H^k}
   +C_k\|h_0\|_{H^k}
       \int_0^t e^{-\omega_e(t-z)}e^{-2c_*z}\dd z\\
 &\le\left(C+\frac{C_k}{\omega_e-2c_*}\right)
                 e^{-2c_*t}\|h_0\|_{H^k}.
 \end{aligned}
\end{equation*}
Together with the inner estimate, this proves \eqref{ls:entropy-decay}.
\end{proof}

\begin{lemma}[A smooth neutral entropy function]\label{ls:e0-lemma}
There exists $e_0\in C_c^\infty(B_{R_5})$, radial, with
\begin{equation}\label{ls:e0-properties}
 e_0(0)=1,\qquad Te_0=0,\qquad
 h=h_*+h(0)e_0,\quad h_*\in H_*.
\end{equation}
\end{lemma}

\begin{proof}
For $R<R_4$, set
\begin{equation}\label{ls:e0-formula}
 e_0(R)=\exp\left[-\int_0^R\frac{j_0(\xi)}{v_0(\xi)}\dd\xi\right],
\end{equation}
and set $e_0=0$ for $R\ge R_4$.
It is equal to one near the origin and solves $v_0e_0'+j_0e_0=0$ where
$v_0>0$. It remains to verify smoothness at $R_4$.
Near $R_4$, $j_0=J$, $v_0\to0$, and $v_0'\to0$.
For every fixed integer $M>0$,
\begin{equation}\label{ls:flatness-ratio}
 \frac{\dd}{\dd R}\log\frac{e_0}{v_0^M}
 =-\frac{J+Mv_0'}{v_0}\le-\frac{J}{2v_0}
\end{equation}
sufficiently close to $R_4$.
Smooth vanishing of $v_0$ gives
$\int^{R_4}\dd R/v_0=\infty$. Hence $e_0/v_0^M\to0$ for every $M$.
Repeated differentiation of $e_0'=-Je_0/v_0$ expresses each derivative
as $e_0$ times a finite sum of products of bounded derivatives of $v_0$
and inverse powers of $v_0$. The preceding limits show that all these
derivatives tend to zero at $R_4$. Extension by zero is therefore smooth.
The last assertion of \eqref{ls:e0-properties} follows by evaluating at
zero. Its projection $h\mapsto h-h(0)e_0$ is bounded on $H_h$.
\end{proof}

Let $T_*=T|_{H_*}$. Combining the two lemmas gives a bounded decomposition
\begin{equation}\label{ls:entropy-decomposition}
 H_h=H_*\oplus\operatorname{span}\{e_0\},\qquad
 T=T_*\oplus0,\qquad
 \|e^{tT_*}\|\le M_he^{-\nu_ht},\quad\nu_h=2c_*.
\end{equation}
Thus the radial entropy operator has a one-dimensional central
subspace, generated by $e_0$.

\subsection{Block diagonalization}
\label{ls:triangular-subsection}

The cutoff full Euler linearization is
\begin{equation}\label{ls:cutoff-block}
 \mathbb L=\begin{pmatrix}A&C\\0&T\end{pmatrix},\qquad
 D(\mathbb L)=D(A)\times D(T).
\end{equation}
The map $C:H_h\to H_{\ac}$ is bounded at the same Sobolev order:
\begin{equation}\label{ls:Cbound}
 \|Ch\|_{H^k}\le C_{k,\bar Z,\chi_2}\|h\|_{H^k}.
\end{equation}

The block operator generates a strongly continuous semigroup, with the
explicit off-diagonal component
\begin{equation}\label{ls:triangular-semigroup}
 e^{t\mathbb L}=
 \begin{pmatrix}
 e^{tA}&\displaystyle\int_0^t e^{(t-z)A}Ce^{zT}\dd z\\
 0&e^{tT}
 \end{pmatrix}.
\end{equation}

Define operators
\begin{equation}\label{ls:GK}
 G=-\int_0^\infty e^{-tA_+}P_+Ce^{tT_*}\dd t,\qquad
 K_-=-A_-^{-1}P_-Ce_0.
\end{equation}
The first integral is a Bochner integral from $H_*$ to $E_+$.
Choose $0<\epsilon<\nu_h$ in \eqref{ls:backward-finite}; then
\begin{equation}\label{ls:Gconvergence}
 \int_0^\infty
 \|e^{-tA_+}P_+Ce^{tT_*}\|\dd t
 \le C_\epsilon\int_0^\infty e^{-(\nu_h-\epsilon)t}\dd t<\infty.
\end{equation}
The inverse in the second formula exists by acoustic stability and equals
\begin{equation}\label{ls:inverse-stable}
 A_-^{-1}=-\int_0^\infty e^{tA_-}\dd t.
\end{equation}
In particular $K_-\in D(A_-)$. Integration by parts on $D(T_*)$ gives
\begin{equation}\label{ls:Sylvester}
 GT_*-A_+G=P_+C,\qquad A_-K_-=-P_-Ce_0.
\end{equation}
To check the first identity, put
$F(t)=e^{-tA_+}P_+Ce^{tT_*}$. Then
$F'=-A_+F+FT_*$. Since $F(\infty)=0$ and $F(0)=P_+C$,
\begin{equation}
 GT_*-A_+G=-\int_0^\infty F'(t)\dd t=P_+C.
\end{equation}

Write $h=h_*+\xi e_0$, $\xi=h(0)$, and define
\begin{equation}\label{ls:coordinates}
 X_-=(P_-\mathfrak a-K_-\xi,h_*),\qquad
 p=(P_+\mathfrak a-Gh_*,\xi).
\end{equation}
The inverse is explicit. If $X_-=(a_-,h_*)$ and $p=(a_+,\xi)$, then
\begin{equation}\label{ls:coordinate-inverse}
 \mathfrak a=a_-+K_-\xi+a_++Gh_*,\qquad h=h_*+\xi e_0.
\end{equation}
All maps in \eqref{ls:coordinates}--\eqref{ls:coordinate-inverse} are
bounded. Consequently, for a fixed $C_{\mathrm{coord}}$,
\begin{equation}\label{ls:coordinate-norm}
 C_{\mathrm{coord}}^{-1}\|\mathfrak q\|_H
 \le\|X_-\|_{E_-\times H_*}+|p|
 \le C_{\mathrm{coord}}\|\mathfrak q\|_H.
\end{equation}
The Euclidean norm on the finite space may later be replaced by an
equivalent Lyapunov norm.

\begin{proposition}[Equations for the spectral coordinates]\label{ls:forced-block-proposition}
Suppose
\begin{equation}
 \partial_t\mathfrak q=\mathbb L\mathfrak q+(f_a,f_h)
\end{equation}
in the mild sense on a finite interval $[0,t_1]$, with
$(f_a,f_h)\in C([0,t_1];H)$. Let $f_h^*=f_h-e_0f_h(0)$.
Then the coordinates \eqref{ls:coordinates} satisfy
\begin{equation}\label{ls:forced-blocks}
 X_-'=\mathbb S X_-+f_-,\qquad p'=\mathbb M p+f_+,
\end{equation}
where
\begin{equation}\label{ls:SM}
 \mathbb S=\begin{pmatrix}A_-&P_-C\\0&T_*\end{pmatrix},\qquad
 \mathbb M=\begin{pmatrix}A_+&P_+Ce_0\\0&0\end{pmatrix},
\end{equation}
and
\begin{equation}\label{ls:transformed-forcing}
 f_-=\binom{P_-f_a-K_-f_h(0)}{f_h^*},\qquad
 f_+=\binom{P_+f_a-Gf_h^*}{f_h(0)}.
\end{equation}
\end{proposition}

\begin{proof}
For domain-valued classical solutions, evaluation of the entropy equation
at zero gives $\xi'=f_h(0)$. Subtracting $\xi'e_0$ from the entropy equation
gives $h_*'=T_*h_*+f_h^*$.
The stable acoustic coordinate satisfies
\begin{align}
 (P_-\mathfrak a-K_-\xi)'
 &=A_-P_-\mathfrak a+P_-Ch_*+P_-Ce_0\xi
                       +P_-f_a-K_-f_h(0)\notag\\
 &=A_-(P_-\mathfrak a-K_-\xi)+P_-Ch_*
                       +P_-f_a-K_-f_h(0),
\end{align}
using $A_-K_-+P_-Ce_0=0$.
For the finite acoustic coordinate,
\begin{align}
 (P_+\mathfrak a-Gh_*)'
 &=A_+P_+\mathfrak a+P_+Ch_*+P_+Ce_0\xi
                       +P_+f_a-GT_*h_*-Gf_h^*\notag\\
 &=A_+(P_+\mathfrak a-Gh_*)+P_+Ce_0\xi
                       +P_+f_a-Gf_h^*.
\end{align}
This proves the formulas on the generator domain.
Approximation of data and forcing by domain-valued smooth functions,
followed by strong semigroup continuity and boundedness of the coordinate
maps, proves the same identities in the mild sense.
Since the finite block is finite dimensional and its forcing is continuous,
its mild solution is continuously differentiable.
\end{proof}

The finite matrix has
\begin{equation}\label{ls:finite-spectrum}
 \sigma(\mathbb M)=\sigma(A_+)\cup\{0\},\qquad
 \Re\sigma(\mathbb M)\ge0.
\end{equation}
The stable semigroup is
\begin{equation}\label{ls:Ssemigroup}
 e^{t\mathbb S}=
 \begin{pmatrix}
 e^{tA_-}&\displaystyle\int_0^t e^{(t-z)A_-}P_-Ce^{zT_*}\dd z\\
 0&e^{tT_*}
 \end{pmatrix}.
\end{equation}
For any $0<\nu<\min(\nu_a,\nu_h)$,
\begin{equation}\label{ls:Sdecay}
 \|e^{t\mathbb S}\|\le M_Se^{-\nu t}.
\end{equation}
The off-diagonal term obeys
\begin{equation*}
 \int_0^t e^{-\nu_a(t-z)}e^{-\nu_hz}\dd z
 \le\frac{e^{-\nu t}}{\min(\nu_a,\nu_h)-\nu}.
\end{equation*}
The center entropy mode and all neutral acoustic modes remain in
$\mathbb M$.

\subsection{Nonlinear and dissipative remainders}
\label{ls:forcing-subsection}

Let $B_{R_6}$ be a fixed ball containing $\overline B_{R_5}$.
On a finite interval assume that the solution satisfies
\begin{equation}\label{ls:core-hypotheses}
 Z\ge z_c>0\text{ on }B_{R_6},\qquad
 \|\mathfrak q\|_{H^N(B_{R_6})}\le K_c,\qquad
 \|\mathfrak q\|_{L^\infty(B_{R_6})}\le a e^{-\zeta t},
 \qquad N>2(k+4).
\end{equation}
In the global argument, the first two bounds follow from the tail
comparison and high-order weighted energy. The third follows from the
amplitude estimate for $(V-\bar V,Z-\bar Z,B)$ because
$h=B/(cZ)$ and $Z\ge z_c$ on this fixed core.
Only the local bound for $h$ is needed here.

On nested fixed balls, an extension and cutoff give
\begin{equation}\label{ls:core-interpolation}
 \|\mathfrak q\|_{H^j(B_{R_5})}
 \le C(K_c+1)^{j/N}
              (ae^{-\zeta t})^{1-j/N},\qquad 0\le j<N.
\end{equation}
For a fixed cutoff $\chi_c=1$ on $B_{R_5}$, supported in $B_{R_6}$,
the estimate follows from
\begin{equation*}
 \begin{aligned}
 \|\chi_c\mathfrak q\|_{H^j(\R^3)}
 \le C\|\chi_c\mathfrak q\|_{L^2(\R^3)}^{1-j/N}
          \|\chi_c\mathfrak q\|_{H^N(\R^3)}^{j/N},\\
 \|\chi_c\mathfrak q\|_2\le Ca e^{-\zeta t}.
 \end{aligned}
\end{equation*}

For a product $f\nabla g$, Sobolev multiplication and
$H^3(\R^3)\hookrightarrow W^{1,\infty}(\R^3)$ yield
\begin{equation}\label{ls:product-Hk}
 \|f\nabla g\|_{H^k}
 \le C_k\big(\|f\|_{H^3}\|g\|_{H^{k+1}}
                +\|g\|_{H^3}\|f\|_{H^{k+1}}\big).
\end{equation}
Using \eqref{ls:core-interpolation} twice gives the exponent
\begin{equation}\label{ls:forcing-exponent}
 (1-3/N)+(1-(k+1)/N)
 =2-(k+4)/N=1+\vartheta,\qquad
 \vartheta=1-(k+4)/N>0.
\end{equation}
Smooth composition on the fixed positive core state set preserves these
bounds. In particular,
\begin{equation}
 \|e^{h/\gamma}-1\|_{H^j}\le C\|h\|_{H^j},\qquad
 \|e^{h/\gamma}-1-h/\gamma\|_{H^k}
 \le C\|h\|_{H^3}\|h\|_{H^k}.
\end{equation}
The cubic term in \eqref{ls:nonlinear-remainder} is no larger for $a\le1$.
Thus
\begin{equation}\label{ls:nonlinear-forcing-bound}
 \|\chi_2\mathfrak R\|_{H^k}
 \le C_{K_c}a^{1+\vartheta}e^{-(1+\vartheta)\zeta t}.
\end{equation}

For the dissipative forcing, $Z\ge z_c$ and $|h|\le C$ make all inverse
powers in \eqref{ls:dissipative-forcing} smooth bounded coefficient maps
on the core. Moser estimates give
\begin{equation}\label{ls:Fbound}
 \|\chi_2\mathfrak F\|_{H^k}
 \le C_{k,z_c,K_c,\bar U},\qquad k+2\le N.
\end{equation}
Indeed, $\LL V$ and $\Delta\Theta$ use $k+2$ derivatives, while
$Q(V)$ uses two first derivatives and hence at most $k+1$ derivatives
of $V$ after the tame product bound. Consequently,
\begin{equation}\label{ls:complete-forcing-bound}
 \|\chi_2(\mathfrak R+\eps\mathfrak F)\|_{H^k}
 \le C_{K_c}\left(a^{1+\vartheta}e^{-(1+\vartheta)\zeta t}
                              +\eps_0e^{-\delta t}\right).
\end{equation}
The two-derivative loss in \eqref{ls:Fbound} is covered by the
choice $N\ge k+2$.

\subsection{Agreement with the localized evolution}
\label{ls:auxiliary-subsection}

For each local solution of the full system, define the auxiliary
evolution by
\begin{equation}\label{ls:auxiliary}
 \partial_t\mathfrak q_{\mathrm{aux}}
 =\mathbb L\mathfrak q_{\mathrm{aux}}+
     \chi_2\big(\mathfrak R(\mathfrak q_{\mathrm{true}})
                       +\eps\mathfrak F(\mathfrak q_{\mathrm{true}})\big).
\end{equation}
Its forcing is evaluated on $\mathfrak q_{\mathrm{true}}$.
The corresponding mild solution is
\begin{equation}\label{ls:auxiliary-Duhamel}
 \mathfrak q_{\mathrm{aux}}(t)=e^{t\mathbb L}\mathfrak q_{\mathrm{aux}}(0)
 +\int_0^t e^{(t-z)\mathbb L}\chi_2
       (\mathfrak R+\eps\mathfrak F)(\mathfrak q_{\mathrm{true}}(z))\dd z.
\end{equation}
The preceding forcing estimate makes this a well-defined $C_tH$ function
on every finite interval where the true solution exists and satisfies
\eqref{ls:core-hypotheses}.

\begin{lemma}[Interior agreement]\label{ls:agreement-lemma}
If $\mathfrak q_{\mathrm{aux}}(0)=\mathfrak q_{\mathrm{true}}(0)$ on
$B_{R_1}$, then these functions agree there throughout their common
interval of existence.
\end{lemma}

\begin{proof}
On $B_{R_1}$, both cutoffs are one and the damping is zero. Subtract
\eqref{ls:exact-perturbation} from \eqref{ls:auxiliary}. The nonlinear
and dissipative terms cancel because the two equations have the same forcing. The difference
$\delta\mathfrak q=(\delta v,\delta z,\delta h)$ solves
\begin{equation}\label{ls:difference-background}
 \partial_t\delta\mathfrak q=\mathbb L_0\delta\mathfrak q,\qquad
 \delta\mathfrak q(0)=0\text{ on }B_{R_1}.
\end{equation}
The entropy coupling $C_0$ is zero order and contributes at most
$C\|\delta\mathfrak q\|_2^2$. Integration of the symmetric acoustic
principal part gives
\begin{equation}\label{ls:outgoing-energy}
 \frac12\frac{\dd}{\dd t}\int_{B_{R_1}}|\delta\mathfrak q|^2
 +\frac12\int_{\partial B_{R_1}}\mathcal B(\delta\mathfrak q)
 \le C\int_{B_{R_1}}|\delta\mathfrak q|^2,
\end{equation}
where
\begin{equation}\label{ls:boundary-flux}
 \mathcal B=\bar w(|\delta v|^2+|\delta z|^2)
       +2\alpha\bar Z\delta z(\delta v\cdot n)
       +\bar w|\delta h|^2.
\end{equation}
Decomposing $\delta v$ into radial and tangential components shows that
the eigenvalues of the boundary form are
$\bar w-\alpha\bar Z$, $\bar w+\alpha\bar Z$, and $\bar w$.
They are strictly positive at $R_1$. Thus the boundary integral is
nonnegative. Gronwall's inequality and the zero initial difference imply
$\delta\mathfrak q=0$ on the ball.
\end{proof}

The cancellation reduces the comparison to the first-order equation
\eqref{ls:difference-background}; the dissipative terms have already
been accounted for through their common forcing.

Let $(X_-,p)$ be the coordinates of the auxiliary solution. The forcing
bounds and boundedness of all coordinate maps give
\begin{equation}\label{ls:coordinate-forcing-bound}
 \|f_-(t)\|+|f_+(t)|
 \le C_f\left(a^{1+\vartheta}e^{-(1+\vartheta)\zeta t}
                                      +\eps_0e^{-\delta t}\right).
\end{equation}
For $0<\zeta<\min(\nu,\delta)$, stable Duhamel implies
\begin{equation}\label{ls:stable-Duhamel}
 \|X_-(t)\|
 \le C\left(\|X_-(0)\|+a^{1+\vartheta}+\eps_0\right)e^{-\zeta t}.
\end{equation}
For instance,
\begin{equation}
 \int_0^t e^{-\nu(t-z)}e^{-\zeta z}\dd z
 \le\frac{e^{-\zeta t}}{\nu-\zeta},\qquad
 e^{-(1+\vartheta)\zeta z},e^{-\delta z}\le e^{-\zeta z}.
\end{equation}
If additionally $|p(t)|\le a_ue^{-\zeta t}$, coordinate inversion and
interior agreement give
\begin{equation}\label{ls:core-control}
 \|\mathfrak q_{\mathrm{true}}(t)\|_{H^k(B_{R_1})}
 \le C\left(\|X_-(0)\|+a_u+a^{1+\vartheta}+\eps_0\right)e^{-\zeta t}.
\end{equation}
Sobolev embedding gives the inner-boundary estimate needed in
\eqref{eq:exterior}.

\subsection{Smooth initial perturbations}
\label{ls:right-inverse-subsection}

Let $F=E_+\times\R$ be the real finite-coordinate space and
$\mathcal P_f:H\to F$ the bounded map in \eqref{ls:coordinates}.
By \eqref{ls:coordinate-inverse}, $\mathcal P_f$ is onto.
Write $d_f=\dim F\ge1$ and fix a real basis $e_1,\ldots,e_{d_f}$ of $F$.
Choose $q_j\in H$ with $\mathcal P_fq_j=e_j$.
Smooth compact radial triples are dense in $H$, so choose
$\psi_j\in C_{c,\mathrm{rad}}^\infty(B_{R_5})$ with
\begin{equation}\label{ls:basis-approximation}
 \|\psi_j-q_j\|_H\le\epsilon.
\end{equation}
Let $M$ be the real matrix whose $j$th column is $\mathcal P_f\psi_j$.
For sufficiently small $\epsilon$, $\|M-I\|<1/2$, so $M$ is invertible.
Define
\begin{equation}\label{ls:right-inverse}
 \mathcal R_f p=\sum_{j=1}^{d_f}\psi_j(M^{-1}p)_j.
\end{equation}
Then
\begin{equation}\label{ls:right-inverse-estimates}
 \mathcal P_f\mathcal R_f=I_F,\qquad
 \|\mathcal R_fp\|_{H^j}\le C_j|p|\quad(j\ge0).
\end{equation}
For each fixed $j$, the constant $C_j$ depends on the chosen smooth
functions $\psi_j$. These constants are fixed before the parameter
amplitude is chosen; no regularity of the spectral eigenvectors beyond
$H^k$ is needed.

For the initial family used below, set
\begin{equation}\label{ls:auxiliary-initial}
 \mathfrak q_{\mathrm{aux}}(0;p_0)=\mathcal R_fp_0.
\end{equation}
The far-field patching is placed beyond the fixed cutoff ball, so the true
perturbation has this same initial value on $B_{R_1}$.
By \eqref{ls:right-inverse-estimates},
\begin{equation}\label{ls:initial-coordinates}
 p(0;p_0)=p_0,\qquad
 \|X_-(0;p_0)\|\le C_{\mathfrak R}|p_0|.
\end{equation}
Combining \eqref{ls:core-control} with this identity gives the quantitative
inner boundary constant
\begin{equation}\label{ls:Kin}
 K_{\mathrm{in}}
 \le C\left((1+C_{\mathfrak R})a_u+a^{1+\vartheta}+\eps_0\right).
\end{equation}

\subsection{A Lyapunov norm for the finite modes}
\label{ls:Lyapunov-subsection}

Fix
\begin{equation}\label{ls:zeta}
 0<\zeta<\min(\nu,\delta,\la/2)
\end{equation}
and put $\mathbb M_\zeta=\mathbb M+\zeta I$.
All eigenvalues of $\mathbb M_\zeta$ have strictly positive real part.
The positive matrix
\begin{equation}\label{ls:Hf}
 H_f=\int_0^\infty
             e^{-t\mathbb M_\zeta^{\mathsf T}}e^{-t\mathbb M_\zeta}\dd t
\end{equation}
is finite, symmetric, and positive definite. Differentiation under the
integral gives
\begin{equation}\label{ls:Lyapunov-identity}
 \mathbb M_\zeta^{\mathsf T}H_f+H_f\mathbb M_\zeta=I.
\end{equation}
Define $|p|_f^2=p^{\mathsf T}H_fp$.
Setting $z(t)=e^{\zeta t}p(t)$ gives
\begin{equation}
 z'=\mathbb M_\zeta z+e^{\zeta t}f_+(t).
\end{equation}
Consequently,
\begin{align}\label{ls:exit-derivative}
 \frac12\frac{\dd}{\dd t}|z|_f^2
 &=\frac12|z|^2+\langle z,e^{\zeta t}f_+\rangle_f\notag\\
 &\ge\frac{|z|_f^2}{2\lambda_{\max}(H_f)}
                    -|z|_f|e^{\zeta t}f_+|_f.
\end{align}
In particular, if
\begin{equation}\label{ls:outward-smallness}
 |e^{\zeta t}f_+|_f<\frac{a_u}{4\lambda_{\max}(H_f)},
\end{equation}
then at every point of $|z|_f=a_u$,
\begin{equation}\label{ls:strict-outward}
 \frac{\dd}{\dd t}|z|_f^2
 >\frac{a_u^2}{2\lambda_{\max}(H_f)}>0.
\end{equation}
The estimate holds for the entire finite block, including neutral
eigenvalues and nontrivial Jordan blocks.

\subsection{The topological argument}
\label{ls:exit-subsection}

We use the following form of the no-retraction argument.

\begin{lemma}[Selection of a non-exiting parameter]\label{ls:exit-lemma}
Let $t=s-s_0$ and let the smooth initial data depend continuously on
\[
 p_0\in\overline B_f(a_u):=\{p_0\in F:|p_0|_f\le a_u\},
 \qquad p(0;p_0)=p_0 .
\]
Assume a common local existence time and continuous dependence of
the bootstrap quantities and the auxiliary forcing on $(t,p_0)$.
Suppose that
\begin{enumerate}[label=(\roman*)]
 \item the first four bounds in \eqref{eq:bootstrap} are initially
 strict and improve by a fixed margin on every bootstrap interval,
 \item if \eqref{eq:bootstrap} holds on $[0,t_1)$ for some
 $0<t_1<\infty$, then both the physical and auxiliary solutions
 extend past $t_1$ in similarity time,
  \item Let $t_e\ge0$ be the first time at which
 \[
   e^{\zeta t_e}|p(t_e;p_0)|_f=a_u.
 \]
 If the first four bounds in \eqref{eq:bootstrap} hold on $[0,t_e]$,
 then \eqref{ls:strict-outward} holds at $t=t_e$.
 When $|p_0|_f=a_u$, we take $t_e=0$ and use the right derivative.
\end{enumerate}
Then for some $p_0\in B_f(a_u)$, all the bounds in
\eqref{eq:bootstrap} hold for every $t\ge0$.
\end{lemma}

\begin{proof}
Let $\mathcal T(p_0)$ be the first exit time, with
$\mathcal T(p_0)=\infty$ if there is no exit. Set
\begin{equation}\label{ls:exit-function}
 \Psi(p_0,t)=e^{2\zeta t}|p(t;p_0)|_f^2-a_u^2 .
\end{equation}
By (i)--(ii), a finite exit can occur only when $\Psi=0$.
By (iii), the first contact is an outward crossing. Thus, if
$t_e=\mathcal T(p_0)<\infty$,
\[
 \Psi(p_0,t)<0\quad(0\le t<t_e),\qquad
 \Psi(p_0,t_e)=0,\qquad
 \partial_t\Psi(p_0,t_e)>0 .
\]
In particular,
\begin{equation}\label{ls:exit-sphere}
 e^{\zeta t_e}|p(t_e;p_0)|_f=a_u,
 \qquad
 \mathcal T(p_0)=0\quad\text{if }|p_0|_f=a_u .
\end{equation}

The finite-dimensional equation gives joint continuity of $p$ and
$\partial_t p$. By Lemma~\ref{ll:exit-continuity}, $\mathcal T$ is
continuous at every parameter with finite exit time, including those
on $\partial B_f(a_u)$.

Suppose now that $\mathcal T(p_0)<\infty$ for every $p_0$.
Then
\begin{equation}\label{ls:retraction}
 \mathcal E(p_0)
 =e^{\zeta\mathcal T(p_0)}p(\mathcal T(p_0);p_0)
\end{equation}
is continuous and, by \eqref{ls:exit-sphere},
\[
 \mathcal E\bigl(\overline B_f(a_u)\bigr)\subset\partial B_f(a_u),
 \qquad
 \mathcal E(p_0)=p_0\quad\text{on }\partial B_f(a_u).
\]
Since $\dim F=\dim E_++1\ge1$, this contradicts the no-retraction
theorem. Hence $\mathcal T(p_0)=\infty$ for some $|p_0|_f<a_u$.
\end{proof}

The continuity hypotheses follow from the local theory in
Section~\ref{sec:local-flow}. On a fixed finite similarity interval, choose
\begin{equation}\label{ls:topology-orders}
 j_0\ge\max(N,k+2,4)
\end{equation}
and a polynomial physical weight strong enough to dominate the similarity
weight after the finite change of scale. Strong continuity in that weighted
$H^{j_0}$ norm controls amplitudes and derivatives. Because the far-field
plateau has a positive lower bound on each finite interval, it also controls
$Z/A_s$ and $B/Z$. For the weighted high-order energy,
\begin{equation}\label{ls:energy-continuity}
 \begin{aligned}
 |E_1-E_2|\le{}&C(\|D_NU_1\|_w+\|D_NU_2\|_w)
                          \|D_N(U_1-U_2)\|_w\\
 &+\|\Pi_1S_1-\Pi_2S_2\|_\infty\|D_NU_2\|_w^2,
 \end{aligned}
\end{equation}
where $\|f\|_w=\|\phi^{N/2}f\|_2$.
All coefficients are uniformly bounded on the fixed finite reference
interval. The core forcing contains at most $k+2$ derivatives,
so it is continuous in $C_tH^k$. Formula \eqref{ls:auxiliary-Duhamel}
then gives continuous dependence of the auxiliary solution, the finite
projection, and its time derivative through the finite ODE.
The constants may depend on the finite reference interval.

\subsection{Asymptotics of the central entropy}
\label{ls:center-subsection}

The entropy equation determines the leading order of the central
coordinate. We compute it for a non-exiting solution.
Let
\begin{equation}\label{ls:center-constants}
 z_*:=\bar Z(0)>0,\qquad a_*:=\frac\la{3\alpha},\qquad
 c_*:=\beta-a_*>0.
\end{equation}
The stationary mass equation gives $\bar v'(0)=-a_*$.
The linear Taylor coefficient of the radial momentum equation gives
\begin{equation}\label{ls:center-Z2}
 (\beta R+\bar v)\bar v'+\la\bar v+\alpha\bar Z\bar Z'=0
 \quad\Longrightarrow\quad
 \bar Z''(0)=\frac{a_*(1-a_*)}{\alpha z_*}>0.
\end{equation}
The equality uses $\beta+\la=1$. Since $0<a_*<\beta<1$,
\begin{align}\label{ls:center-source}
 \Delta\bar\Theta(0)&=\frac{6C_\theta a_*(1-a_*)}{\alpha}>0,\notag\\
 Q(\bar V)(0)&=3(2\mu+3\lambda)a_*^2\ge0,\\
 \Gamma_*:=\bar{\mathcal Q}(0)
 &=\frac{\gamma-1}{C_Pz_*^m}
 \left(\frac{6\kappa C_\theta a_*(1-a_*)}{\alpha}
                  +3(2\mu+3\lambda)a_*^2\right)>0.\notag
\end{align}
Strict positivity survives the borderline bulk viscosity
$2\mu+3\lambda=0$, because $\kappa>0$.

On a smaller fixed core ball $B_c$, local interpolation gives
\begin{equation*}
 \begin{aligned}
 \|\mathfrak q(t)\|_{C^2(B_c)}
 \le C(K_c+1)^{1-\sigma_c}
              \|\mathfrak q(t)\|_{L^\infty(B_{R_6})}^{\sigma_c},\\
 \sigma_c=1-\frac2{N-3/2}>0.
 \end{aligned}
\end{equation*}
The source depends smoothly on this second jet and $Z$ stays positive.
Therefore,
\begin{equation}\label{ls:center-source-error}
 |\mathcal Q(t,0)-\Gamma_*|
 \le C a^{\sigma_c}e^{-\omega_ct},\qquad
 \sigma_c=1-\frac2{N-3/2}>0,\qquad\omega_c=\sigma_c\zeta.
\end{equation}
Choose $a$ so small that $Ca^{\sigma_c}\le\Gamma_*/2$. Then throughout
the corresponding neighborhood,
\begin{equation}\label{ls:center-positive}
 \frac{\Gamma_*}{2}\le\mathcal Q(t,0)\le\frac{3\Gamma_*}{2}.
\end{equation}
Smooth radial velocity vanishes at the center, so the exact entropy equation
reduces there to
\begin{equation}\label{ls:center-ODE}
 \frac{\dd}{\dd t}h(t,0)=\eps_0e^{-\delta t}\mathcal Q(t,0).
\end{equation}
For a non-exiting solution, core convergence gives $h(t,0)\to0$.
Integration from $t$ to infinity yields
\begin{align}\label{ls:center-asymptotic}
 h(t,0)&=-\eps_0\int_t^\infty e^{-\delta z}\mathcal Q(z,0)\dd z\notag\\
 &=-\frac{\Gamma_*}{\delta}\eps_0e^{-\delta t}
                      +\mathcal E_c(t),\\
 |\mathcal E_c(t)|&\le\frac{Ca^{\sigma_c}}{\delta+\omega_c}
                   \eps_0e^{-(\delta+\omega_c)t}.\notag
\end{align}
Consequently,
\begin{equation}\label{ls:center-limit}
 \lim_{t\to\infty}\frac{h(t,0)}{\eps_0e^{-\delta t}}
 =-\frac{\Gamma_*}{\delta},\qquad
 -\frac{3\Gamma_*\eps_0}{2\delta}
 \le h(0,0)\le-\frac{\Gamma_*\eps_0}{2\delta}<0.
\end{equation}
Thus the central entropy increases to zero from below. Away from the
center, the sign of the entropy source depends on $\Delta\Theta$.

The size of this correction is compatible with the parameter ball.
Let $c_\xi=|(0,1)|_f>0$. If the last parameter choice satisfies
\begin{equation}\label{ls:center-fit}
 \eps_0\le\frac{\delta a_u}{6c_\xi\Gamma_*},
\end{equation}
then every pure entropy coordinate in the interval from
\eqref{ls:center-limit} has finite norm at most $a_u/4$.
Since the constants in \eqref{ls:center-fit} are fixed before $s_0$,
this condition is obtained by increasing $s_0$. The acoustic coordinates
are selected simultaneously by Lemma~\ref{ls:exit-lemma}.

Finally, if $h(0,\cdot)\equiv0$, then
\eqref{ls:center-ODE} and \eqref{ls:center-positive} give
\begin{equation}\label{ls:zero-entropy-obstruction}
 \begin{aligned}
 h(t,0)&=\eps_0\int_0^t e^{-\delta z}\mathcal Q(z,0)\dd z
       \ge\frac{\eps_0\Gamma_*}{2\delta}(1-e^{-\delta t}),\\
 \liminf_{t\to\infty}h(t,0)&\ge\frac{\eps_0\Gamma_*}{2\delta}>0.
 \end{aligned}
\end{equation}
Thus convergence to this zero-entropy profile requires a nonzero initial
entropy correction. This conclusion concerns solutions that stay in
the neighborhood \eqref{ls:center-positive}.

\section{Proof of the main theorem}\label{sec:construction}
We prove Theorem~\ref{thm:transfer} using the local solution of
\eqref{eq:NS} and its similarity variables. The auxiliary evolution
from Section~\ref{sec:selection} supplies the core spectral coordinates.

\subsection{Initial data}
Let $\mathcal P_f$ denote the finite-coordinate map constructed in
Section~\ref{sec:selection}. Fix a smooth compactly supported radial
right inverse $\mathcal R_f$ such that
\begin{equation}\label{eq:right-inverse}
 \mathcal P_f\mathcal R_f=I,\qquad
 \|\mathcal R_fp\|_{H^j}\le C_{\mathcal R,j}|p|_f
 \quad\text{for every fixed }j.
\end{equation}
Writing $d_f=\dim F$, choose smooth radial $\psi_1,\ldots,\psi_{d_f}$
supported in the fixed cutoff ball so that
\begin{equation}
 \begin{gathered}
 M_f=(\mathcal P_f\psi_1,\ldots,\mathcal P_f\psi_{d_f})
 \quad\text{is invertible},\\
 \mathcal R_fp=\sum_{j=1}^{d_f}(M_f^{-1}p)_j\psi_j.
 \end{gathered}
\end{equation}
Such functions follow by density from surjectivity of $\mathcal P_f$.

Choose a smooth radial cutoff $\chi$ with
\begin{equation}
 0\le\chi\le1,\qquad \chi(R)=0\ (R\le1),\qquad
 \chi(R)=1\ (R\ge2).
\end{equation}
For a large radius $L$ and $d_0=L^{-q}$ define, for
$|p_0|_f\le a_u$,
\begin{equation}\label{eq:initial-family}
 \begin{aligned}
 V_0&=(1-\chi(R/L))\bar V+(\mathcal R_fp_0)_V,\\
 Z_0&=(1-\chi(R/L))\bar Z+\chi(R/L)d_0+(\mathcal R_fp_0)_Z,\\
 h_0&=(\mathcal R_fp_0)_h,\qquad B_0=cZ_0h_0.
 \end{aligned}
\end{equation}
On the fixed core this is the profile plus $\mathcal R_fp_0$ in the
$(V,Z,h)$ variables. On $R\ge2L$ it is exactly
\begin{equation}\label{co:initial-far}
 (V_0,Z_0,h_0)=(0,d_0,0).
\end{equation}
The transition obeys
\begin{equation}\label{co:initial-tail}
 c\{\langle R\rangle^{-q}+d_0\}
 \le Z_0\le C\{\langle R\rangle^{-q}+d_0\},
\end{equation}
uniformly for sufficiently small $a_u$. On the fixed support of the
finite perturbation, positivity follows from a fixed lower bound for
$\bar Z$ and $\|\mathcal R_fp_0\|_\infty\le C_{\mathcal R}|p_0|_f$.
On the transition shell it follows from the convex combination and
$\bar Z\asymp L^{-q}=d_0$.

The initial amplitude satisfies
\begin{equation}\label{co:initial-amplitude}
 \|(V_0-\bar V,Z_0-\bar Z,B_0)\|_\infty
 \le C(d_0+C_{\mathcal R}a_u).
\end{equation}
The finite-dimensional perturbation has a fixed smooth support, whereas
all cutoff derivatives have scale $L^{-1}$. Thus
\begin{equation}
 |\nabla^j(V_0,Z_0)|\le C_jL^{-q-j}
 \qquad(L\le R\le2L)
\end{equation}
away from the fixed core perturbation. The shell contribution to the
uncapped weighted energy has the bound
\begin{align}\label{co:initial-shell-energy}
 \int_{L\le R\le2L}\Pi_0\phi^N|D_NU_0|^2\dd y
 &\le C_N L^{-mq}L^{2N(1-\eta)}L^{-2q-2N}L^3\notag\\
 &=C_NL^{3-2N\eta-(m+2)q}.
\end{align}
The unmodified profile tail has the same integrable power after radial
integration. Taking $N$ sufficiently large makes the initial energy of
the cutoff profile bounded by $E_{\rm base,N}$ uniformly in $L$.
After the smooth right inverse is fixed, decrease $a_u$ so that the
additional energy of the finite perturbation is at most one.

We prescribe the auxiliary initial value by
\begin{equation}\label{eq:auxiliary-initial}
 \mathfrak q_{\rm aux}(s_0)=\mathcal R_fp_0,
 \qquad \mathcal P_f\mathfrak q_{\rm aux}(s_0)=p_0.
\end{equation}
For $L$ larger than the entire cutoff-operator ball, this agrees there
with the true initial perturbation. Consequently the interior agreement
lemma applies from the initial time.

\subsection{Choice of parameters}
Fix the physical coefficients, one admissible Euler
profile, the core cutoff realization and its Sobolev order $k$. This
fixes the acoustic and entropy spectral constants and the finite matrix
$\mathbb M$. Choose
\begin{equation}\label{co:zeta-choice}
 0<\zeta<\min(\nu,\delta,\la/2),
\end{equation}
where $\nu>0$ is a strict decay rate for the stable triangular block.
Fix the finite-dimensional Lyapunov norm $|\cdot|_f$.

Choose $p,\eta$ with
\begin{equation}
 mq/2<p<1-\eta<1.
\end{equation}
First fix the weight transition radius $R_\phi$ and the weight $\phi$
as in \eqref{le:phi}. Lemma~\ref{le:coercive} then fixes a positive
coercivity margin $\sigma$ and a sufficiently small state neighborhood,
independently of $N$ and the cap $K$. Choose $b_*>0$ inside that
neighborhood and the fixed low-order constant $M$ larger than the
corresponding profile norms. The fixed characteristic radius $R_D$ and the mass
comparison constants are then chosen from these low-order bounds.
Write $A_s(y)=\langle y\rangle^{-q}+d_s$. Under the fixed
low-order and core bounds, Lemma~\ref{pw:mass-lemma} gives
\eqref{eq:tail} in the form
\[
 c_{\rm mass}\le \frac{Z(s,y)}{A_s(y)}\le C_{\rm mass},
\]
where the constants are independent of $N$, $d_0$ and $s-s_0$.
Choose
\[
 c_T=\tfrac12 c_{\rm mass},\qquad C_T=2C_{\rm mass}.
\]
Then on any interval where \eqref{eq:bootstrap} holds, the assumed
bounds $c_T\le Z/A_s\le C_T$ improve to
\[
 2c_T\le \frac{Z(s,y)}{A_s(y)}\le \frac{C_T}{2}.
\]
Thus neither bound on $Z/A_s$ can be attained at a first exit. These choices also fix the order-independent coefficient
bound $C_0$ in Lemma~\ref{le:Czero}. All of them precede the high
derivative order.

Next choose $N$ even and large enough for all weighted estimates, core
interpolation and energy integrability, including
\begin{equation}\label{co:N-conditions}
 \begin{gathered}
 N>2(k+4),\qquad 2N\eta>3,\qquad N\sigma>C_0,\\
 \frac{N(1-\eta)-mq/2}{N-3/2}>p,\qquad
 3-2N\eta-(m+2)q<0.
 \end{gathered}
\end{equation}
With $N$ fixed, choose the remainder-splitting radius $R_0$ so that the
exterior error in \eqref{le:exterior-pairing} can be absorbed.
This $R_0$ is distinct from the already fixed weight radius $R_\phi$.
The constants $\nu_N$ and $C_N^*$ in \eqref{le:capped-closed} are then
fixed. In this section write $C_N=C_N^*$ and set
\begin{equation}\label{co:Ebar}
 \overline E\ge4\left(E_{\rm base,N}+1+\frac{C_N}{\nu_N}\right).
\end{equation}
The smooth right inverse and all its finitely many needed high-order
norms are fixed at this stage.

Now choose a small dimensionless ratio $c_u>0$, then a small amplitude
$a_0>0$, and put
\begin{equation}\label{co:amplitudes}
 a_u=c_ua_0.
\end{equation}
Smallness of $a_0$, after $\overline E$ is fixed, recovers the low-order
bounds and the coercivity neighborhood from the uncapped interpolation
estimate. Under these bounds, on the fixed core it also gives
\begin{equation}\label{co:central-source-choice}
 |\mathcal Q(s,0)-\Gamma_*|
 \le C_{N,\overline E}a_0^{\kappa_2}\le\Gamma_*/2,
 \qquad \kappa_2=1-\frac{2}{N-3/2}>0,
\end{equation}
by \eqref{le:GN-final} and the smooth dependence of $\mathcal Q$ on
$(U,\nabla U,\nabla^2U)$ in a positive-state neighborhood.
Let $C_f$ be the constant in \eqref{co:finite-forcing}.
It is independent of $a_0$, $L$ and $s_0$.
Since $1-(k+4)/N>0$, we can choose $a_0$ small enough to
satisfy the preceding bounds and
\[
 C_f a_0^{1-(k+4)/N}
 <\frac{c_u}{8\lambda_{\max}(H_f)}.
\]
With $a_0$ fixed, choose $L$ large enough that $d_0=L^{-q}$
is sufficiently small relative to $a_0$.
Finally, choose $s_0$ large enough that $\eps_0=e^{-\delta s_0}$
satisfies
\[
 C_f\eps_0<\frac{a_u}{8\lambda_{\max}(H_f)}
\]
and the remaining smallness conditions, including the bound
on $\eps_0/\delta$ needed for the entropy estimate.
The order is
\begin{equation}\label{eq:parameter-order}
 \begin{gathered}
 \text{profile, physical coefficients, core operator, }k,J,\nu,\zeta,H_f\\
 \longrightarrow p,\eta,R_\phi,\phi,\sigma
 \longrightarrow b_*,M,R_D,c_T,C_T,C_0\\
 \longrightarrow N\longrightarrow R_0,\nu_N,C_N^*,\overline E,\mathcal R_f\\
 \longrightarrow c_u,a_0,a_u\longrightarrow L,d_0
 \longrightarrow s_0,\eps_0.
 \end{gathered}
\end{equation}
The smallness threshold for $a_0$ may depend on the high-order norms
of the already fixed right inverse $\mathcal R_f$.

\subsection{Local existence and bootstrap assumptions}
Set $T=e^{-s_0}$ and reconstruct the physical initial data using
\eqref{eq:ansatz} and \eqref{eq:reconstruction} at $t=0$.
They are smooth, strictly positive, and constant outside a compact set.
Their temporary far-field constants are finite and positive. The
local theory of Section~\ref{sec:local-flow} supplies a unique smooth
physical solution. Since the parameter ball is compact and the initial
family is smooth in $p_0$, the local existence time can be chosen
uniformly over this family.

For this solution and its auxiliary evolution, impose
\begin{equation}\label{eq:bootstrap}
 \begin{gathered}
 \mathcal A(t_s):=\|(V-\bar V,Z-\bar Z,B)(s)\|_\infty
       \le a_0e^{-\zeta t_s},\qquad |b|\le b_*,\\
 c_TA_s\le Z\le C_TA_s,\qquad E_N(s)\le\overline E,\qquad
 |p(t_s)|_f\le a_ue^{-\zeta t_s}.
 \end{gathered}
\end{equation}
Here $E_N$ is the full, uncapped energy of the high-order section.
All conditions except possibly the last are initially strict. The last
condition permits $|p_0|_f=a_u$. Define the first exit using the
continuous norms and finite coordinates of this single flow. On the
initial parameter sphere a strict outward derivative means the first
exit is zero.

On any interval where \eqref{eq:bootstrap} holds, apply
\eqref{le:GN-final} with $a=a_0e^{-\zeta t_s}$ and
$E_N\le\overline E$. Since $p_N>p$, the choice of $a_0$
gives \eqref{le:GN-recovery}. The same estimate for $j=1$,
together with the amplitude bound and $|b|\le b_*$, gives
\eqref{le:small-neighborhood}. Thus \eqref{le:low} and
\eqref{pw:low-hypotheses} hold throughout the same interval.

\subsection{Improvement of the bootstrap bounds}
The energy inequality and \eqref{co:Ebar} give
\begin{equation}\label{co:energy-improvement}
 E_N(s)\le E_N(s_0)e^{-\nu_Nt_s}+\frac{C_N}{\nu_N}
       \le\overline E/2.
\end{equation}
The entropy comparison and the initial family give
\begin{equation}\label{co:entropy-improvement}
 \|b(s)\|_\infty\le C\left(C_{\mathcal R}a_u+
                                      \eps_0/\delta\right)\le b_*/2.
\end{equation}
On the fixed characteristic core, amplitude smallness preserves a
fixed positive lower bound for $Z$. Lemma~\ref{pw:mass-lemma}, with
the comparison constants chosen as above, yields
\begin{equation}\label{co:tail-improvement}
 2c_TA_s\le Z\le(C_T/2)A_s.
\end{equation}

For the core spectral estimate, let
$\vartheta=1-(k+4)/N>0$. The forcing obeys
\begin{equation}\label{co:forcing-size}
 \|f_-(t_s)\|+|f_+(t_s)|_f
 \le C\{a_0^{1+\vartheta}e^{-(1+\vartheta)\zeta t_s}
                    +\eps_0e^{-\delta t_s}\}.
\end{equation}
The stable equation and the initial bound
$\|X_-(0)\|\le C_{\mathcal R}a_u$ imply
\begin{align}\label{co:stable-improvement}
 \|X_-(t_s)\|
 &\le Ce^{-\nu t_s}C_{\mathcal R}a_u
  +C\int_0^{t_s}e^{-\nu(t_s-z)}
       \{a_0^{1+\vartheta}e^{-(1+\vartheta)\zeta z}
                        +\eps_0e^{-\delta z}\}\dd z\notag\\
 &\le C(C_{\mathcal R}a_u+a_0^{1+\vartheta}+\eps_0)e^{-\zeta t_s}.
\end{align}
Adding the finite coordinate bound and using interior agreement gives
\begin{equation}\label{co:core-bound}
 K_{\rm in}\le C\{(1+C_{\mathcal R})a_u+a_0^{1+\vartheta}+\eps_0\}.
\end{equation}
The initial exterior amplitude is controlled by
\eqref{co:initial-amplitude}. The exterior comparison therefore yields
\begin{equation}\label{co:amplitude-improvement}
 \mathcal A(t_s)\le
 C_A\{(1+C_{\mathcal R})a_u+d_0+a_0^{1+\vartheta}+\eps_0\}
 e^{-\zeta t_s}.
\end{equation}
The parameters $c_u$, $a_0$, $L$ and $s_0$ were chosen
in the order \eqref{eq:parameter-order} to satisfy
\begin{equation}\label{eq:strict-choices}
 \begin{gathered}
 C_A(1+C_{\mathcal R})c_u<1/16,\qquad
 C_Aa_0^\vartheta<1/16,\\
 C_Ad_0<a_0/16,\qquad C_A\eps_0<a_0/16.
 \end{gathered}
\end{equation}
Since $a_u=c_ua_0$, \eqref{co:amplitude-improvement} gives
\[
 \frac{e^{\zeta t_s}\mathcal A(t_s)}{a_0}
 \le C_A(1+C_{\mathcal R})c_u
      +C_Aa_0^\vartheta
      +\frac{C_Ad_0}{a_0}
      +\frac{C_A\eps_0}{a_0}
 <\frac14.
\]

The finite forcing additionally satisfies
\begin{equation}\label{co:finite-forcing}
 |e^{\zeta t_s}f_+(t_s)|_f\le C_f(a_0^{1+\vartheta}+\eps_0).
\end{equation}
Since $a_u=c_ua_0$, the choices of $a_0$ and $s_0$ give
\begin{equation}\label{co:outward-condition}
 \begin{aligned}
 C_f(a_0^{1+\vartheta}+\eps_0)
 &< \frac{c_ua_0}{8\lambda_{\max}(H_f)}
     +\frac{a_u}{8\lambda_{\max}(H_f)}\\
 &= \frac{a_u}{4\lambda_{\max}(H_f)}.
 \end{aligned}
\end{equation}
Set $z=e^{\zeta t_s}p$. On $|z|_f=a_u$, the Lyapunov identity
together with \eqref{co:finite-forcing} and
\eqref{co:outward-condition} gives
\begin{equation}\label{co:outward}
 \frac12\frac{\dd}{\dd t_s}|z|_f^2
 \ge\frac{a_u^2}{2\lambda_{\max}(H_f)}
     -a_u C_f(a_0^{1+\vartheta}+\eps_0)
 >\frac{a_u^2}{4\lambda_{\max}(H_f)}>0.
\end{equation}
The first four bounds in \eqref{eq:bootstrap} thus improve
by fixed factors. If $e^{\zeta t_s}|p(t_s)|_f$ first reaches
$a_u$ while these bounds hold, \eqref{co:outward} gives a
strictly outward crossing. At $t_s=0$ we use the right
derivative. This verifies conditions~(i) and~(iii) of
Lemma~\ref{ls:exit-lemma}. We verify~(ii) next.

\subsection{Continuation at finite similarity times}

Let $s_0<S<\infty$ and suppose that \eqref{eq:bootstrap} holds
on $[s_0,S)$. Since $d_s=d_0e^{-\la(s-s_0)}$ and $b=ch$,
\begin{equation}
 0<c_Td_0e^{-\la(S-s_0)}\le Z(s,y)\le C_T(1+d_0),
 \qquad |h(s,y)|\le b_*/c .
\end{equation}
By \eqref{le:GN-recovery}, $(V,Z,B)$ is bounded in
$W^{2,\infty}$ on this interval. The lower bound for $Z$ and
\eqref{eq:reconstruction} give the same regularity for
\[
 h=\frac{B}{cZ},\qquad
 \cR=C_Re^{-h/\gamma}Z^{m-2},\qquad
 \Theta=C_\theta e^{h/\gamma}Z^2 .
\]

Put $t_S=T-e^{-S}$. For $0\le t<t_S$,
\[
 e^{-S}<T-t\le e^{-s_0},\qquad
 \nabla_x=e^{\beta s}\nabla_y .
\]
It follows from \eqref{eq:ansatz} that
\[
 0<c_S\le\rho,\theta\le C_S,\qquad
 \sup_{0\le t<t_S}\|(\rho,u,\theta)(t)\|_{W^{2,\infty}}
 \le C_S .
\]
In particular, the quantity in \eqref{ll:K} satisfies
\begin{equation}\label{co:finite-time-K}
 \sup_{0\le t<t_S}\mathcal K(t)\le C_S,\qquad
 \int_0^{t_S}\mathcal K(t)\dd t\le C_St_S<\infty .
\end{equation}

Proposition~\ref{ll:continuation} now extends the physical solution
past $t_S$. Since $f=(\rho-\rho_c,u,\theta-\theta_c)$ has smooth,
compactly supported initial data, for every fixed $j\ge3$ and $M\ge0$,
\begin{equation}\label{co:finite-time-moments}
 \sup_{0\le t<t_S}\|f(t)\|_{j,M}\le C_{j,M,S},
 \qquad
 \lim_{t\uparrow t_S}\|f(t)-f(t_S)\|_{j,M}=0 .
\end{equation}
The source in \eqref{ls:auxiliary},
\[
 \chi_2\bigl[\mathfrak R(\mathfrak q_{\rm true})
       +\eps(s)\mathfrak F(\mathfrak q_{\rm true})\bigr],
\]
is therefore continuous in $H$ across $s=S$.
By \eqref{ls:auxiliary-Duhamel}, the auxiliary solution also
extends past $S$. This verifies condition~(ii) of
Lemma~\ref{ls:exit-lemma}.

To check continuity at a finite exit, take $j,M$ as in
\eqref{ll:exit-orders}. The extended reference solution has the
$H^{j+2}_M$ bound required by Proposition~\ref{ll:difference-proposition}.
Hence nearby solutions exist on a common interval extending past
the exit, and the quantities in \eqref{eq:bootstrap} depend
continuously on the initial parameter. By
\eqref{ll:auxiliary-dependence} and the finite-dimensional equation
in \eqref{ls:forced-blocks}, this dependence is $C^1$ in time
in the sense that
\[
 p_{0,n}\to p_0
 \quad\Longrightarrow\quad
 \|p(\cdot;p_{0,n})-p(\cdot;p_0)\|_{C^1([0,S-s_0];F)}
 \to0 .
\]
The outward crossing in \eqref{co:outward} and
Lemma~\ref{ll:exit-continuity} then give continuity of the
first-exit time and exit point, including at $|p_0|_f=a_u$.

\subsection{Selection of a non-exiting solution}

We can now apply Lemma~\ref{ls:exit-lemma}.
To make the time convention explicit, let $s_e(p_0)$ be the
first-exit time in the variable $s$ and write
\[
 \mathcal T(p_0)=s_e(p_0)-s_0,
\]
with $\mathcal T(p_0)=\infty$ if there is no exit.
At every finite exit, the first four bounds in \eqref{eq:bootstrap}
are still strict. Hence
\begin{equation}
 e^{\zeta\mathcal T(p_0)}
 |p(\mathcal T(p_0);p_0)|_f=a_u .
\end{equation}
If every parameter exited, the map
\begin{equation}\label{co:retraction}
 \mathcal E:\overline B_f(a_u)\longrightarrow\partial B_f(a_u),
 \qquad
 \mathcal E(p_0)=e^{\zeta\mathcal T(p_0)}
                    p(\mathcal T(p_0);p_0)
\end{equation}
would be continuous. On $\partial B_f(a_u)$,
$\mathcal T(p_0)=0$ and $\mathcal E(p_0)=p_0$.
This contradicts the no-retraction theorem.
Thus for some $p_0\in B_f(a_u)$, \eqref{eq:bootstrap} holds
for all $s\ge s_0$, and the physical solution exists on $[0,T)$.

For this solution, \eqref{le:GN-final} with
$a=a_0e^{-\zeta(s-s_0)}$ gives, for every fixed $R>0$,
\[
 \|(V-\bar V,Z-\bar Z,B)(s)\|_{C^2(B_R)}
 \longrightarrow0 \qquad (s\to\infty).
\]
Since $Z\ge c_T\langle R\rangle^{-q}$ on $B_R$,
$h=B/(cZ)\to0$ in $C^2(B_R)$ as well.
In particular, by \eqref{ls:center-constants},
\begin{equation}\label{eq:core-limit}
 Z(s,0)\longrightarrow z_*>0,\qquad
 h(s,0)\longrightarrow0,\qquad
 \nabla V(s,0)\longrightarrow-a_*I .
\end{equation}

The $C^2$ convergence also gives
$\mathcal Q(s,0)\to\bar{\mathcal Q}(0)=\Gamma_*>0$ by
\eqref{ls:center-source}. Since $V(s,0)=0$ by radial symmetry,
the entropy equation in \eqref{eq:Zh-system} reduces at the origin to
\[
 \partial_s h(s,0)=e^{-\delta s}\mathcal Q(s,0).
\]
Integrating from $s$ to infinity and using $h(s,0)\to0$, we obtain
\begin{align}\label{co:entropy-asymptotic}
 h(s,0)
 &=-\int_s^\infty e^{-\delta\sigma}
                  \mathcal Q(\sigma,0)\dd\sigma \notag\\
 &=-\frac{\Gamma_*}{\delta}e^{-\delta s}
                  +o(e^{-\delta s}).
\end{align}
Indeed,
\[
 \left|e^{\delta s}h(s,0)+\frac{\Gamma_*}{\delta}\right|
 \le\frac1\delta\sup_{\sigma\ge s}
        |\mathcal Q(\sigma,0)-\Gamma_*|\longrightarrow0 .
\]

By \eqref{co:central-source-choice},
$\mathcal Q(s,0)\ge\Gamma_*/2$ for all $s\ge s_0$.
Thus $h(s,0)$ increases to zero, and its initial value satisfies
\begin{equation}\label{co:initial-entropy-sign}
 h(s_0,0)
 =-\int_{s_0}^\infty e^{-\delta\sigma}
                     \mathcal Q(\sigma,0)\dd\sigma
 \le-\frac{\Gamma_*}{2\delta}e^{-\delta s_0}<0 .
\end{equation}

\subsection{Normalization of the far fields}
The temporary far-field constants of the physical data are
\begin{equation}\label{co:temporary-far}
 \rho_c=C_Re^{as_0}d_0^{m-2},\qquad
 \theta_c=C_\theta e^{2\la s_0}d_0^2,
 \qquad\theta_c=\rho_c^{\gamma-1}.
\end{equation}
The last identity follows from $C_R^{\gamma-1}=C_\theta$ and
$a(\gamma-1)=2\la$. Set
\begin{equation}\label{eq:normalization}
 A=\rho_c^{-1},\quad B=(\rho_c\theta_c)^{-1},\quad
 C=(\rho_c\sqrt{\theta_c})^{-1},\qquad AB=C^2,
\end{equation}
and define
\begin{equation}\label{eq:physical-normalization}
 \rho^\#(t,x)=A\rho(Bt,Cx),\quad
 u^\#(t,x)=\frac BC u(Bt,Cx),\quad
 \theta^\#(t,x)=\left(\frac BC\right)^2\theta(Bt,Cx).
\end{equation}
The constants $A,B,C$ in this subsection are used only for this scaling.
The continuity equation has the common factor $AB$. For momentum and
temperature, respectively, the inertial and dissipative factors agree.
\begin{equation}\label{co:normalization-factors}
 \frac{AB^2}{C}=BC,\qquad
 \frac{AB^3}{C^2}=B^2.
\end{equation}
Thus $\mu,\lambda,\kappa,\Rg,c_v$ are preserved.
The far fields become $(1,0,1)$ and the singular time becomes
$T_*=T/B$.

By \eqref{eq:normalization} and $\theta_c=\rho_c^{\gamma-1}$,
\[
 \left(\frac{B}{C}\right)^2
 =\theta_c^{-1}
 =\rho_c^{-(\gamma-1)}
 =A^{\gamma-1}.
\]
Thus \eqref{eq:physical-normalization} gives, for $0\le t<T_*$,
\begin{equation}\label{co:entropy-scaling}
 \begin{aligned}
 H^\#(t,x)
 &=\log\frac{\theta^\#(t,x)}
                  {(\rho^\#(t,x))^{\gamma-1}}\\
 &=H(Bt,Cx)+\log\frac{(B/C)^2}{A^{\gamma-1}}\\
 &=H(Bt,Cx).
 \end{aligned}
\end{equation}

Writing $y=x/\ell_{\rm ph}$, we obtain the normalized initial data
\begin{equation}\label{eq:normalized-data}
 \begin{aligned}
 \rho_0^\#(x)&=e^{-h_0(y)/\gamma}(Z_0(y)/d_0)^{m-2},\\
 u_0^\#(x)&=C_\theta^{-1/2}d_0^{-1}V_0(y),\\
 \theta_0^\#(x)&=e^{h_0(y)/\gamma}(Z_0(y)/d_0)^2.
 \end{aligned}
\end{equation}
The physical length and lifespan are
\begin{equation}\label{eq:length}
 \ell_{\rm ph}=C_R\sqrt{C_\theta}\,d_0^{m-1}e^{\delta s_0},
 \qquad T_*=C_RC_\theta d_0^me^{\delta s_0}.
\end{equation}
At $t=0$, we have $H_0^\#(x)=h_0(x/\ell_{\rm ph})$. Hence
\begin{equation}\label{co:initial-thermo-relation}
 \theta_0^\#(x)
 =\exp\!\left(h_0\!\left(\frac{x}{\ell_{\rm ph}}\right)\right)
   \bigl(\rho_0^\#(x)\bigr)^{\gamma-1}.
\end{equation}
In particular, $\theta_0^\#(x)=(\rho_0^\#(x))^{\gamma-1}$
whenever $x/\ell_{\rm ph}\notin\supp h_0$.
For prescribed $\varepsilon_H>0$, include
$C_{\mathcal R}c_ua_0<\varepsilon_H$ in the choice of $a_0$. Then
\begin{equation}\label{co:initial-entropy-small}
 \begin{gathered}
 H_0^\#(x)=h_0(x/\ell_{\rm ph})\in C_c^\infty(\R^3),\\
 \|H_0^\#\|_\infty=\|h_0\|_\infty
       \le C_{\mathcal R}a_u<\varepsilon_H.
 \end{gathered}
\end{equation}

\subsection{Arbitrarily large initial relative energy}
The functional in \eqref{td:free-energy} becomes, at time zero,
\begin{equation}\label{eq:relative-energy}
 \mathcal E_0=\int_{\R^3}
 \left\{\frac12\rho_0|u_0|^2+
 \Rg(\rho_0\log\rho_0-\rho_0+1)
 +c_v\rho_0(\theta_0-\log\theta_0-1)\right\}\dd x.
\end{equation}
Fix $L$ after the smallness choices. Select a fixed annulus
$\mathcal A$ outside the support of $\mathcal R_f$ and inside $R<L$.
By making $L$ large in its original choice, arrange
$\bar Z/d_0>2$ on that annulus. There
\begin{equation}
 h_0=0,\qquad Z_0=\bar Z,\qquad
 \theta_0^\#=(\bar Z/d_0)^2>4,
 \qquad \rho_0^\#=(\bar Z/d_0)^{m-2}>1.
\end{equation}
The integral of the nonnegative dimensionless relative-energy density
over $\mathcal A$ is bounded below by a number $c_L>0$ independent of
$p_0$ and $s_0$. The change of variables $x=\ell_{\rm ph}y$ gives
\begin{equation}\label{co:large-energy}
 \mathcal E_0\ge c_L\ell_{\rm ph}^3
 =c_L(C_R\sqrt{C_\theta}\,d_0^{m-1})^3e^{3\delta s_0}
 \longrightarrow\infty\qquad(s_0\to\infty).
\end{equation}
For each $s_0$ the finite-dimensional argument may choose a different
$p_0$; the lower bound is unaffected because the annulus is untouched.
Thus, after fixing $a_0$ and $L$ as above, increasing $s_0$ gives
\begin{equation}
 \|H_0^\#\|_\infty<\varepsilon_H,\qquad \mathcal E_0>E_*
\end{equation}
for any prescribed $E_*>0$. The initial velocity-gradient norm may vary
with $s_0$.

\subsection{Compatibility and blowup}
The normalized data are smooth and equal to $(1,0,1)$ outside a compact
set. The density and temperature are strictly positive. Hence the
compatibility quantities
\begin{equation}\label{co:compatibility}
 \begin{aligned}
 g_1&=\rho_0^{-1/2}\{-\LL u_0+\Rg\nabla(\rho_0\theta_0)\},\\
 g_2&=\rho_0^{-1/2}\{\kappa\Delta\theta_0+Q(u_0)\}
 \end{aligned}
\end{equation}
are smooth and compactly supported. They belong to every finite Sobolev
space required by the local theory. The construction therefore takes place in the strictly positive
subclass of the initial-data space.

Before normalization, \eqref{eq:core-limit} yields
\begin{equation}
 \rho(t,0)\sim C_Rz_*^{m-2}(T-t)^{-a},\qquad
 \theta(t,0)\sim C_\theta z_*^2(T-t)^{-2\la},
 \qquad \nabla u(t,0)\sim-\frac{a_*}{T-t}I.
\end{equation}
Under \eqref{eq:physical-normalization}, $T-Bt=B(T_*-t)$ and
$\nabla u^\#=B\nabla u(Bt,Cx)$. Thus the constants in the first two
asymptotics change to positive constants, while the last becomes
\begin{equation}\label{co:gradient-singularity}
 \nabla u^\#(t,0)
 =-\frac{a_*}{T_*-t}I+o((T_*-t)^{-1})
 =-\frac{1-1/r}{3\alpha(T_*-t)}I+o((T_*-t)^{-1}).
\end{equation}
The solution is classical on every compact subinterval of $[0,T_*)$,
and these center asymptotics preclude classical continuation through
$T_*$. Theorem~\ref{thm:transfer} follows.

\section{Admissible adiabatic exponents}\label{sec:range}
Let $E\subset(0,\infty)$ be the exceptional set in
\cite[Theorem 1.1 and Section 1.6, item 4]{MRRS2022II}, expressed in
terms of $\ell=2/(\gamma-1)$. The set $E$ is at most countable, and its
accumulation points belong to $\{0,3,+\infty\}$. Define
\begin{equation}\label{eq:Gprof}
 \mathcal G_{\rm prof}
 =\left\{1+\frac2\ell:\ell>\sqrt3,\ \ell\notin E\cup\{3\}\right\}
      \cup\left\{\frac75,\frac53\right\}.
\end{equation}
For the generic profiles, positivity, decay and radial repulsivity follow
from~\cite[Theorem 2.3 and Lemma 2.4]{MRRS2022II}; see also
\cite[Section 1.3, (1.10)--(1.13)]{CGSS2026}. The high-index families at
$\gamma=7/5$ and $\gamma=5/3$ are supplied by~\cite{BCGS2025} and
\cite{SWWZ2025}, respectively. In each case the profile exponents
approach $r_*$ from below. Since $r_\nu<r_*$ for
$\gamma\in\mathcal G_{\rm prof}$, a sufficiently high-index profile
satisfies the dissipative compatibility condition.

\begin{corollary}\label{ra:profile-corollary}
For every $\gamma\in\mathcal G_{\rm prof}$ and every set of physical
coefficients satisfying \eqref{eq:coeff}, the conclusion of
Theorem~\ref{thm:transfer} holds for a suitable profile exponent
$r\in(r_\nu,r_*)$.
\end{corollary}
\begin{proof}
Choose a profile from the preceding families with $r>r_\nu$.
The estimates in Section~\ref{sec:selection} give the required acoustic
splitting from radial repulsivity. The chosen profile therefore satisfies
Definition~\ref{def:profile}, and Theorem~\ref{thm:transfer} applies.
\end{proof}

The exceptional set is retained. Since it has no accumulation point at
$\sqrt3$, one can choose $\ell_j\downarrow\sqrt3$ with
$\ell_j\notin E\cup\{3\}$. Hence
\begin{equation}\label{ra:supremum}
 1+\frac2{\ell_j}\uparrow1+\frac2{\sqrt3},\qquad
 \sup\mathcal G_{\rm prof}=1+\frac2{\sqrt3}.
\end{equation}

\subsection{Behavior near the endpoint}
For fixed $\ell$, the dissipative exponent is strictly increasing in $r$:
\begin{equation}\label{ra:delta-monotone}
 \delta(r)=\ell+1-\frac{\ell+2}{r},\qquad
 \delta'(r)=\frac{\ell+2}{r^2}>0.
\end{equation}
Its supremum on the Euler branch is
\begin{equation}\label{eq:delta-star}
 \delta_*:=\delta(r_*)=
 \begin{cases}
 \dfrac{(\sqrt\ell-1)^2}{\ell+2\sqrt\ell+3},&\ell\ge3,\\[2mm]
 \dfrac{(2-\sqrt3)(\ell-\sqrt3)}{\ell+3},&0<\ell\le3.
 \end{cases}
\end{equation}
As $\ell\downarrow\sqrt3$, or equivalently
$\gamma\uparrow\gamma_c=1+2/\sqrt3$,
\begin{equation}\label{ra:delta-endpoint}
 \begin{aligned}
 \delta_*
 &=\frac{2-\sqrt3}{3+\sqrt3}(\ell-\sqrt3)
       +O((\ell-\sqrt3)^2)\\
 &=\frac{3(2-\sqrt3)}{2(3+\sqrt3)}(\gamma_c-\gamma)
       +O((\gamma_c-\gamma)^2).
 \end{aligned}
\end{equation}
The smallness condition $\eps_0/\delta\le\varepsilon_*$ used in the
entropy estimate requires
\begin{equation}\label{ra:start-time}
 s_0\ge\frac1\delta\log\frac1{\delta\varepsilon_*}
 \qquad\text{if }\delta\varepsilon_*<1.
\end{equation}
The required $s_0$ diverges as $\delta\downarrow0$; the profile and
spectral constants may deteriorate as well.

At $\gamma=\gamma_c$,
\begin{equation*}
 r_\nu=r_*,\qquad
 \delta(r)<0\quad(r<r_*),\qquad \delta(r_*)=0.
\end{equation*}
Thus no exponent on this open Euler branch gives decaying dissipation.
At the formal endpoint $r=r_*$, the leading equations retain viscosity,
heat conduction and viscous heating. The value $\gamma_c$ is the endpoint
of the present perturbation argument, not an upper bound for every
possible singularity of \eqref{eq:NS}.
\section*{Acknowledgments}
X.~Huang is partially supported by the Chinese Academy of Sciences
Project for Young Scientists in Basic Research
(Grant No.~YSBR-031), the National Natural Science Foundation
of China (Grant Nos.~12494542 and~11688101), and the National
Key R\&D Program of China (Grant No.~2021YFA1000801).

\section*{AI assistance}
This approach was motivated by the close physical and mathematical connections among the isentropic Euler, nonisentropic Euler, and full compressible Navier--Stokes systems. The authors use an isentropic compressible Euler implosion profile as the reference state and to treat the full compressible Navier--Stokes system as a dissipative perturbation in similarity variables. Then generative AI was used to develope the detailed perturbative arguments and the proofs
of local existence. The authors subsequently revised and refined the manuscript. The authors take full responsibility for the mathematical arguments
and the final manuscript.

\vspace{1cm}
    
	\noindent\textbf{Data availability statement.} Data sharing is not applicable to this article.
	
	\vspace{0.3cm}
	\noindent\textbf{Conflict of interest.} The authors declare that they have no conflict of interest.

\end{document}